\documentclass{article}

\usepackage{amsmath, amsfonts, amssymb, amsthm}

\usepackage[unicode=true,
  linktocpage,
  linkbordercolor={0.5 0.5 1},
  citebordercolor={0.5 1 0.5},
  linkcolor=blue,
  pagebackref=true]{hyperref}
\renewcommand*{\backref}[1]{}
\renewcommand*{\backrefalt}[4]{%
  \ifcase #1%
  \or
    (Cited on page~#2.)%
  \else
    (Cited on pages~#2.)%
  \fi
}  
\usepackage{array, makecell}
\usepackage{fge}
\usepackage{enumitem}
\usepackage{graphicx}
\usepackage{afterpage}
\usepackage{float}
\usepackage{longtable}
\usepackage{pdflscape}
\usepackage[numbers,sort&compress]{natbib}
\usepackage{psfrag}
\usepackage{parskip}
\usepackage[toc,page]{appendix}
\usepackage{tensor}
\usepackage{tikz,tikz-cd}
\usetikzlibrary{decorations.pathmorphing,hobby}
\usepackage{thmtools,thm-restate}
\usepackage{circledtext}
\usepackage[dvipsnames]{xcolor}
\usepackage{esint}
\usepackage{comment}
\usepackage{lipsum}

\usepackage{nameref}

\hypersetup{
    colorlinks=true,
    linktoc=all,
    linkcolor=BrickRed,
    filecolor=Apricot,      
    urlcolor=Rhodamine,
    citecolor=ForestGreen,
    anchorcolor=Fuchsia,
}

\DeclareMathSizes{10}{10}{8}{6}

\usepackage[margin=0.65in]{geometry}

\begingroup
    \makeatletter
    \@for\theoremstyle:=definition,remark,plain\do{%
        \expandafter\g@addto@macro\csname th@\theoremstyle\endcsname{%
            \addtolength\thm@preskip\parskip
            }%
        }
\endgroup

\theoremstyle{plain}

\newtheorem{propn}{Proposition}[section]
\newtheorem{cor}{Corollary}[section]

\theoremstyle{definition}

\newtheorem{defn}{Definition}[section]
\newtheorem{defn-exmp}{Definition/Example}[section]

\newtheorem{exmp}{Example}[section]

\newtheorem{rmk}{Remark}[section]

\theoremstyle{remark}

\newcommand\numberthis{\addtocounter{equation}{1}\tag{\theequation}}

\numberwithin{equation}{section}

\newcommand{\bb}[1]{
    \mathbb{#1}
}
\renewcommand{\cal}[1]{
    \mathcal{#1}
}
\renewcommand{\frak}[1]{
    \mathfrak{#1}
}

\newcommand{\wtilde}[1]{
    \widetilde{#1}
}

\newcommand{\eps}{
    \epsilon
}

\newcommand{\del}{
    \partial
}

\newcommand{\hook}{
    \lrcorner\,
}

\newcommand{\inner}[2]{
    \langle #1, #2 \rangle
}
\newcommand{\binner}[2]{
    \big\langle #1, #2 \big\rangle
}

\newcommand{\tr}{
    \text{\normalfont{tr}}
}
\newcommand{\Rm}{
    \text{\normalfont{Rm}}
}

\newcommand{\vol}{
    \,\text{\normalfont{vol}}
}
\newcommand{\Vol}{
    \text{\normalfont{Vol}}
}

\newcommand{\Ric}{
    \text{\normalfont{Ric}}
}
\renewcommand{\div}{
    \text{\normalfont{div}}\,
}

\newcommand{\GL}{
    \text{\normalfont{GL}}
}

\newcommand{\cf}{
    \text{\emph{cf.,}}
}

\newcommand{\sserif}[1]{
    \text{\fontfamily{lmss}\selectfont #1}
}

\title{Local Curvature and Torsion Estimates for Ricci-Harmonic $G_2$-Flows}
 \author{Shubham Dwivedi\thanks{Fachbereich Mathematik, Universit\"{a}t Hamburg, \texttt{shubham.dwivedi@uni-hamburg.de}} \and
 Caleb Suan\thanks{Department of Mathematics, The Chinese University of Hong Kong, \texttt{kwsuan@math.cuhk.edu.hk}}
 }
\date{}

\begin{document}

\maketitle

\begin{abstract}
\label{abstract}
    We prove local curvature and torsion estimates for a class of flows of $G_2$-structures that couple the Ricci flow and the isometric flow under the condition that the Ricci and torsion tensors are bounded along the flow. We also prove a lower bound of order $(\tau-t)^{-1}$ along a sequence for the supremum of $\wtilde{\Lambda} = (|\Ric|^2+|T|^4)^{\frac{1}{2}}$ at a finite singular time on a compact manifold, and a corresponding result for complete solutions when the full curvature and torsion quantity blows up. These yield analogues of results of Kotschwar--Munteanu--Wang \cite{KMW16} regarding the blowing up of $\wtilde{\Lambda}$ on non-compact manifolds with $G_2$-structures and recover results of Li \cite{Li21} and Lotay--Wei \cite{LW17} in the special case of the $G_2$-Laplacian flow. Moreover, we give an  explicit example of a flat solution on the seven-torus showing that a Ricci bound alone does not ensure continuation.
\end{abstract}

\tableofcontents

\section{Introduction}
\label{sect-intro}

In this paper, we shall study a class of flows of $G_2$-structures that have evolution equations of the form
\begin{align}
    \frac{\del}{\del t} \varphi = \Big( - \Ric + T * T \Big) \diamond \varphi + \Big( \div T + T * T \Big) \hook \psi \tag{\ref{eqn-RHF}}
\end{align}
where $*$ denotes a finite linear combination of contractions using the metric $g$ that possibly also involve the differential forms $\varphi$ and $\psi$. These flows are distinguished by the first author, along with Gianniotis and Karigiannis in the theory of general $G_2$-flows \cite{DGK25} as couplings of the Ricci flow and the isometric (or harmonic) flow and we henceforth refer to them collectively as Ricci-harmonic $G_2$-flows. This setup is similar to the situation of the Hermitian curvature flow of Streets--Tian \cite{ST11}, where the higher-order curvature term in the evolution equation is prescribed but the lower-order torsion terms are free to be chosen.

Several well-studied flows in $G_2$-geometry are in this class of flows, such as Bryant's Laplacian flow for closed $G_2$-structures \cite{Bry06}, (an instance of) Grigorian's modified Laplacian coflow for coclosed $G_2$-structures \cite{Gri13}, the Ricci-harmonic flow proposed and studied by the first author and Singhal in \cite{Dwi26, DS26}, and the flows obtained by Gianniotis--Zacharopoulos from the variation of a $G_2$-Hilbert--Einstein functional \cite{GZ26}. The two operators of Gianniotis and Zacharopoulos \cite{GZ26} can also be considered in this way after a change of gauge. We explain in Section~\ref{subsect-special-Ric-like} what happens to the domains of the local estimates in this case. See also \cite{FFLMSE26} for similar families of Ricci-harmonic flows of $G_2$-structures. 

The results of \cite{DGK25} show that Ricci-harmonic flows have short-time existence and existence behaviour on compact manifolds via a DeTurck trick. These flows further fall into the class of ``reasonable" $G_2$-flows studied by Chen \cite{Che18}, who established Shi-type estimates based on the quantity
\begin{align*}
    \Lambda = \big( |\Rm|^2 + |\nabla T|^2 + |T|^4 \big)^{\frac{1}{2}}.
\end{align*}
In particular, as an analogue of Hamilton's long-time existence criterion for the Ricci flow \cite{Ham82}, a ``reasonable" $G_2$-flow on a compact $7$-manifold $M$ encounters a finite-time singularity if and only if $\Lambda$ blows up. The first author was also able to show an analogue of \v{S}e\v{s}um's result \cite{Ses06} for the flow
\begin{align*}
    \frac{\del}{\del t} \varphi = \Big( - \Ric + 3 T^t T - |T|^2 g \Big) \diamond \varphi + \Big( \div T \Big) \hook \psi
\end{align*}
on a compact manifold: a bound on the velocity is sufficient for the extension of the flow \cite[Theorem~5.9]{Dwi26}. Here the velocity bound is a bound on
\begin{align*}
 \big| \Ric-3T^tT+|T|^2g \big|+|\div T|.
\end{align*}
We shall assume separate bounds on $|\Ric|$ and $|T|^2$ in a ball. These control the symmetric part of the velocity by the triangle inequality but do not give an immediate bound on its vector part. Conversely, a bound on the symmetric tensor part of the flow does not separate the two terms.

The extra difficulty in using the local argument of Kotschwar--Munteanu--Wang \cite{KMW16} is already apparent in the evolution of the Riemann curvature tensor $\Rm$. In addition to second derivatives of $\Ric$, one has second derivatives of $T*T$. On integrating by parts, one of the resulting products is $|\nabla\Rm| \cdot |\nabla T| \cdot |T|$. For closed $G_2$-structures one has a formula for $\nabla T$ in terms of curvature and torsion, used in the work of Li \cite{Li21} for the Laplacian flow. However, for general structures the $G_2$-Bianchi identity only gives a difference of derivatives. In Lemma~\ref{lemA} we put a sufficiently large coefficient on $|T|^4$ in one of the integrals. This gives the negative $|\nabla T|^2 \cdot |T|^2$ term the coefficient needed to estimate the product above.

In the sequel, we shall consider the non-compact setting and obtain results akin to the local curvature estimates of Kotschwar--Munteanu--Wang \cite{KMW16} for Ricci-harmonic $G_2$-flows. Our first result is the following:

\begin{restatable}{thm}{thmA}
\label{thmA}
    Let $\varphi(t)$ be a smooth solution to a Ricci-harmonic $G_2$-flow \eqref{eqn-RHF} on $M^7$ defined on $[0,\tau]$. Suppose that there are positive constants $A, K$ and a point $x_0 \in M$ such that the ball $B_{g(0)} (x_0,\frac{A}{\sqrt{K}})$ is compactly contained in $M$ and that
    \begin{align*}
        \wtilde{\Lambda} = \big( |\Ric|^2 + |T|^4 \big)^{\frac{1}{2}} \leq K  \text{ on } B_{g(0)} \Big( x_0, \frac{A}{\sqrt{K}} \Big) \times [0,\tau].
    \end{align*}
    Then there are constants positive constants $C, \alpha, \beta$ depending only on the fixed contractions in the flow, such that
    \begin{align*}
        \big( |\Rm|^2 + |\nabla T|^2 + |T|^4 \big) (x_0,\tau) \leq C e^{C (K\tau + A)} \bigg( 1 + \Big( \frac{\Lambda_0}{K} \Big)^\alpha + \Big( \frac{1}{K\tau} + A^{-2} \Big)^\beta \bigg) \big( K^2 ( 1 + A^{-8} ) + \Lambda_0^2 + K^{-2} \Lambda_0^4 \big)
    \end{align*}
    where
    \begin{align*}
        \Lambda_0 := \sup_{B_{g(0)} (x_0,\frac{A}{\sqrt{K}})} \big( |\Rm|^2 + |\nabla T|^2 + |T|^4 \big)^{\frac{1}{2}} (x,0)
    \end{align*}
\end{restatable}
\begin{rmk} 
For a prescribed radius $r=\frac{A}{\sqrt K}$, we may apply the
theorem with $K_*=\max\{K,r^{-2}\}$ and
$A_*=r\sqrt{K_*}=\max\{A,1\}$. The ball is unchanged and
$\widetilde\Lambda\le K_*$. In this application
\begin{align*}
 K_*^2 A_*^{-8}=r^{-8}K_*^{-2}\le r^{-4},
 \qquad K_*^{-2}\Lambda_0^4\le r^4\Lambda_0^4.
\end{align*}
Thus for fixed $r$ the negative powers of the given upper bound cause
no loss as $K$ decreases to zero. 
\end{rmk}

We see that in Theorem~\ref{thmA} we use the initial supremum of the quantity $\Lambda$. The corollary below bounds $|\Rm|+|\nabla T|$ on a smaller ball after any time $\delta>0$, using \emph{only} the original spacetime bound and the initial $L^5$ average of curvature for the whole class of Ricci-harmonic flows (see Definition~\ref{defn-rhf}).

\begin{restatable}{cor}{corA}
\label{corA}
Let $\varphi(t)$ be a smooth solution to a Ricci-harmonic $G_2$-flow \eqref{eqn-RHF} on $M^7$ defined on $[0,\tau]$. Let $B_r =B_{g(0)}(x_0,r)$, with $\overline{B_r}$ compact and suppose that for some $K>0$,
\begin{align*}
    \wtilde{\Lambda} = \big( |\Ric|^2 + |T|^4 \big)^{\frac{1}{2}} \leq K  \text{ on } B_r \times [0,\tau].
\end{align*}
Then, for any $0<\delta<\tau$, we have
\begin{align*}
 \sup_{B_{\frac r4}\times[\delta,\tau]} (|\Rm|+|\nabla T|)
 &\le K\,D .
\end{align*}
Here the constant $D$ depends only on the lower-order terms of the flow, and
\begin{align*}
 r\sqrt K,\qquad K\tau,\qquad K\delta,\qquad
 \frac{1}{K} \left(\frac{\int_{B_r}|\Rm|^5(x,0) \vol(0)}
 {\Vol_{g(0)}(B_r)}\right)^{\frac{1}{5}}.
\end{align*}
There is no initial norm of $\nabla T$ in this bound.
\end{restatable}

Our second result concerns the rate at which $\wtilde{\Lambda}$ becomes unbounded. This is important as it explains the weakest quantities which blow-up as the flow approaches a finite-time singularity. In the compact case, Chen \cite[Theorem~5.2]{Che18} proved the divergence of the time integral of $\sup_M(|\Ric|+|T|^2)$ at a finite maximal time for for ``reasonable" $G_2$-flows. The rate conclusion in \cite[Theorem~5.3, (76)]{Che18} assumes in addition that
\begin{align*}
 \int_0^\tau(\tau-t) \cdot \sup_M|T|^4\,dt<\infty .
\end{align*}
For the class \eqref{eqn-RHF} we obtain this rate without the last hypothesis. In fact, we show in Example~\ref{ex-flat-rhf} why this distinction matters.

\begin{restatable}{thm}{thmB}
\label{thmB}
    Let $\varphi(t)$ be a smooth solution to a Ricci-harmonic $G_2$-flow \eqref{eqn-RHF} on $M^7\times[0,\tau)$, where $0<\tau<\infty$. Suppose either that $M$ is compact and $\tau$ is a maximal time of existence, or that the metrics are complete and 
    \begin{align*}
 \sup_M\Lambda(\cdot,t)<\infty\quad (t<\tau),\qquad
 \limsup_{t\nearrow\tau}\sup_M\Lambda(\cdot,t)=\infty .
\end{align*} 
Then there are a constant $C>0$, depending only on the flow coefficients, and a sequence $t_i\nearrow\tau$ such that
    \begin{align*}
        \sup_M \wtilde{\Lambda}(x,t_i) = \sup_M \big( |\Ric|^2 + |T|^4 \big)^{\frac{1}{2}} (x,t_i) \geq \frac{C}{\tau - t_i}.
    \end{align*}
\end{restatable}

An important thing to note is that in our results, we are able to forgo needing an a priori bound on $\div T$ and only require $\Ric$ and $T * T$ to be bounded. This is stronger than the usual na\"ive requirement of having the entire velocity of the flow be bounded. The main new idea, as explained above, is to look for an appropriate function which satisfies a differential inequality along the flow so as to apply the De Giorgi--Nash--Moser iteration. This is achieved by showing that we can put arbitrarily large coefficient on the $|T|^4$ term and then obtain integral estimates which allows us to obtain estimates for $\nabla T$. In addition to this, we split the task of bounding $\Lambda$ into two parts: first managing $\Rm$ and the using the acquired bounds to deal with $\nabla T$.

Recall that for closed $G_2$-structures, $|T|^2=-R$ and hence is controlled by $|\Ric|$. As a result, since the Laplacian flow can be formulated as a Ricci-harmonic $G_2$-flow, this ultimately allows us to recover the long-time existence results of Li \cite{Li21} and Lotay-Wei \cite{LW17}.

The paper is organised as follows:
\begin{itemize}
    \item In \S \ref{sect-prelims}, we briefly present some useful preliminaries on $G_2$-geometry and $G_2$-flows;

    \item In \S \ref{sect-evol-eqns}, we compute the evolution equations for several important quantities along a Ricci-harmonic $G_2$-flow;

    \item In \S \ref{sect-loc-curv-tors-ests}, we prove several local integral estimates and how the local boundedness of $\wtilde{\Lambda} = \big( |\Ric|^2 + |T|^4 \big)^{\frac{1}{2}}$ yields a bound on $\Lambda = \big( |\Rm|^2 + |\nabla T|^2 + |T|^4 \big)^{\frac{1}{2}}$;

    \item In \S \ref{sect-blow-up-rate}, we investigate the minimum blow-up rate of the quantity $\wtilde{\Lambda}$ as a Ricci-harmonic $G_2$-flow approaches a finite-time singularity;

    \item Finally, in \S \ref{ref-sect-special-cases}, we consider some special cases of Ricci-harmonic flows and recover the known results for the Laplacian flow.
\end{itemize}

\textbf{Acknowledgements:} The first author acknowledges support by the Deutsche Forschungsgemeinschaft (DFG, German Research Foundation) under Germany’s Excellence Strategy - EXC 2121 "Quantum Universe" - 390833306. The second author thanks Man-Chun Lee and Pak-Yeung Chan for helpful conversations.

\section{Preliminaries on \texorpdfstring{$G_2$}{G2}-Geometry and \texorpdfstring{$G_2$}{G2}-Flows}
\label{sect-prelims}

We first start with some preliminaries on $G_2$-structures and general $G_2$-flows. Our coordinate computations will be done using a local orthonormal frame. We also use the metric to identify vector fields and $1$-forms, and so all indices will be subscripts with repeated indices summed over $1$ to $\dim M = 7$. We take $R_{ijkl}=\langle R(e_i,e_j)e_k,e_l\rangle$, where $R(X,Y)=[\nabla_X,\nabla_Y]-\nabla_{[X,Y]}$, and $\Ric_{jk}=R_{ijki}$. The rough Laplacian is $\Delta=\nabla_i\nabla_i$. In $|T|^2=T_{ij}T_{ij}$ we always take the tensor norm. We differentiate tensors in a fixed coordinate system and evaluate the resulting identities in a frame orthonormal at the point and time under consideration.

Let $M^7$ be an oriented smooth manifold. A $G_2$-structure on $M$ is a non-degenerate $3$-form $\varphi \in \Omega^3$ in the sense that it determines a Riemannian metric $g$ and associated volume form $\vol$ by the formula
\begin{align*}
    (X \hook \varphi) \wedge (Y \hook \varphi) \wedge \varphi = -6 g(X,Y) \vol, \quad X, Y \in \frak{X}.
\end{align*}
The metric and volume form induce a Hodge star operator $\star$ and we denote the dual $4$-form $\psi = \star \varphi$.

A $G_2$-structure yields an orthogonal decomposition (with respect to its induced metric $g$) on the spaces of forms. Explicitly, we have
\begin{align*}
    \Omega^2 = \Omega^2_7 \oplus \Omega^2_{14}, \qquad \Omega^3 = \Omega^3_1 \oplus \Omega^3_7 \oplus \Omega^3_{27}, \qquad \Omega^4 = \Omega^4_1 \oplus \Omega^4_7 \oplus \Omega^4_{27}, \qquad \Omega^5 = \Omega^5_7 \oplus \Omega^5_{14},
\end{align*}
where each space $\Omega^k_l$ has pointwise dimension $l$. This yields an orthogonal decomposition of the space $\cal{T}^2$ of $2$-tensors:
\begin{align*}
    \cal{T}^2 = C^\infty \cdot g \oplus \cal{S}^2_0 \oplus \Omega^2_7 \oplus \Omega^2_{14}.
\end{align*}
We shall also use the following descriptions of some of the spaces $\Omega^k_l$:
\begin{gather*}
    \Omega^2_7 = \{ X \hook \varphi \mid X \in \frak{X}\}, \qquad \Omega^3_1 = \{ f \varphi \mid f \in C^\infty\}, \qquad \Omega^3_7 = \{ X \hook \psi \mid X \in \frak{X}\}, \\
    \Omega^4_1 = \{ f \psi \mid f \in C^\infty\}, \qquad \Omega^4_7 = \{ X^\flat \wedge \varphi \mid X \in \frak{X}\}.
\end{gather*} 

We define a $\diamond$ operator using the infinitesimal action of the group $\GL(7, \bb{R})$ on the space of differential forms. For a $2$-tensor $A$ and a $k$-form $\sigma \in \Omega^k$, this is given in coordinates by
\begin{align*}
    (A \diamond \sigma)_{i_1 i_2 \ldots i_k} = A_{i_1 m} \sigma_{m i_2 i_3 \ldots i_k} - A_{i_2 m} \sigma_{m i_1 i_3 \ldots i_k} + \ldots + (-1)^{k-1} A_{i_k m} \sigma_{m i_1 i_2 \ldots i_{k-1}}.
\end{align*}

When $\sigma$ is chosen to be the $G_2$-structure $\varphi$ itself, the $\diamond$ operator yields isomorphisms between the spaces
\begin{align*}
    C^\infty \cdot g \simeq \Omega^3_1, \qquad \Omega^2_7 \simeq \Omega^3_7, \qquad \cal{S}^2_0 \simeq \Omega^3_{27}
\end{align*}
with $\Omega^2_{14}$ being the kernel exactly. In particular, one can show that
\begin{align*}
    (fg) \diamond \varphi = 3f \varphi, \qquad (X \hook \varphi) \diamond \varphi = - 3 (X \hook \psi)
\end{align*}
As such, we can represent any $3$-form $\gamma$ on $M$ as
\begin{align*}
    h \diamond \varphi + X \hook \psi
\end{align*}
where $h$ is a symmetric $2$-tensor and $X$ is a vector field.

A similar situation occurs when we take $\sigma = \psi$ as we again obtain isomorphisms
\begin{align*}
    C^\infty \cdot g \simeq \Omega^4_1, \qquad \Omega^2_7 \simeq \Omega^4_7, \qquad \cal{S}^2_0 \simeq \Omega^4_{27}
\end{align*}
using the $\diamond$ operator where $\Omega^2_{14}$ is the kernel. Also,
\begin{align*}
    (fg) \diamond \psi = 4 f \psi, \qquad (X \hook \varphi) \diamond \psi = 3 (X^\flat \wedge \varphi)
\end{align*}
and we can represent any $4$-form $\chi$ on $M$ as
\begin{align*}
    h \diamond \psi + X^\flat \wedge \varphi.
\end{align*}

The torsion of a $G_2$-structure $\varphi$ is a measure of how $\varphi$ fails to be parallel with respect to its induced Levi-Civita connection. This is a $2$-tensor $T$ given by
\begin{align}
    \nabla_p \varphi_{ijk} &= T_{pm} \psi_{mijk}. \label{eqn-nabla-varphi}
\end{align}
One can also show that
\begin{align}
    \nabla_p \psi_{ijkl} &= - \Big[ T_{pi} \varphi_{jkl} - T_{pj} \varphi_{ikl} + T_{pk} \varphi_{ijl} - T_{pl} \varphi_{ijk} \Big]. \label{eqn-nabla-psi}
\end{align}

The torsion can also be seen by taking exterior derivatives of $\varphi$ and $\psi$. In particular, we have torsion forms $\tau_0 \in C^\infty$, $\tau_1 \in \Omega^1$, $\tau_2 \in \Omega^2_{14}$, and $\tau_3 \in \Omega^3_{27}$ such that
\begin{align*}
    d\varphi &= \tau_0 \psi + 3 \tau_1 \wedge \varphi + \star \tau_3, \\[5pt]
    d\psi &= 4 \tau_1 \wedge \psi + \star \tau_2.
\end{align*}

Using the decomposition of $\cal{T}^2$, we can relate the torsion tensor $T$ to the torsion forms by
\begin{align*}
    T = \frac{1}{4} \tau_0 g + (\tau_1)^\sharp \hook \varphi - \frac{1}{2} \tau_2 - \tau_3'
\end{align*}
where $\tau_3 \in \Omega^3_{27}$ and $\tau_3' \in \cal{S}^2_0$ are related by the expression
\begin{align*}
    \tau_3 = \tau_3' \diamond \varphi.
\end{align*}

The diffeomorphism invariance of the torsion tensor $T$ yields the so-called $G_2$-Bianchi identity
\begin{align}
    \nabla_i T_{jk} - \nabla_j T_{ik} - T_{ip} T_{jq} \varphi_{pqk} = \frac{1}{2} R_{ijpq} \varphi_{pqk}. \label{eqn-G2-Bianchi}
\end{align}

In \cite{DGK25}, the $G_2$-Bianchi identity was decomposed into several independent representation-theoretic relations. For our purposes, we shall require the following:
\begin{align}
    (\Ric)_{ij} &= \big( \nabla_p T_{iq} \big) \varphi_{pqj} - \big( \nabla_i T_{pq} \big) \varphi_{pqj} - T_{im} T_{mj} + T_{mm} T_{ij} - T_{im} T_{pq} \psi_{mpqj}, \label{eqn-contracted-G2-Bianchi} \\[5pt]
    (\nabla_k T_{mm}) &= (\nabla_m T_{km}) - T_{pq} \varphi_{pqm} T_{km}. \label{eqn-div-T^t-nabla-tr-T}
\end{align}

Using the decomposition of $3$-forms, we can denote a general flow of $G_2$-structures by
\begin{align}
    \frac{\del}{\del t} \varphi = h \diamond \varphi + X \hook \psi. \label{eqn-G2-flow}
\end{align}
where $h$ is a symmetric $2$-tensor and $X$ is a vector field.

The following result of Karigiannis \cite{Kar08} computes the evolution equations of several induced quantities along the $G_2$-flow \eqref{eqn-G2-flow}.

\begin{propn}[\cite{Kar08}]
\label{propn-evol-G2-flow}
    Along a general $G_2$-flow \eqref{eqn-G2-flow}, we have
    {\allowdisplaybreaks
    \begin{align*}
        \frac{\del}{\del t} g_{ij} &= 2 h_{ij}, \numberthis \label{eqn-del_t-g} \\[5pt]
        \frac{\del}{\del t} \psi_{ijkl} &= h_{im} \psi_{mjkl} - h_{jm} \psi_{mikl} + h_{km} \psi_{mijl} - h_{lm} \psi_{mijk} - X_i \varphi_{jkl} + X_j \varphi_{ikl} - X_k \varphi_{ijl} + X_l \varphi_{ijk}, \numberthis \label{eqn-del_t-psi} \\[5pt]
        \frac{\del}{\del t} \vol &= h_{mm} \vol, \numberthis \label{eqn-del_t-vol} \\[5pt]
        \frac{\del}{\del t} \tensor{R}{_i_j_k_l} &= \nabla_i \nabla_k h_{jl} - \nabla_i \nabla_l h_{jk} - \nabla_j \nabla_k h_{il} + \nabla_j \nabla_m h_{il} + \tensor{R}{_i_j_k_m} h_{ml} + \tensor{R}{_i_j_l_m} h_{km}, \numberthis \label{eqn-del_t-Rm} \\[5pt]
        \frac{\del}{\del t} (\Ric)_{ij} &= \nabla_m \nabla_i h_{jm} + \nabla_m \nabla_j h_{im} - \nabla_m \nabla_m h_{ij} - \nabla_i \nabla_j h_{mm}, \numberthis \label{eqn-del_t-Ric} \\[5pt]
        \frac{\del}{\del t} T_{ij} &= (\nabla_p h_{qi}) \varphi_{pqj} + (\nabla_i X_j) + T_{im} h_{mj} + T_{im} X_r \varphi_{rmj}, \numberthis \label{eqn-del_t-T} \\[5pt]
        \frac{\del}{\del t} \big( \nabla_m T_{ij} \big) &= \nabla_m \big[ (\nabla_p h_{qi}) \varphi_{pqj} + (\nabla_i X_j) + T_{il} h_{lj} + T_{il} X_r \varphi_{rlj} \big] \\*
        &\qquad - \big[ (\nabla_m h_{il}) + (\nabla_i h_{ml}) - (\nabla_l h_{mi}) \big] T_{lj} - \big[ (\nabla_m h_{jl}) + (\nabla_j h_{ml}) - (\nabla_l h_{mj}) \big] T_{il}. \numberthis \label{eqn-del_t-nabla-T}
    \end{align*}
    }
\end{propn}

The evolution equation \eqref{eqn-del_t-psi} can be reversed in the sense that the flow
\begin{align*}
    \frac{\del}{\del t} \varphi = h \diamond \varphi + X \hook \psi
\end{align*}
on the $3$-form $\varphi$ induces the flow
\begin{align*}
    \frac{\del}{\del t} \psi = h \diamond \varphi - X^\flat \wedge \varphi
\end{align*}
on the $4$-form $\psi$ and vice versa (assuming a consistent choice of orientation).

We shall use the result of Proposition \ref{propn-evol-G2-flow} to deal with the time derivatives of important quantities, however one should still be wary when differentiating other contractions (such as squared norms) with respect to time.

\section{Evolution Equations for Ricci-Harmonic \texorpdfstring{$G_2$}{G2}-Flows}
\label{sect-evol-eqns}

\begin{defn}\label{defn-rhf}
    A Ricci-harmonic $G_2$-flow is a flow of $G_2$-structures with evolution equation of the form
    \begin{align}
        \frac{\del}{\del t} \varphi = \Big( - \Ric + \cal{A} \Big) \diamond \varphi + \Big( \div T + \cal{B} \Big) \hook \psi \tag{$\star$} \label{eqn-RHF}
    \end{align}
   where $\mathcal A$ is a symmetric $2$-tensor and $\mathcal B$ is a vector field. Both are fixed quadratic expressions in $T$, with constant coefficients and throughout we identify $\mathcal B$ and its metric dual.
    
    Here we use $*$ to denote a finite linear combination of contractions using the metric $g$, possibly involving the forms $\varphi$ and $\psi$.
\end{defn}

\begin{rmk}
    Due to the expressions \eqref{eqn-nabla-varphi} and \eqref{eqn-nabla-psi}, taking covariant derivatives of $*$ introduces an additional term with an extra factor of $T$.  Thus, for example, we have the following estimates
\begin{align*}
 |\mathcal A|+|\mathcal B|&\le C|T|^2,\\
 |\nabla\mathcal A|+|\nabla\mathcal B|&\le C\big(|\nabla T| \cdot |T| +|T|^3\big),\\
 |\nabla^2\mathcal A|+|\nabla^2\mathcal B|
 &\le C\big(|\nabla^2T| \cdot |T| +|\nabla T|^2+|\nabla T| \cdot |T|^2 +|T|^4\big).
\end{align*}
We shall keep all the terms in these bounds since we allow contractions with $\varphi$ and $\psi$.
\end{rmk}

In order to compute our local estimates, we require schematic expressions for certain quantities along the flow \eqref{eqn-RHF} which we can obtain using Proposition \ref{propn-evol-G2-flow}.

\begin{propn}
\label{propn-del_t-Delta-RHF}
    Along a Ricci-harmonic flow \eqref{eqn-RHF}, we have
    {\allowdisplaybreaks
    \begin{align*}
        \Big( \frac{\del}{\del t} - \Delta \Big) \Rm &= \nabla^2 \cal{A} + \Rm * \Rm + \Rm * \cal{A}, \numberthis \label{eqn-del_t-Delta-Rm} \\[5pt]
        \Big( \frac{\del}{\del t} - \Delta \Big) \Ric &= \nabla^2 \cal{A} + \Ric * \Rm, \numberthis \label{eqn-del_t-Delta-Ric} \\[5pt]
        \Big( \frac{\del}{\del t} - \Delta \Big) T &= \Rm * T + \nabla T * T + T * T * T, \numberthis \label{eqn-del_t-Delta-T} \\[5pt]
        \Big( \frac{\del}{\del t} - \Delta \Big) \nabla T &= \nabla \Rm * T + \nabla^2 T * T \\*
        &\qquad + \Rm * \nabla T + \nabla T * \nabla T + \Rm * T * T + \nabla T * T * T + T * T * T * T. \numberthis \label{eqn-del_t-Delta-nabla-T}
    \end{align*}
    }
\end{propn}

\begin{proof}
    We apply the formulae from Proposition \ref{propn-evol-G2-flow} using
    \begin{align*}
        h = - \Ric + \cal{A} \text{ and } X = \div T + \cal{B}.
    \end{align*}

    Since the metric evolves by the Ricci flow plus $T * T$, \eqref{eqn-del_t-Delta-Rm} - \eqref{eqn-del_t-Delta-Ric} follow from standard expressions for the Ricci flow (see for example \cite{CK12, Top10}) once we factor in the extra terms.

    For \eqref{eqn-del_t-Delta-T} - \eqref{eqn-del_t-Delta-nabla-T}, we use the Ricci identity and the $G_2$-Bianchi identity \eqref{eqn-G2-Bianchi} to rewrite the expression for the Laplacian before comparing with the respective evolution equations. The computations are similar to ones seen in \cite{Dwi26}.

    We can check that
    \begin{align*}
        \Delta T_{ij} &= \nabla_p \nabla_p T_{ij} \\
        &= \nabla_p \nabla_i T_{pj} + \nabla_p \big( T_{pr} T_{is} \varphi_{rsj} \big) + \frac{1}{2} \nabla_p \big( R_{pirs} \varphi_{rsj} \big) \\
        &= \nabla_i \nabla_p T_{pj} + R_{ippl} T_{lj} + R_{ipjl} T_{pl} + \nabla_p \big( T_{pr} T_{is} \varphi_{rsj} \big) \\
        &\qquad + \frac{1}{2} \big( \nabla_s (\Ric)_{ir} - \nabla_r (\Ric)_{is} \big) \varphi_{rsj} + \frac{1}{2} R_{pirs} T_{pl} \psi_{lrsj} \\
        &= \nabla_i (\div T)_j - \big( \nabla_p (\Ric)_{qi} \big) \varphi_{pqj} \\
        &\qquad + R_{ippl} T_{lj} + R_{ipjl} T_{pl} + \nabla_p \big( T_{pr} T_{is} \varphi_{rsj} \big) + \frac{1}{2} R_{pirs} T_{pl} \psi_{lrsj} \\
        &= \nabla_i (\div T)_j - \big( \nabla_p (\Ric)_{qi} \big) \varphi_{pqj} + \Rm * T + \nabla T * T + T * T * T
    \end{align*}

    Similarly, we have
    \begin{align*}
        \Delta \big(\nabla_m T_{ij} \big) &= \nabla_p \nabla_p \nabla_m T_{ij} \\
        &= \nabla_p \nabla_m \nabla_p T_{ij} + \nabla_p \big( R_{mpil} T_{lj} + R_{mpjl} T_{il} \big) \\
        &= \nabla_m \nabla_p \nabla_p T_{ij} + R_{mppl} \big( \nabla_l T_{ij} \big) + R_{mpil} \big( \nabla_p T_{lj} \big) + R_{mpjl} \big( \nabla_p T_{il} \big) + \nabla_p \big( R_{mpil} T_{lj} + R_{mpjl} T_{il} \big) \\
        &= \nabla_m \nabla_p \nabla_i T_{pj} + \nabla_m \nabla_p \big( T_{pr} T_{is} \varphi_{rsj} \big) + \frac{1}{2} \nabla_m \nabla_p \big( R_{pirs} \varphi_{rsj} \big) \\
        &\qquad + R_{mppl} \big( \nabla_l T_{ij} \big) + R_{mpil} \big( \nabla_p T_{lj} \big) + R_{mpjl} \big( \nabla_p T_{il} \big) + \nabla_p \big( R_{mpil} T_{lj} + R_{mpjl} T_{il} \big) \\
        &= \nabla_m \nabla_i \nabla_p T_{pj} + \nabla_m \big( R_{ippl} T_{lj} + R_{ipjl} T_{pl} \big) \\
        &\qquad + \nabla_m \nabla_p \big( T_{pr} T_{is} \varphi_{rsj} \big) + \frac{1}{2} \nabla_m \big( \big[ \nabla_s (\Ric)_{ir} - \nabla_r (\Ric)_{is} \big] \varphi_{rsj} + R_{pirs} T_{pl} \psi_{lrsj} \big) \\
        &\qquad + R_{mppl} \big( \nabla_l T_{ij} \big) + R_{mpil} \big( \nabla_p T_{lj} \big) + R_{mpjl} \big( \nabla_p T_{il} \big) + \nabla_p \big( R_{mpil} T_{lj} + R_{mpjl} T_{il} \big) \\
        &= \nabla_m \nabla_i (\div T)_j - \nabla_m \big[ \big( \nabla_p (\Ric)_{qi} \big) \varphi_{pqj} \big] \\
        &\qquad + \nabla_m \nabla_p \big( T_{pr} T_{is} \varphi_{rsj} \big) - \big( \nabla_p (\Ric)_{qi} \big) T_{ml} \psi_{lpqj} + \frac{1}{2} \nabla_m \big( R_{pirs} T_{pl} \psi_{lrsj} \big) + \nabla_m \big( R_{ippl} T_{lj} + R_{ipjl} T_{pl} \big) \\
        &\qquad + R_{mppl} \big( \nabla_l T_{ij} \big) + R_{mpil} \big( \nabla_p T_{lj} \big) + R_{mpjl} \big( \nabla_p T_{il} \big) + \nabla_p \big( R_{mpil} T_{lj} + R_{mpjl} T_{il} \big) \\
        &= \nabla_m \nabla_i (\div T)_j - \nabla_m \big[ \big( \nabla_p (\Ric)_{qi} \big) \varphi_{pqj} \big] + \nabla \Rm * T + \nabla^2 T * T \\
        &\qquad + \Rm * \nabla T + \nabla T * \nabla T + \Rm * T * T + \nabla T * T * T + T * T * T * T.
    \end{align*}

    We also see from \eqref{eqn-del_t-T}, \eqref{eqn-del_t-nabla-T} that
    \begin{align*}
        \frac{\del}{\del t} T_{ij} &= \nabla_i (\div T)_j - \big( \nabla_p (\Ric)_{qi} \big) \varphi_{pqj} + \Ric * T + \nabla T * T + T * T * T, \\[5pt]
        \frac{\del}{\del t} \big( \nabla_m T_{ij} \big) &= \nabla_m \nabla_i (\div T)_j - \nabla_m \big[ \big( \nabla_p (\Ric)_{qi} \big) \varphi_{pqj} \big] + \nabla \Ric * T + \nabla^2 T * T \\
        &\qquad + \Ric * \nabla T + \nabla T * \nabla T + \nabla T * T * T + T * T * T * T.
    \end{align*}

    The result follows by comparing the appropriate pairs of expressions. 
\end{proof}

As a corollary, we have expressions for the squared norm of certain quantities in terms of the heat operator plus some excess terms.

\begin{restatable}{cor}{cor-sq-norm-RHF}
\label{cor-sq-norm-RHF}
    Along a Ricci-harmonic flow \eqref{eqn-RHF}, we have
    {\allowdisplaybreaks
    \begin{align*}
        |\nabla \Rm|^2 &= \frac{1}{2} \Big( \Delta - \frac{\del}{\del t} \Big) |\Rm|^2 + \nabla^2 \cal{A} * \Rm + \Rm * \Rm * \Rm + \Rm * \Rm * \cal{A}, \numberthis \label{eqn-nabla-Rm^2} \\[5pt]
        |\nabla \Ric|^2 &= \frac{1}{2} \Big( \Delta - \frac{\del}{\del t} \Big) |\Ric|^2 + \nabla^2 \cal{A} * \Ric + \Ric * \Ric * \Rm + \Ric * \Ric * \cal{A}, \numberthis \label{eqn-nabla-Ric^2} \\[5pt]
        |\nabla T|^2 &= \frac{1}{2} \Big( \Delta - \frac{\del}{\del t} \Big) |T|^2 + \Rm * T * T + \nabla T * T * T + T * T * T * T, \numberthis \label{eqn-nabla-T^2} \\[5pt]
        |\nabla^2 T|^2 &= \frac{1}{2} \Big( \Delta - \frac{\del}{\del t} \Big) |\nabla T|^2 + \nabla \Rm * \nabla T * T + \nabla^2 T * \nabla T * T \\*
        &\qquad + \Rm * \nabla T * \nabla T + \nabla T * \nabla T * \nabla T \\*
        &\qquad + \Rm * \nabla T * T * T + \nabla T * \nabla T * T * T + \nabla T * T * T * T * T. \numberthis \label{eqn-nabla^2-T^2}
    \end{align*}
    }
\end{restatable}

Using \eqref{eqn-nabla-T^2}, we can also see that
\begin{align*}
    2 |\nabla T|^2 \cdot |T|^2 &\leq \frac{1}{2} \Big( \Delta - \frac{\del}{\del t} \Big) |T|^4 + \Rm * T * T * T * T + \nabla T * T * T * T * T + T * T * T * T * T * T. \numberthis \label{eqn-nabla-T^2-T^2}
\end{align*}

We require a few additional expressions for the evolution of the squared norms of $\Rm$, $\nabla T$, and  $T * T$:

\begin{propn}
\label{propn-del_t-Rm^2-nabla-T^2-RHF}
    Along a Ricci-harmonic flow \eqref{eqn-RHF}, we have
    \begin{align*}
        \frac{\del}{\del t} |\Rm|^2 &= \nabla^2 \Ric * \Rm + \nabla^2 \cal{A} * \Rm + \Ric * \Rm * \Rm + \Rm * \Rm * \cal{A} \numberthis \label{eqn-del_t-Rm^2} \\[5pt]
        \frac{\del}{\del t} |T|^4 &= \nabla^2 T * T * T * T + \nabla \Ric * T * T * T + \nabla T * T * T * T * T \\ &\qquad + \Ric * T * T * T * T + T * T * T * T * T * T, \numberthis \label{eqn-del_t-T^4} \\[5pt]
        \frac{\del}{\del t} |\nabla T|^2 &= \nabla^2 \Ric * \nabla T + \nabla^3 T * \nabla T + \nabla \Ric * \nabla T * T + \nabla^2 T * \nabla T * T \\
        &\qquad + \Ric * \nabla T * \nabla T + \nabla T * \nabla T * \nabla T + \nabla T * \nabla T * T * T + \nabla T * T * T * T * T. \numberthis \label{eqn-del_t-nabla-T^2}
    \end{align*}
\end{propn}

\begin{proof}
    These follow from plugging in $h = - \Ric + \cal{A}$ and $X = \div T + \cal{B}$ into \eqref{eqn-del_t-Rm} and \eqref{eqn-del_t-T}.
\end{proof}

\section{Local Curvature and Torsion Estimates}
\label{sect-loc-curv-tors-ests}

With our evolution equations in tow, we will now prove Lemmas \ref{lemC} and \ref{lemD}, which are the respective Ricci-harmonic $G_2$-analogues of Propositions 2 and 1 from \cite{KMW16}.

Since we are not assuming any a priori bounds on $\div T$, we have to do this in two steps, first tackling $\Rm$, and then using those results to manage $\nabla T$.

As we will be computing $L^p$ norms, we shall use $C$ to denote a generic constant that depends on $p$ (and the particular choice of lower-order terms $\cal{A}$ and $\cal{B}$ in the flow). This constant may change from line to line but importantly is independent of time. At certain points, we may need to fix a particular generic constant and will denote this by using subscripts. We explain the convention for the integrations by parts. A product with $*$ inside an integral denotes a \emph{signed} sum of contractions, including their numerical coefficients. If the sum is preceded by $C$, the coefficients divided by $C$ are bounded. It does not denote the product of the norms. In particular, we first integrate a second derivative by parts in its original contraction, and only then take absolute values. In coordinates, the rule used below is
\begin{align*}
 \int_M f P^{ij\alpha\beta}(\nabla_i\nabla_j S)_\alpha H_\beta\,dV_t
 ={}&-\int_M (\nabla_i f)P^{ij\alpha\beta}(\nabla_j S)_\alpha H_\beta\,dV_t-\int_M f(\nabla_i P^{ij\alpha\beta})(\nabla_j S)_\alpha H_\beta\,dV_t \\
 & \quad -\int_M fP^{ij\alpha\beta}(\nabla_j S)_\alpha\nabla_i H_\beta\,dV_t ,
\end{align*}
where $\alpha,\beta$ are strings of tensor indices. We use the product rule on $f$ whenever it includes a cutoff. This identity holds for compactly supported Lipschitz $f$ by the weak derivative formula. Thus only first derivatives of the cutoffs will occur. All cutoff functions are fixed in time, take values in $[0,1]$, and $K(t)>0$. The value of $K$ used outside a derivative is always its value at the time in question.

The next lemma is one of the technical hearts of the paper. It's proof is a bit long but that is only because we show all the details.

\subsection{\texorpdfstring{$L^p$}{Lp}-Boundedness of \texorpdfstring{$\Rm$}{Rm}}
\label{subsect-L^p-Rm}

\begin{restatable}{lem}{lemA}
\label{lemA}
    Let $\varphi(t)$ be a smooth solution to a Ricci-harmonic flow \eqref{eqn-RHF} on $M^7$ defined on $[0,\tau]$. Suppose that we have the uniform bound
    \begin{align*}
        \sup_\Omega \wtilde{\Lambda} = \sup_\Omega \big( |\Ric|^2 + |T|^4 \big)^{\frac{1}{2}} \leq K(t)
    \end{align*}
    on some open $\Omega \subset M$ with $K(t)>0$ for $0\le t\le\tau$. Let $\rho:\Omega\to[0,1]$ be a time-independent Lipschitz function compactly supported in $\Omega$. Then, for any $p \geq \frac{5}{2}$, there exist positive constants $C_1$, $C_2$, $C_3$ and $\lambda_p\ge1$ depending on $p$ (and the lower-order terms in the flow) such that
    \begin{align*}
        &\frac{\del}{\del t} \bigg( \int_M \big( |\Rm|^2 + |T|^4 \big)^p \cdot \rho^{6p} \vol \bigg) + \frac{1}{K} \frac{\del}{\del t} \bigg( \int_M |\Ric|^2 \cdot \big( |\Rm|^2 + |T|^4 \big)^{p-\frac{1}{2}} \cdot \rho^{6p} \vol \bigg) \\
        &\qquad + C_1 \frac{\del}{\del t} \bigg( \int_M |T|^2 \cdot \big( |\Rm|^2 + |T|^4 \big)^{p-\frac{1}{2}} \cdot \rho^{6p} \vol \bigg) + C_2 K \frac{\del}{\del t} \bigg( \int_M \left( |\Rm|^2 + \lambda_p |T|^4 \right)^{p-\frac{1}{2}} \cdot \rho^{6p} \vol \bigg)\\
        &\leq C_3 K \int_M \big( |\Rm|^2 + |T|^4 \big)^{p-\frac{1}{2}} \cdot |\nabla \rho|^2 \cdot \rho^{6p-2} \vol + C_3 K \int_M \big( |\Rm|^2 + |T|^4 \big)^p \cdot \rho^{6p} \vol.
    \end{align*}
\end{restatable}

\begin{proof}
The first integral is the one we want to bound. When we differentiate it, two types of gradient integrals occur. We denote them by $\mathbf I$ and $\mathbf {II}$ in \eqref{eqn-aux_2}. The next two integrals in the statement will control $\mathbf I$, and the last integral will control $\mathbf {II}$. The coefficient $\lambda_p$ is needed only in this last step.

    We compute using \eqref{eqn-del_t-Rm^2} and \eqref{eqn-del_t-T^4} that
    \begin{align*}
        &\frac{\del}{\del t} \bigg( \int_M \big( |\Rm|^2 + |T|^4 \big)^p \cdot \rho^{6p} \vol \bigg) \\
        &= \int_M \Big( \frac{\del}{\del t} \big( |\Rm|^2 + |T|^4 \big)^p \Big) \cdot \rho^{6p} \vol + \int_M \big( |\Rm|^2 + |T|^4 \big)^p \cdot \big( \Ric + T * T \big) \cdot \rho^{6p} \vol \\
        &\leq C \int_M \big( |\Rm|^2 + |T|^4 \big)^{p-1} \cdot \big ( \nabla^2 \Ric * \Rm + \nabla^2 \cal{A} * \Rm \big) \cdot \rho^{6p} \vol \\
        &\qquad + C \int_M \big( |\Rm|^2 + |T|^4 \big)^{p-1} \cdot \big( \nabla^2 T * T * T * T \big) \cdot \rho^{6p} \vol \\
        &\qquad + C \int_M \big( |\Rm|^2 + |T|^4 \big)^{p-1} \cdot \big( \nabla \Ric * T * T * T + \nabla T * T * T * T * T \big) \cdot \rho^{6p} \vol \\
        &\qquad + C \int_M \big( |\Rm|^2 + |T|^4 \big)^{p-1} \cdot \big ( \Ric * \Rm * \Rm + \Rm * \Rm * \cal{A} \\
        &\qquad \qquad \qquad \qquad \qquad \qquad \qquad \qquad + \Ric * T * T * T * T + T * T * T * T * T * T \big) \cdot \rho^{6p} \vol \\
        &\qquad + CK \int_M \big( |\Rm|^2 + |T|^4 \big)^p \cdot \rho^{6p} \vol. \numberthis \label{eqn-aux_1}
    \end{align*}

    For the first term in \eqref{eqn-aux_1}, we integrate by parts and use Young's inequality to get
    {\allowdisplaybreaks
    \begin{align*}
        &C \int_M \big( |\Rm|^2 + |T|^4 \big)^{p-1} \cdot \big ( \nabla^2 \Ric * \Rm + \nabla^2 \cal{A} * \Rm \big) \cdot \rho^{6p} \vol \\*
        &= C \int_M \big( |\Rm|^2 + |T|^4 \big)^{p-1} \cdot \big( \nabla \Ric * \nabla \Rm + \nabla \cal{A} * \nabla \Rm \big) \cdot \rho^{6p} \vol \\*
        &\qquad + C \int_M \big( |\Rm|^2 + |T|^4 \big)^{p-1} \cdot \big( \nabla \Ric * \Rm * T + \nabla \cal{A} * \Rm * T \big) \cdot \rho^{6p} \vol \\*
        &\qquad + C \int_M \big( |\Rm|^2 + |T|^4 \big)^{p-1} \cdot \big( \nabla \Ric * \Rm + \nabla \cal{A} * \Rm \big) * \nabla \rho^{6p} \vol \\*
        &\qquad + C \int_M \nabla \big( |\Rm|^2 + |T|^4 \big)^{p-1} \cdot \big( \nabla \Ric * \Rm + \nabla \cal{A} * \Rm \big) \cdot \rho^{6p} \vol \\
        &\leq \frac{1}{2K} \int_M |\nabla \Ric|^2 \cdot \big( |\Rm|^2 + |T|^4 \big)^{p-\frac{1}{2}} \cdot \rho^{6p} \vol + C \int_M |\nabla T|^2 \cdot \big( |\Rm|^2 + |T|^4 \big)^{p-\frac{1}{2}} \cdot \rho^{6p} \vol \\*
        &\qquad + CK \int_M \big( |\nabla \Rm|^2 + 2 |\nabla T|^2 \cdot |T|^2 \big) \cdot \big( |\Rm|^2 + |T|^4 \big)^{p-\frac{3}{2}} \cdot \rho^{6p} \vol \\*
        &\qquad + CK \int_M \big( |\Rm|^2 + |T|^4 \big)^{p-\frac{1}{2}} \cdot |\nabla \rho|^2 \cdot \rho^{6p-2} \vol + CK \int_M \big( |\Rm|^2 + |T|^4 \big)^p \cdot \rho^{6p} \vol.
    \end{align*}
    }

    In the above, we have used that
    \begin{align*}
   |\nabla \cal{A}| & \leq C \big( |\nabla T| \cdot |T| + |T|^3 \big), \\[5pt]
       |\nabla \big( |\Rm|^2 + |T|^4 \big)^{p-1}| & \leq C \big( |\Rm|^2 + |T|^4 \big)^{p-2} \cdot \big( |\nabla \Rm| \cdot |\Rm| + |\nabla T| \cdot |T|^3 \big).
    \end{align*}

    The second term in \eqref{eqn-aux_1} can similarly be bounded above by
    {\allowdisplaybreaks
    \begin{align*}
        &C \int_M \big( |\Rm|^2 + |T|^4 \big)^{p-1} \cdot \big ( \nabla^2 T * T * T * T  \big) \cdot \rho^{6p} \vol \\*
        &= C \int_M \big( |\Rm|^2 + |T|^4 \big)^{p-1} \cdot \big( \nabla T * \nabla T * T * T \big) \cdot \rho^{6p} \vol \\*
        &\qquad + C \int_M \big(|\Rm|^2 + |T|^4 \big)^{p-1} \cdot \big( \nabla T * T * T * T * T \big) \cdot \rho^{6p} \vol \\*
        &\qquad + C \int_M \big( |\Rm|^2 + |T|^4 \big)^{p-1} \cdot \big( \nabla T * T * T * T \big) * \nabla \rho^{6p} \vol \\*
        &\qquad + C \int_M \nabla \big( |\Rm|^2 + |T|^4 \big)^{p-1} \cdot \big( \nabla T * T * T * T \big) \cdot \rho^{6p} \vol \\
        &\leq C \int_M |\nabla T|^2 \cdot \big( |\Rm|^2 + |T|^4 \big)^{p-\frac{1}{2}} \cdot \rho^{6p} \vol \\*
        &\qquad + CK \int_M \big( |\nabla \Rm|^2 + 2 |\nabla T|^2 \cdot |T|^2 \big) \cdot \big( |\Rm|^2 + |T|^4 \big)^{p-\frac{3}{2}} \cdot \rho^{6p} \vol \\*
        &\qquad + CK \int_M \big( |\Rm|^2 + |T|^4 \big)^{p-\frac{1}{2}} \cdot |\nabla \rho|^2 \cdot \rho^{6p-2} \vol + CK \int_M \big( |\Rm|^2 + |T|^4 \big)^p \cdot \rho^{6p} \vol.
    \end{align*}
    }

    The remaining terms can be managed by Young's inequality and our assumption on $\Ric$ and $T * T$.
    
    As such we get
    \begin{align*}
        &\frac{\del}{\del t} \bigg( \int_M \big( |\Rm|^2 + |T|^4 \big)^p \cdot \rho^{6p} \vol \bigg) \\
        &\leq \underbrace{\frac{1}{K} \int_M |\nabla \Ric|^2 \cdot \big( |\Rm|^2 + |T|^4 \big)^{p-\frac{1}{2}} \cdot \rho^{6p} \vol + C_1 \int_M |\nabla T|^2 \cdot \big( |\Rm|^2 + |T|^4 \big)^{p-\frac{1}{2}} \cdot \rho^{6p} \vol}_{\mathbf{I}} \\
        &\qquad + C \underbrace{K \int_M \big( |\nabla \Rm|^2 + 2 |\nabla T|^2 \cdot |T|^2 \big) \cdot \big( |\Rm|^2 + |T|^4 \big)^{p-\frac{3}{2}} \cdot \rho^{6p} \vol}_{\mathbf{II}} \\
        &\qquad + CK \int_M \big( |\Rm|^2 + |T|^4 \big)^{p-\frac{1}{2}} \cdot |\nabla \rho|^2 \cdot \rho^{6p-2} \vol + CK \int_M \big( |\Rm|^2 + |T|^4 \big)^p \cdot \rho^{6p} \vol. \numberthis \label{eqn-aux_2}
    \end{align*}

    We now use the expressions from Corollary \ref{cor-sq-norm-RHF} to estimate terms $\mathbf{I}$ and $\mathbf{II}$.

    For $\mathbf{I}$, we first use \eqref{eqn-nabla-Ric^2} to get
    {\allowdisplaybreaks
    \begin{align*}
        \mathbf{I} &= \frac{1}{K} \int_M |\nabla \Ric|^2 \cdot \big( |\Rm|^2 + |T|^4 \big)^{p-\frac{1}{2}} \cdot \rho^{6p} \vol + C_1 \int_M |\nabla T|^2 \cdot \big( |\Rm|^2 + |T|^4 \big)^{p-\frac{1}{2}} \cdot \rho^{6p} \vol \\*
        &\leq \frac{1}{2K} \int_M \bigg( \Big( \Delta - \frac{\del}{\del t} \Big) |\Ric|^2 \bigg) \cdot \big( |\Rm|^2 + |T|^4 \big)^{p-\frac{1}{2}} \cdot \rho^{6p} \vol \\*
        &\qquad + \frac{C}{K} \int_M \big( |\Rm|^2 + |T|^4 \big)^{p-\frac{1}{2}} \cdot \big( \nabla^2 \cal{A} * \Ric \big) \cdot \rho^{6p} \vol \\*
        &\qquad + \frac{C}{K} \int_M \big( |\Rm|^2 + |T|^4 \big)^{p-\frac{1}{2}} \cdot \big( \Ric * \Ric * \Rm + \Ric * \Ric * \cal{A} \big) \cdot \rho^{6p} \vol \\*
        &\qquad + C_1 \int_M |\nabla T|^2 \cdot \big( |\Rm|^2 + |T|^4 \big)^{p-\frac{1}{2}} \cdot \rho^{6p} \vol \\
        &\leq - \frac{1}{2K} \int_M \binner{ \nabla |\Ric|^2}{ \nabla \big( |\Rm|^2 + |T|^4 \big)^{p-\frac{1}{2}}} \cdot \rho^{6p} \vol - \frac{1}{2K} \int_M \binner{\nabla |\Ric|^2}{\nabla \rho^{6p}} \cdot \big( |\Rm|^2 + |T|^4 \big)^{p-\frac{1}{2}} \vol \\*
        &\qquad - \frac{1}{2K} \frac{\del}{\del t} \bigg( \int_M |\Ric|^2 \cdot \big( |\Rm|^2 + |T|^4 \big)^{p-\frac{1}{2}} \cdot \rho^{6p} \vol \bigg) + \frac{1}{2K} \int_M |\Ric|^2 \cdot \Big( \frac{\del}{\del t} \big( |\Rm|^2 + |T|^4 \big)^{p-\frac{1}{2}} \Big) \cdot \rho^{6p} \vol \\*
        &\qquad + \frac{\alpha}{K} \int_M |\nabla \Ric|^2 \cdot \big( |\Rm|^2 + |T|^4 \big)^{p-\frac{1}{2}} \cdot \rho^{6p} \vol + C \int_M |\nabla T|^2 \cdot \big( |\Rm|^2 + |T|^4 \big)^{p-\frac{1}{2}} \cdot \rho^{6p} \vol \\*
        &\qquad + CK \int_M \big( |\nabla \Rm|^2 + 2 |\nabla T|^2 \cdot |T|^2 \big) \cdot \big( |\Rm|^2 + |T|^4 \big)^{p-\frac{3}{2}} \cdot \rho^{6p} \vol \\*
        &\qquad + CK \int_M \big( |\Rm|^2 + |T|^4 \big)^{p-\frac{1}{2}} \cdot |\nabla \rho|^2 \cdot \rho^{6p-2} \vol + CK \int_M \big( |\Rm|^2 + |T|^4 \big)^p \cdot \rho^{6p} \vol \numberthis \label{eqn-aux-I}
    \end{align*}
    }
where $\alpha$ is a positive constant from applying Young's inequality and the $\nabla^2 \cal{A} * \Ric$ term was dealt with via integration by parts like before. For clarity, we explain the occurrence of $\alpha$ in \eqref{eqn-aux-I}. Let us use the notation 
\begin{align}\label{eq:wandG}
 w=\big(|\Rm|^2+|T|^4\big)^{\frac 12},\qquad
 G=|\nabla\Rm|+|\nabla T| \cdot |T|.
\end{align} 
In differentiating the integral in time, the volume term is at most
$C K^{-1}|\Ric|^2 \cdot w^{2p-1} \cdot w\le CKw^{2p}$ in the integrand, apart from the cutoff. The algebraic terms obey the same bound, as $|\mathcal A|+|\Rm|\le Cw$.
For the second derivatives of $\mathcal A$, use the integration by parts formula explained in the beginning of the section with $S=\mathcal A$, $H=\Ric$, $f=K^{-1}w^{2p-1}\rho^{6p}$. There are four contributions:
\begin{align*}
 &\frac{C}K|\nabla\mathcal A| \cdot |\nabla\Ric| \cdot w^{2p-1} \cdot \rho^{6p},\qquad \frac{C}K|\nabla\mathcal A| \cdot |\Ric| \cdot w^{2p-1} \cdot |T| \rho^{6p}, \\ 
 &\qquad \frac CK|\nabla\mathcal A| \cdot |\Ric| \cdot w^{2p-2} \cdot G \cdot \rho^{6p}, \qquad \frac CK|\nabla\mathcal A| \cdot |\Ric| \cdot w^{2p-1} \cdot |\nabla\rho| \cdot \rho^{6p-1}.
\end{align*}
The first is at most
\begin{align*}
 \frac{\alpha}K|\nabla\Ric|^2 \cdot w^{2p-1} \cdot \rho^{6p}
  +\frac{C_\alpha}K|\nabla\mathcal A|^2 \cdot w^{2p-1} \cdot \rho^{6p}
 \le\frac{\alpha}K|\nabla\Ric|^2 \cdot w^{2p-1} \cdot \rho^{6p}
  +C_\alpha\big(|\nabla T|^2+Kw\big) \cdot w^{2p-1} \cdot \rho^{6p}.
\end{align*}
In the last three, cancel $\frac{|\Ric|}{K}\le1$, then take out
$\frac{1}{\sqrt{K}} |\nabla\mathcal A|w^{p-\frac 12}\rho^{3p}$. Its square was just estimated. The other three squares are bounded by $CK w^{2p} \cdot \rho^{6p}$, $CK w^{2p-3} \cdot G^2 \cdot \rho^{6p}$ and $CKw^{2p-1} \cdot |\nabla\rho|^2 \cdot \rho^{6p-2}$. This proves the asserted bound for every $\alpha>0$.

In the next two equations concerning the inner product terms in \eqref{eqn-aux-I}, the common first factor is $\frac{1}{\sqrt{K}} |\nabla \Ric| \cdot w^{p-\frac 12} \cdot \rho^{3p}$. The remainders use $\frac{|\Ric|^2}{K}\le K$.

We can bound the first inner product term in \eqref{eqn-aux-I} by
    \begin{align*}
        &-\frac{1}{2K} \int_M \binner{ \nabla |\Ric|^2}{\nabla \big( |\Rm|^2 + |T|^4 \big)^{p-\frac{1}{2}}} \cdot \rho^{6p} \vol \\
        &\leq \frac{C}{K} \int_M |\nabla \Ric| \cdot |\Ric| \cdot \big( |\Rm|^2 + |T|^4 \big)^{p-\frac{3}{2}} \cdot \big( |\nabla \Rm| \cdot |\Rm| + |\nabla T| \cdot |T|^3 \big) \cdot \rho^{6p} \vol \\
        &\leq \frac{\alpha}{K} \int_M |\nabla \Ric|^2 \big( |\Rm|^2 + |T|^4 \big)^{p-\frac{1}{2}} \cdot \rho^{6p} \vol \\
        &\qquad + CK \int_M \big( |\nabla \Rm|^2 + 2 |\nabla T|^2 \cdot |T|^2 \big) \cdot \big( |\Rm|^2 + |T|^4 \big)^{p-\frac{3}{2}} \cdot \rho^{6p} \vol.
    \end{align*}

    For the second inner product term, we have
    \begin{align*}
        &-\frac{1}{2K} \int_M \binner{ \nabla |\Ric|^2}{\nabla \rho^{6p}} \cdot \big( |\Rm|^2 + |T|^4 \big)^{p-\frac{1}{2}} \vol \\
        &\leq \frac{C}{K} \int_M |\nabla \Ric| \cdot |\Ric| \cdot \big( |\Rm|^2 + |T|^4 \big)^{p-\frac{1}{2}} \cdot |\nabla \rho| \cdot \rho^{6p-1} \vol \\
        &\leq \frac{\alpha}{K} \int_M |\nabla \Ric|^2 \cdot \big( |\Rm|^2 + |T|^4 \big)^{p-\frac{1}{2}} \cdot \rho^{6p} \vol \\
        &\qquad + CK \int_M \big( |\Rm|^2 + |T|^4 \big)^{p-\frac{1}{2}} \cdot |\nabla \rho|^2 \cdot \rho^{6p-2} \vol.
    \end{align*}

    For the time derivative term, we have
    {\allowdisplaybreaks
    \begin{align*}
        &\frac{1}{2K} \int_M |\Ric|^2 \cdot \Big( \frac{\del}{\del t} \big( |\Rm|^2 + |T|^4 \big)^{p-\frac{1}{2}} \Big) \cdot \rho^{6p} \vol \\*
        &\leq \frac{C}{K} \int_M |\Ric|^2 \cdot \big( |\Rm|^2 + |T|^4 \big)^{p-\frac{3}{2}} \cdot \big( \nabla^2 \Ric * \Rm + \nabla^2 \cal{A} * \Rm \big) \cdot \rho^{6p} \vol \\*
        &\qquad + \frac{C}{K} \int_M |\Ric|^2 \cdot \big( |\Rm|^2 + |T|^4 \big)^{p-\frac{3}{2}} \cdot \big( \nabla^2 T * T * T * T \big) \cdot \rho^{6p} \vol \\*
        &\qquad + \frac{C}{K} \int_M |\Ric|^2 \cdot \big( |\Rm|^2 + |T|^4 \big)^{p-\frac{3}{2}} \cdot \big( \nabla \Ric * T * T * T + \nabla T * T * T * T * T \big) \cdot \rho^{6p} \vol \\*
        &\qquad + \frac{C}{K} \int_M |\Ric|^2 \cdot \big( |\Rm|^2 + |T|^4 \big)^{p-\frac{3}{2}} \cdot \big( \Ric * \Rm * \Rm + \Rm * \Rm * \cal{A} \big) \cdot \rho^{6p} \vol \\*
        &\qquad + \frac{C}{K} \int_M |\Ric|^2 \cdot \big( |\Rm|^2 + |T|^4 \big)^{p-\frac{3}{2}} \cdot \big( \Ric * T * T * T * T + T * T * T * T * T * T \big) \cdot \rho^{6p} \vol \\
        &\leq \frac{C}{K} \int_M |\Ric|^2 \cdot \big( |\Rm|^2 + |T|^4 \big)^{p-\frac{3}{2}} \cdot \big( \nabla^2 \Ric * \Rm + \nabla^2 \cal{A} * \Rm \big) \cdot \rho^{6p} \vol \\*
        &\qquad + \frac{C}{K} \int_M |\Ric|^2 \cdot \big( |\Rm|^2 + |T|^4 \big)^{p-\frac{3}{2}} \cdot \big( \nabla^2 T * T * T * T \big) \cdot \rho^{6p} \vol \\*
        &\qquad + \frac{\alpha}{K} \int_M |\nabla \Ric|^2 \cdot \big( |\Rm|^2 + |T|^4 \big)^{p-\frac{1}{2}} \cdot \rho^{6p} \vol + C \int_M |\nabla T|^2 \cdot \big( |\Rm|^2 + |T|^4 \big)^{p-\frac{1}{2}} \cdot \rho^{6p} \vol \\*
        &\qquad + CK \int_M \big( |\Rm|^2 + |T|^4 \big)^p \cdot \rho^{6p} \vol.
    \end{align*}
    }

    We use integration by parts to deal with the first two terms in the previous inequality. This gives
    {\allowdisplaybreaks
    \begin{align*}
        &\frac{C}{K} \int_M |\Ric|^2 \cdot \big( |\Rm|^2 + |T|^4 \big)^{p-\frac{3}{2}} \cdot \big( \nabla^2 \Ric * \Rm + \nabla^2 \cal{A} * \Rm \big) \cdot \rho^{6p} \vol \\*
        &\leq \frac{C}{K} \int_M |\Ric|^2 \cdot \big( |\Rm|^2 + |T|^4 \big)^{p-\frac{3}{2}} \cdot \big( \nabla \Ric * \nabla \Rm + \nabla \cal{A} * \nabla \Rm \big) \cdot \rho^{6p} \vol \\*
        &\qquad + \frac{C}{K} \int_M |\Ric|^2 \cdot \big( |\Rm|^2 + |T|^4 \big)^{p-\frac{3}{2}} \cdot \big( \nabla \Ric * \Rm * T + \nabla \cal{A} * \Rm * T \big) \cdot \rho^{6p} \vol \\*
        &\qquad + \frac{C}{K} \int_M |\Ric|^2 \cdot \big( |\Rm|^2 + |T|^4 \big)^{p-\frac{3}{2}} \cdot \big( \nabla \Ric * \Rm + \nabla \cal{A} * \Rm \big) * \nabla \rho^{6p} \vol \\*
        &\qquad + \frac{C}{K} \int_M \nabla |\Ric|^2 \cdot \big( |\Rm|^2 + |T|^4 \big)^{p-\frac{3}{2}} \cdot \big( \nabla \Ric * \Rm + \nabla \cal{A} * \Rm \big) \cdot \rho^{6p} \vol \\*
        &\qquad + \frac{C}{K} \int_M |\Ric|^2 \cdot \nabla \big( |\Rm|^2 + |T|^4 \big)^{p-\frac{3}{2}} \cdot \big( \nabla \Ric * \Rm + \nabla \cal{A} * \Rm \big) \cdot \rho^{6p} \vol \\
        &\leq \frac{\alpha}{K} \int_M |\nabla \Ric|^2 \cdot \big( |\Rm|^2 + |T|^4 \big)^{p-\frac{1}{2}} \cdot \rho^{6p} \vol + C \int_M |\nabla T|^2 \cdot \big( |\Rm|^2 + |T|^4 \big)^{p-\frac{1}{2}} \cdot \rho^{6p} \vol \\*
        &\qquad + CK \int_M \big( |\nabla \Rm|^2 + 2 |\nabla T|^2 \cdot |T|^2 \big) \cdot \big( |\Rm|^2 + |T|^4 \big)^{p-\frac{3}{2}} \cdot \rho^{6p} \vol \\*
        &\qquad + CK \int_M \big( |\Rm|^2 + |T|^4 \big)^{p-\frac{1}{2}} \cdot |\nabla \rho|^2 \cdot \rho^{6p-2} \vol + CK \int_M \big( |\Rm|^2 + |T|^4 \big)^p \cdot \rho^{6p} \vol
    \end{align*}
    }
    where we have used that
    \begin{align*}
        |\nabla \Ric| \leq C |\nabla \Rm|
    \end{align*}
    to deal with the term involving $|\nabla \Ric|^2$.

    Likewise, we have
    {\allowdisplaybreaks
    \begin{align*}
        &\frac{C}{K} \int_M |\Ric|^2 \cdot \big( |\Rm|^2 + |T|^4 \big)^{p-\frac{3}{2}} \cdot \big( \nabla^2 T * T * T * T \big) \cdot \rho^{6p} \vol \\*
        &\leq \frac{C}{K} \int_M |\Ric|^2 \cdot \big( |\Rm|^2 + |T|^4 \big)^{p-\frac{3}{2}} \cdot \big( \nabla T * \nabla T * T * T \big) \cdot \rho^{6p} \vol \\*
        &\qquad + \frac{C}{K} \int_M |\Ric|^2 \cdot \big( |\Rm|^2 + |T|^4 \big)^{p-\frac{3}{2}} \cdot \big( \nabla T * T * T * T * T \big) \cdot \rho^{6p} \vol \\*
        &\qquad + \frac{C}{K} \int_M |\Ric|^2 \cdot \big( |\Rm|^2 + |T|^4 \big)^{p-\frac{3}{2}} \cdot \big( \nabla T * T * T * T \big) * \nabla \rho^{6p} \vol \\*
        &\qquad + \frac{C}{K} \int_M \nabla |\Ric|^2 \cdot \big( |\Rm|^2 + |T|^4 \big)^{p-\frac{3}{2}} \cdot \big( \nabla T * T * T * T \big) \cdot \rho^{6p} \vol \\*
        &\qquad + \frac{C}{K} \int_M |\Ric|^2 \cdot \nabla \big( |\Rm|^2 + |T|^4 \big)^{p-\frac{3}{2}} \cdot \big( \nabla T * T * T * T \big) \cdot \rho^{6p} \vol \\
        &\leq \frac{\alpha}{K} \int_M |\nabla \Ric|^2 \cdot \big( |\Rm|^2 + |T|^4 \big)^{p-\frac{1}{2}} \cdot \rho^{6p} \vol + C \int_M |\nabla T|^2 \cdot \big( |\Rm|^2 + |T|^4 \big)^{p-\frac{1}{2}} \cdot \rho^{6p} \vol \\*
        &\qquad + CK \int_M \big( |\nabla \Rm|^2 + 2 |\nabla T|^2 \cdot |T|^2 \big) \cdot \big( |\Rm|^2 + |T|^4 \big)^{p-\frac{3}{2}} \cdot \rho^{6p} \vol \\*
        &\qquad + CK \int_M \big( |\Rm|^2 + |T|^4 \big)^{p-\frac{1}{2}} \cdot |\nabla \rho|^2 \cdot \rho^{6p-2} \vol + CK \int_M \big( |\Rm|^2 + |T|^4 \big)^p \cdot \rho^{6p} \vol
    \end{align*}
    }

    Combining the above with \eqref{eqn-aux-I}, we get
    \begin{align*}
        \mathbf{I} &= \frac{1}{K} \int_M |\nabla \Ric|^2 \cdot \big( |\Rm|^2 + |T|^4 \big)^{p-\frac{1}{2}} \cdot \rho^{6p} \vol + C_1 \int_M |\nabla T|^2 \cdot \big( |\Rm|^2 + |T|^4 \big)^{p-\frac{1}{2}} \cdot \rho^{6p} \vol \\
        &\leq - \frac{1}{2K} \frac{\del}{\del t} \bigg( \int_M |\Ric|^2 \cdot \big( |\Rm|^2 + |T|^4 \big)^{p-\frac{1}{2}} \cdot \rho^{6p} \vol \bigg) \\
        &\qquad + \frac{6 \alpha}{K} \int_M |\nabla \Ric|^2 \cdot \big( |\Rm|^2 + |T|^4 \big)^{p-\frac{1}{2}} \cdot \rho^{6p} \vol + \underbrace{C_2 \int_M |\nabla T|^2 \cdot \big( |\Rm|^2 + |T|^4 \big)^{p-\frac{1}{2}} \cdot \rho^{6p} \vol}_{\mathbf{I'}} \\
        &\qquad + C \underbrace{K \int_M \big( |\nabla \Rm|^2 + 2 |\nabla T|^2 \cdot |T|^2 \big) \cdot \big( |\Rm|^2 + |T|^4 \big)^{p-\frac{3}{2}} \cdot \rho^{6p} \vol}_{\mathbf{II}} \\
        &\qquad + C K \int_M \big( |\Rm|^2 + |T|^4 \big)^{p-\frac{1}{2}} \cdot |\nabla \rho|^2 \cdot \rho^{6p-2} \vol + CK \int_M \big( |\Rm|^2 + |T|^4 \big)^p \cdot \rho^{6p} \vol \numberthis \label{eqn-aux-I_2}
    \end{align*}
We account for the coefficient $6\alpha$. There is one contribution from \eqref{eqn-aux-I}, one from each of the two inner products, one from the first derivatives in the time derivative of the power and at most one from each of the last two integrations by parts. At this stage we fix $\alpha=\frac{1}{18}$. Thus the coefficient $C_2$ of $\mathbf I'$ is fixed before choosing any further Young constants.    

    We now use \eqref{eqn-nabla-T^2} to handle the term $\mathbf{I'}$. This gives
    {\allowdisplaybreaks
    \begin{align*}
        \mathbf{I'} &= C_2 \int_M |\nabla T|^2 \cdot \big( |\Rm|^2 + |T|^4 \big)^{p-\frac{1}{2}} \cdot \rho^{6p} \vol \\*
        &\leq \frac{C_2}{2} \int_M \bigg( \Big( \Delta - \frac{\del}{\del t} \Big) |T|^2 \bigg) \cdot \big( |\Rm|^2 + |T|^4 \big)^{p-\frac{1}{2}} \cdot \rho^{6p} \vol \\*
        &\qquad + C \int_M \big( |\Rm|^2 + |T|^4 \big)^{p-\frac{1}{2}} \cdot \big( \Rm * T * T + \nabla T * T * T + T * T * T * T \big) \cdot \rho^{6p} \vol \\
        &\leq - \frac{C_2}{2} \int_M \binner{ \nabla |T|^2}{ \nabla \big( |\Rm|^2 + |T|^4 \big)^{p-\frac{1}{2}}} \cdot \rho^{6p} \vol - \frac{C_2}{2} \int_M \binner{ \nabla |T|^2}{\nabla \rho^{6p}} \cdot \big( |\Rm|^2 + |T|^4 \big)^{p-\frac{1}{2}} \vol \\*
        &\qquad - \frac{C_2}{2} \frac{\del}{\del t} \bigg( \int_M |T|^2 \cdot \big( |\Rm|^2 + |T|^4 \big)^{p-\frac{1}{2}} \cdot \rho^{6p} \vol \bigg) + \frac{C_2}{2} \int_M |T|^2 \cdot \Big( \frac{\del}{\del t} \big( |\Rm|^2 + |T|^4 \big)^{p-\frac{1}{2}} \Big) \cdot \rho^{6p} \vol \\*
        &\qquad + \beta \int_M |\nabla T|^2 \cdot \big( |\Rm|^2 + |T|^4 \big)^{p-\frac{1}{2}} \cdot \rho^{6p} \vol \\*
        &\qquad + CK \int_M \big( |\Rm|^2 + |T|^4 \big)^p \cdot \rho^{6p} \vol \numberthis \label{eqn-aux-I'}
    \end{align*}
    }
    where $\beta$ is again another Young's inequality constant.

    Similarly to before, we can bound the inner product terms in \eqref{eqn-aux-I'} by
    \begin{align*}
        &- \frac{C_2}{2} \int_M \binner{ \nabla |T|^2}{ \nabla \big( |\Rm|^2 + |T|^4 \big)^{p-\frac{1}{2}}} \cdot \rho^{6p} \vol \\
        &\leq C \int_M |\nabla T| \cdot |T| \cdot \big( |\Rm|^2 + |T|^4 \big)^{p-\frac{3}{2}} \cdot \big( |\nabla \Rm| \cdot |\Rm| + |\nabla T| \cdot |T|^3 \big) \cdot \rho^{6p} \vol \\
        &\leq \beta \int_M |\nabla T|^2 \cdot \big( |\Rm|^2 + |T|^4 \big)^{p-\frac{1}{2}} \cdot \rho^{6p} \vol \\
        &\qquad + CK \int_M \big( |\nabla \Rm|^2 + 2 |\nabla T|^2 \cdot |T|^2 \big) \cdot \big( |\Rm|^2 + |T|^4 \big)^{p-\frac{3}{2}} \cdot \rho^{6p} \vol.
    \end{align*}
    and
    \begin{align*}
        &- \frac{C_2}{2} \int_M \binner{ \nabla |T|^2}{\nabla \rho^{6p}} \cdot \big( |\Rm|^2 + |T|^4 \big)^{p-\frac{1}{2}} \vol \\
        &\leq C \int_M |\nabla T| \cdot |T| \cdot \big( |\Rm|^2 + |T|^4 \big)^{p-\frac{1}{2}} \cdot |\nabla \rho| \cdot \rho^{6p-1} \vol \\
        &\leq \beta \int_M |\nabla T|^2 \cdot \big( |\Rm|^2 + |T|^4 \big)^{p-\frac{1}{2}} \cdot \rho^{6p} \vol \\
        &\qquad + CK \int_M \big( |\Rm|^2 + |T|^4 \big)^{p-\frac{1}{2}} \cdot |\nabla \rho|^2 \cdot \rho^{6p-2} \vol.
    \end{align*}

    Applying \eqref{eqn-del_t-Rm^2} and \eqref{eqn-del_t-T^4}, we see that the time derivative term is bounded above by
    {\allowdisplaybreaks
    \begin{align*}
        &\frac{C_2}{2} \int_M |T|^2 \cdot \Big( \frac{\del}{\del t} \big( |\Rm|^2 + |T|^4 \big)^{p-\frac{1}{2}} \Big) \cdot \rho^{6p} \vol \\*
        &\leq C \int_M |T|^2 \cdot \big( |\Rm|^2 + |T|^4 \big)^{p-\frac{3}{2}} \cdot \big( \nabla^2 \Ric * \Rm + \nabla^2 \cal{A} * \Rm \big) \cdot \rho^{6p} \vol \\*
        &\qquad + C \int_M |T|^2 \cdot \big( |\Rm|^2 + |T|^4 \big)^{p-\frac{3}{2}} \cdot \big( \nabla^2 T * T * T * T \big) \cdot \rho^{6p} \vol \\*
        &\qquad + C \int_M |T|^2 \cdot \big( |\Rm|^2 + |T|^4 \big)^{p-\frac{3}{2}} \cdot \big( \nabla \Ric * T * T * T + \nabla T * T * T * T \big) \cdot \rho^{6p} \vol \\*
        &\qquad + C \int_M |T|^2 \cdot \big( |\Rm|^2 + |T|^4 \big)^{p-\frac{3}{2}} \cdot \big( \Ric * \Rm * \Rm + \Rm * \Rm * \cal{A} \\
        &\qquad \qquad \qquad \qquad \qquad \qquad \qquad \qquad \qquad + \Ric * T * T * T * T + T * T * T * T * T * T \big) \cdot \rho^{6p} \vol \\
        &\leq C \int_M |T|^2 \cdot \big( |\Rm|^2 + |T|^4 \big)^{p-\frac{3}{2}} \cdot \big( \nabla^2 \Ric * \Rm + \nabla^2 \cal{A} * \Rm \big) \cdot \rho^{6p} \vol \\*
        &\qquad + C \int_M |T|^2 \cdot \big( |\Rm|^2 + |T|^4 \big)^{p-\frac{3}{2}} \cdot \big( \nabla^2 T * T * T * T \big) \cdot \rho^{6p} \vol \\*
        &\qquad + \frac{\alpha}{K} \int_M |\nabla \Ric|^2 \cdot \big( |\Rm|^2 + |T|^4 \big)^{p-\frac{1}{2}} \cdot \rho^{6p} \vol + \beta \int_M |\nabla T|^2 \cdot \big( |\Rm|^2 + |T|^4 \big)^{p-\frac{1}{2}} \cdot \rho^{6p} \vol \\*
        &\qquad + CK \int_M \big( |\Rm|^2 + |T|^4 \big)^{p} \cdot \rho^{6p} \vol.
    \end{align*}
    }
In passing to this last inequality we used $|T|^2 \cdot w^{2p-3}\le w^{2p-2}$ with $w$ as in \eqref{eq:wandG}. This reduces the two first derivatives to the bounds above with Young's constant $\beta$ and the algebraic terms to $CKw^{2p}$, not $CKw^{2p-1}$.    

    Integrating by parts once again for the first two terms in the previous inequality gives
    {\allowdisplaybreaks
    \begin{align*}
        &C \int_M |T|^2 \cdot \big( |\Rm|^2 + |T|^4 \big)^{p-\frac{3}{2}} \cdot \big( \nabla^2 \Ric * \Rm + \nabla^2 \cal{A} * \Rm \big) \cdot \rho^{6p} \vol \\*
        &\leq C \int_M |T|^2 \cdot \big( |\Rm|^2 + |T|^4 \big)^{p-\frac{3}{2}} \cdot \big( \nabla \Ric * \nabla \Rm + \nabla \cal{A} * \nabla \Rm \big) \cdot \rho^{6p} \vol \\*
        &\qquad + C \int_M |T|^2 \cdot \big( |\Rm|^2 + |T|^4 \big)^{p-\frac{3}{2}} \cdot \big( \nabla \Ric * \Rm * T + \nabla \cal{A} * \Rm * T \big) \cdot \rho^{6p} \vol \\*
        &\qquad + C \int_M |T|^2 \cdot \big( |\Rm|^2 + |T|^4 \big)^{p-\frac{3}{2}} \cdot \big( \nabla \Ric * \Rm + \nabla \cal{A} * \Rm \big) * \nabla \rho^{6p} \vol \\*
        &\qquad + C \int_M \nabla |T|^2 \cdot \big( |\Rm|^2 + |T|^4 \big)^{p-\frac{3}{2}} \cdot \big( \nabla \Ric * \Rm + \nabla \cal{A} * \Rm \big) \cdot \rho^{6p} \vol \\*
        &\qquad + C \int_M |T|^2 \cdot \nabla \big( |\Rm|^2 + |T|^4 \big)^{p-\frac{3}{2}} \cdot \big( \nabla \Ric * \Rm + \nabla \cal{A} * \Rm \big) \cdot \rho^{6p} \vol \\
        &\leq \frac{\alpha}{K} \int_M |\nabla \Ric|^2 \cdot \big( |\Rm|^2 + |T|^4 \big)^{p-\frac{1}{2}} \cdot \rho^{6p} \vol + \beta \int_M |\nabla T|^2 \cdot \big( |\Rm|^2 + |T|^4 \big)^{p-\frac{1}{2}} \cdot \rho^{6p} \vol \\*
        &\qquad + CK \int_M \big( |\nabla \Rm|^2 + 2 |\nabla T|^2 \cdot |T|^2 \big) \cdot \big( |\Rm|^2 + |T|^4 \big)^{p-\frac{3}{2}} \cdot \rho^{6p} \vol \\*
        &\qquad + CK \int_M \big( |\Rm|^2 + |T|^4 \big)^{p-\frac{1}{2}} \cdot |\nabla \rho|^2 \cdot \rho^{6p-2} \vol + CK \int_M \big( |\Rm|^2 + |T|^4 \big)^p \cdot \rho^{6p} \vol
    \end{align*}
    }
    and
    {\allowdisplaybreaks
    \begin{align*}
        &C \int_M |T|^2 \cdot \big( |\Rm|^2 + |T|^4 \big)^{p-\frac{3}{2}} \cdot \big( \nabla^2 T * T * T * T\big) \cdot \rho^{6p} \vol \\*
        &\leq C \int_M |T|^2 \cdot \big( |\Rm|^2 + |T|^4 \big)^{p-\frac{3}{2}} \cdot \big( \nabla T * \nabla T * T * T \big) \cdot \rho^{6p} \vol \\*
        &\qquad + C \int_M |T|^2 \cdot \big( |\Rm|^2 + |T|^4 \big)^{p-\frac{3}{2}} \cdot \big( \nabla T * T * T * T * T \big) \cdot \rho^{6p} \vol \\*
        &\qquad + C \int_M |T|^2 \cdot \big( |\Rm|^2 + |T|^4 \big)^{p-\frac{3}{2}} \cdot \big( \nabla T * T * T * T \big) * \nabla \rho^{6p} \vol \\*
        &\qquad + C \int_M \nabla |T|^2 \cdot \big( |\Rm|^2 + |T|^4 \big)^{p-\frac{3}{2}} \cdot \big( \nabla T * T * T * T \big) \cdot \rho^{6p} \vol \\*
        &\qquad + C \int_M |T|^2 \cdot \nabla \big( |\Rm|^2 + |T|^4 \big)^{p-\frac{3}{2}} \cdot \big( \nabla T * T * T * T \big) \cdot \rho^{6p} \vol \\
        &\leq \frac{\alpha}{K} \int_M |\nabla \Ric|^2 \cdot \big( |\Rm|^2 + |T|^4 \big)^{p-\frac{1}{2}} \cdot \rho^{6p} \vol + \beta \int_M |\nabla T|^2 \cdot \big( |\Rm|^2 + |T|^4 \big)^{p-\frac{1}{2}} \cdot \rho^{6p} \vol \\*
        &\qquad + CK \int_M \big( |\nabla \Rm|^2 + 2 |\nabla T|^2 \cdot |T|^2 \big) \cdot \big( |\Rm|^2 + |T|^4 \big)^{p-\frac{3}{2}} \cdot \rho^{6p} \vol \\*
        &\qquad + CK \int_M \big(  |\Rm|^2 + |T|^4 \big)^{p-\frac{1}{2}} \cdot |\nabla \rho|^2 \cdot \rho^{6p-2} \vol + CK \int_M \big( |\Rm|^2 + |T|^4 \big)^p \cdot \rho^{6p} \vol.
    \end{align*}
    }

    Putting everything together, we see that
    \begin{align*}
        \mathbf{I} &= \frac{1}{K} \int_M |\nabla \Ric|^2 \cdot \big( |\Rm|^2 + |T|^4 \big)^{p-\frac{1}{2}} \cdot \rho^{6p} \vol + C_1 \int_M |\nabla T|^2 \cdot \big( |\Rm|^2 + |T|^4 \big)^{p-\frac{1}{2}} \cdot \rho^{6p} \vol \\
        &\leq - \frac{1}{2K} \frac{\del}{\del t} \bigg( \int_M |\Ric|^2 \cdot \big( |\Rm|^2 + |T|^4 \big)^{p-\frac{1}{2}} \cdot \rho^{6p} \vol \bigg) - \frac{C_2}{2} \frac{\del}{\del t} \bigg( \int_M |T|^2 \cdot \big( |\Rm|^2 + |T|^4 \big)^{p-\frac{1}{2}} \cdot \rho^{6p} \vol \bigg) \\
        &\qquad + \frac{9 \alpha}{K} \int_M |\nabla \Ric|^2 \cdot \big( |\Rm|^2 + |T|^4 \big)^{p-\frac{1}{2}} \cdot \rho^{6p} \vol + 6 \beta \int_M |\nabla T|^2 \cdot \big( |\Rm|^2 + |T|^4 \big)^{p-\frac{1}{2}} \cdot \rho^{6p} \vol \\
        &\qquad + C \underbrace{K \int_M \big( |\nabla \Rm|^2 + 2 |\nabla T|^2 \cdot |T|^2 \big) \cdot \big( |\Rm|^2 + |T|^4 \big)^{p-\frac{3}{2}} \cdot \rho^{6p} \vol}_{\mathbf{II}} \\
        &\qquad + C K \int_M \big( |\Rm|^2 + |T|^4 \big)^{p-\frac{1}{2}} \cdot |\nabla \rho|^2 \cdot \rho^{6p-2} \vol + CK \int_M \big( |\Rm|^2 + |T|^4 \big)^p \cdot \rho^{6p} \vol.
    \end{align*}

    As such, if we take $\beta = \frac{C_1}{12}$ and use our choice of $\alpha = \frac{1}{18}$ from before, we get
    \begin{align*}
        \mathbf{I} &= \frac{1}{K} \int_M |\nabla \Ric|^2 \cdot \big( |\Rm|^2 + |T|^4 \big)^{p-\frac{1}{2}} \cdot \rho^{6p} \vol + C_1 \int_M |\nabla T|^2 \cdot \big( |\Rm|^2 + |T|^4 \big)^{p-\frac{1}{2}} \cdot \rho^{6p} \vol \\
        &\leq - \frac{1}{K} \frac{\del}{\del t} \bigg( \int_M |\Ric|^2 \cdot \big( |\Rm|^2 + |T|^4 \big)^{p-\frac{1}{2}} \cdot \rho^{6p} \vol \bigg) - C_2 \frac{\del}{\del t} \bigg( \int_M |T|^2 \cdot \big( |\Rm|^2 + |T|^4 \big)^{p-\frac{1}{2}} \cdot \rho^{6p} \vol \bigg) \\
        &\qquad + C \underbrace{K \int_M \big( |\nabla \Rm|^2 + 2 |\nabla T|^2 \cdot |T|^2 \big) \cdot \big( |\Rm|^2 + |T|^4 \big)^{p-\frac{3}{2}} \cdot \rho^{6p} \vol}_{\mathbf{II}} \\
        &\qquad + C K \int_M \big( |\Rm|^2 + |T|^4 \big)^{p-\frac{1}{2}} \cdot |\nabla \rho|^2 \cdot \rho^{6p-2} \vol + CK \int_M \big( |\Rm|^2 + |T|^4 \big)^p \cdot \rho^{6p} \vol. \numberthis \label{eqn-aux-I_3}
    \end{align*}

   It remains to estimate the $\mathbf {II}$ term. If we were to simply use \eqref{eqn-nabla-Rm^2} and \eqref{eqn-nabla-T^2-T^2} to replace $\big( |\nabla \Rm|^2 + 2 |\nabla T|^2 \cdot |T|^2 \big)$ with $\big( \Delta - \frac{\del}{\del t} \big) \big( |\Rm|^2 + |T|^4 \big)$ plus error terms, we would eventually (after integration by parts) encounter terms of the form
   \begin{align*}
       C K \int_M (|\Rm|^2 + |T|^4 \big)^{p-\frac{3}{2}} \cdot |\nabla \Rm| \cdot |\nabla T| \cdot |T| \cdot \rho^{6p} \vol
   \end{align*}
   
   The difficulty here is that by Young's inequality we have 
\begin{align*}
 C|\nabla\Rm| \cdot |\nabla T| \cdot |T|
 \le \gamma|\nabla\Rm|^2+\frac{C^2}{4\gamma}|\nabla T|^2 \cdot |T|^2.
\end{align*}
But decreasing $\gamma$ makes the second coefficient larger and so we cannot choose a uniform $\gamma$ to guarantee the smallness of both terms. We overcome this difficulty by giving $|T|^4$ a larger coefficient in the evolution inequality itself to serve as a buffer.

Let $\lambda\ge1$ be a constant to be determined later and let $b=p-\tfrac12\ge2$ for the computations below. By \eqref{eqn-del_t-Rm}, \eqref{eqn-nabla-Rm^2} and \eqref{eqn-nabla-T^2-T^2},
\begin{align*}
 2|\nabla\Rm|^2+3\lambda|\nabla T|^2 \cdot |T|^2
 &\le 
 \Big( \Delta - \frac{\del}{\del t} \Big) \big(|\Rm|^2+\lambda|T|^4 \big) +8R_{ijkl} \cdot \big( \nabla_i\nabla_k\mathcal A_{jl} \big) +C \big(|\Rm|^2+\lambda|T|^4 \big)^{\frac 32}.
\end{align*}
Indeed, in the signed contraction, swapping $k$ and $l$ changes the sign of $R_{ijkl}$, as does swapping $i$ and $j$. Swapping both pairs leaves the sign unchanged. The four terms of the curvature variation thus give four identical contractions, each with a factor of two. For the algebraic terms we have
\begin{align*}
 |\Rm|^3+|\Rm|^2 \cdot |T|^2&\le2 \big(|\Rm|^2+\lambda|T|^4 \big)^{\frac 32},&
 \lambda|\Rm| \cdot |T|^4+\lambda|T|^6&\le 2 \big(|\Rm|^2+\lambda|T|^4 \big)^{\frac 32}.
\end{align*}
These bounds and hence the constant $C$ are independent of $\lambda$. The chain rule gives
\begin{align*}
 &\bigg( \Big(\Delta - \frac{\del}{\del t} \Big) \big(|\Rm|^2+\lambda|T|^4 \big)  \bigg) \cdot \big(|\Rm|^2+\lambda|T|^4 \big)^{b-1} \\
 &= \frac{1}{b} \Big(\Delta - \frac{\del}{\del t} \Big) \big(|\Rm|^2+\lambda|T|^4 \big)^b - (b-1) \big(|\Rm|^2+\lambda|T|^4 \big)^{b-2} \cdot \big|\nabla \big(|\Rm|^2+\lambda|T|^4 \big) \big|^2 .
\end{align*}
We multiply by $\rho^{6p}$ and integrate. In passing to the time derivative of the integral, the volume term is bounded by $C (|\Rm|^2+\lambda|T|^4)^{b+\frac 12} \cdot \rho^{6p}=C(|\Rm|^2+\lambda|T|^4)^p \cdot \rho^{6p}$. We will use
\begin{align*}
 D_\lambda&=|\nabla\Rm|^2+ 2\lambda|\nabla T|^2 \cdot |T|^2, \\
 \big|\nabla \big(|\Rm|^2+\lambda|T|^4 \big) \big| &\le 2|\nabla\Rm| \cdot |\Rm| +4\lambda|\nabla T| \cdot |T|^3
 \le 6\sqrt{\big(|\Rm|^2+\lambda|T|^4\big)} \cdot \sqrt{D_\lambda}.
\end{align*}
For the last inequality we use $\sqrt\lambda|T|^2\le\sqrt{ (|\Rm|^2+\lambda|T|^4)}$. The contribution from integrating $\frac{1}{b} \Delta (|\Rm|^2+\lambda|T|^4)^b$ is bounded by
\begin{align*}
 &\frac{1}{b} \int_M \Delta \big( |\Rm|^2 + \lambda |T|^4 \big)^b \cdot \rho^{6p} \vol \\
 &\leq 6p\int_M \big( |\Rm|^2+\lambda|T|^4 \big)^{b-1} \cdot \big|\nabla \big(|\Rm|^2+\lambda|T|^4 \big) \big| \cdot |\nabla\rho| \cdot \rho^{6p-1}\vol \\
 &\leq 36p \int_M \big( |\Rm|^2 + \lambda |T|^4 \big)^{b-\frac{1}{2}} \cdot \sqrt{D_\lambda} \cdot |\nabla \rho| \cdot \rho^{6p-1} \vol \\
 &\le \frac 18\int_M \big(|\Rm|^2+\lambda|T|^4 \big)^{b-1} \cdot D_\lambda \cdot \rho^{6p} \vol + C \int_M \big(|\Rm|^2+\lambda|T|^4 \big)^b \cdot |\nabla\rho|^2 \cdot \rho^{6p-2}\vol .
\end{align*}
Indeed the factors, up to $36p$, are $(|\Rm|^2+\lambda|T|^4)^{\frac{(b-1)}{2}} \cdot \sqrt{D_\lambda} \cdot \rho^{3p}$ and $(|\Rm|^2+\lambda|T|^4)^{\frac b2} \cdot |\nabla\rho| \cdot \rho^{3p-1}$.

The integration by parts for the remaining term involving the second derivative of $\cal{A}$ is exactly
\begin{align*}
 &8\int_M \big(|\Rm|^2+\lambda|T|^4 \big)^{b-1} \cdot R_{ijkl} \cdot \big( \nabla_i\nabla_k\mathcal A_{jl} \big) \cdot \rho^{6p}\vol\\
 &=-8\int_M \big(|\Rm|^2+\lambda|T|^4\big)^{b-1} \cdot \big( \nabla_i R_{ijkl} \big) \cdot \big( \nabla_k\mathcal A_{jl} \big) \cdot \rho^{6p}\vol\\
 &\quad-8(b-1)\int_M \big(|\Rm|^2+\lambda|T|^4 \big)^{b-2} \cdot \Big( \nabla_i \big(|\Rm|^2+\lambda|T|^4 \big) \Big) \cdot R_{ijkl} \cdot \big( \nabla_k\mathcal A_{jl} \big) \cdot \rho^{6p}\vol\\
 &\quad-48p \int_M \big(|\Rm|^2+\lambda|T|^4\big)^{b-1} \cdot R_{ijkl} \cdot \big( \nabla_k\mathcal A_{jl} \big) \cdot \big( \nabla_i\rho \big) \cdot \rho^{6p-1}\vol .
\end{align*}
In the first term $|\nabla_iR_{ijkl}|\le\sqrt7|\nabla\Rm|$ with $i$ summed. In the second, $|\nabla (|\Rm|^2+\lambda|T|^4)| \cdot |\Rm|\le 6(|\Rm|^2+\lambda|T|^4) \cdot \sqrt{D_\lambda}$. Since
$|\nabla\mathcal A|\le C(\lambda^{-\frac 12}\sqrt{D_\lambda}+|T|^3)$, the sum of their absolute integrands is at most
\begin{align*}
 &M_p \big( |\Rm|^2+\lambda|T|^4 \big)^{b-1} \cdot \big(\lambda^{-\frac 12}D_\lambda+|T|^3 \cdot \sqrt{D_\lambda}\big) \cdot \rho^{6p}\\
 &\quad\le\Big(\frac{M_p}{\sqrt\lambda}+\frac 18\Big) \big(|\Rm|^2+\lambda|T|^4 \big)^{b-1} \cdot D_\lambda \cdot \rho^{6p}
       + C \big(|\Rm|^2+\lambda|T|^4\big)^p \cdot \rho^{6p},
\end{align*}
using $|T|^6\le (|\Rm|^2+\lambda|T|^4)^{\frac 32}$. Here $M_p$ depends on $p$ and the contractions, but not on $\lambda$.
For the third term the two parts of $|\nabla\mathcal A|$ give
\begin{align*}
 &C \big(|\Rm|^2+\lambda|T|^4\big)^{b-\frac 12} \cdot \lambda^{-\frac{1}{2}} \sqrt{D_\lambda} \cdot |\nabla \rho| \cdot \rho^{6p-1} \\
 &\le \frac{1}{8} \big(|\Rm|^2+\lambda|T|^4 \big)^{b-1} \cdot D_\lambda \cdot \rho^{6p}
          +\frac{C}{\lambda} \big(|\Rm|^2+\lambda|T|^4 \big)^b \cdot |\nabla\rho|^2 \cdot \rho^{6p-2},
\end{align*}
and
\begin{align*}
 &C \big(|\Rm|^2+\lambda|T|^4\big)^{b-\frac 12} \cdot |T|^3 \cdot |\nabla \rho| \cdot \rho^{6p-1} \\
 &\qquad \le C \big(|\Rm|^2+\lambda|T|^4 \big)^{b-1} \cdot |T|^6 \cdot \rho^{6p} + C \big(|\Rm|^2+\lambda|T|^4 \big)^b \cdot |\nabla\rho|^2 \cdot \rho^{6p-2}\\
 &\qquad \le C \big(|\Rm|^2+\lambda|T|^4 \big)^p \cdot \rho^{6p} + C \big(|\Rm|^2+\lambda|T|^4 \big)^b \cdot |\nabla\rho|^2 \cdot \rho^{6p-2}.
\end{align*}
Fix $\lambda=\lambda_p\ge\max\big\{1,(8M_p)^2\big\}$. Combining everything so far, we have
    \begin{align*}
        \mathbf{II} &= K \int_M \big( |\nabla \Rm|^2 + 2 |\nabla T|^2 \cdot |T|^2 \big) \cdot \big( |\Rm|^2 + |T|^4 \big)^{p-\frac{3}{2}} \cdot \rho^{6p} \vol \\
        &\leq K \int_M \big( |\nabla \Rm|^2 + 2\lambda_p |\nabla T|^2 \cdot |T|^2 \big) \cdot \big( |\Rm|^2 + \lambda_p |T|^4 \big)^{p-\frac{3}{2}} \cdot \rho^{6p} \vol \\
        &\leq \frac{2K}{3} \int_M \bigg( \Big( \Delta - \frac{\del}{\del t} \Big) \big( |\Rm|^2 + \lambda_p |T|^2 \big) \bigg) \cdot \big( |\Rm|^2 + \lambda_p |T|^4 \big)^{p-\frac{3}{2}} \cdot \rho^{6p} \vol \\
        &\qquad + \frac{16 K}{3} \int_M \big( |\Rm|^2 + \lambda_p |T|^4 \big)^{p-\frac{3}{2}} \cdot R_{ijkl} \cdot \big( \nabla_i \nabla_k \cal{A}_{jl} \big) \cdot \rho^{6p} \vol \\
        &\qquad + CK \int_M \big( |\Rm|^2 + \lambda_p |T|^4 \big)^p \cdot \rho^{6p} \vol \\
        &\leq - \frac{4K}{6p-3} \int_M \big( |\Rm|^2 + \lambda_p |T|^4 \big)^{p-\frac{1}{2}} \cdot \rho^{6p} \vol \\
        &\qquad + \frac{2K}{3} \Big( \frac{M_p}{\sqrt{\lambda_p}} + \frac{3}{8} \Big) \int_M \big( |\nabla \Rm|^2 + 2 \lambda_p |\nabla T|^2 \cdot |T|^2 \big) \cdot \big( |\Rm|^2 + \lambda_p |T|^4 \big)^{p-\frac{3}{2}} \cdot \rho^{6p} \vol \\
        &\qquad + CK \int_M \big( |\Rm|^2 + \lambda_p |T|^4 \big)^{p-\frac{1}{2}} \cdot |\nabla \rho|^2 \cdot \rho^{6p-2} \vol + CK \int_M \big( |\Rm|^2 + \lambda_p |T|^4 \big)^p \cdot \rho^{6p} \vol \\
        &\leq - \frac{4K}{6p - 3} \int_M \big( |\Rm|^2 + \lambda_p |T|^4 \big)^{p-\frac{1}{2}} \cdot \rho^{6p} \vol \\
        &\qquad + \frac{K}{3} \int_M \big( |\nabla \Rm|^2 + 2 \lambda_p |\nabla T|^2 \cdot |T|^2 \big) \cdot \big( |\Rm|^2 + \lambda_p |T|^4 \big)^{p-\frac{3}{2}} \cdot \rho^{6p} \vol \\
        &\qquad + CK \int_M \big( |\Rm|^2 + |T|^4 \big)^{p-\frac{1}{2}} \cdot |\nabla \rho|^2 \cdot \rho^{6p-2} \vol + CK \int_M \big( |\Rm|^2 + |T|^4 \big)^p \cdot \rho^{6p} \vol.
    \end{align*}

Here we have  used $|\Rm|^2+\lambda|T|^4 \le\lambda_p w^2$ and absorbed the $\lambda_p$ into the generic constant $C$ in the two errors, where $w$ is the same as in \eqref{eq:wandG}. As such, we get the bound

    \begin{align*}
        \mathbf{II} &= K \int_M \big( |\nabla \Rm|^2 + 2 |\nabla T|^2 \cdot |T|^2 \big) \cdot \big( |\Rm|^2 + |T|^4 \big)^{p-\frac{3}{2}}  \cdot \rho^{6p} \vol \\
        &\leq - \frac{2K}{2p-1} \frac{\del}{\del t} \bigg( \int_M \big( |\Rm|^2+\lambda_p|T|^4 \big)^{p-\frac{1}{2}} \cdot \rho^{6p} \vol \bigg) \\
        &\qquad + CK \int_M \big( |\Rm|^2 + |T|^4 \big)^{p-\frac{1}{2}} \cdot |\nabla \rho|^2 \cdot \rho^{6p-2} \vol \\
        &\qquad + CK \int_M \big( |\Rm|^2 + |T|^4 \big)^p \cdot \rho^{6p} \vol. \numberthis \label{eqn-aux-II}
    \end{align*}

    At last, we see that by feeding \eqref{eqn-aux-I_3} and \eqref{eqn-aux-II} into \eqref{eqn-aux_2}, we get
    {\allowdisplaybreaks
    \begin{align*}
        &\frac{\del}{\del t} \bigg( \int_M \big( |\Rm|^2 + |T|^4 \big)^p \cdot \rho^{6p} \vol \bigg) \\*
        &\leq - \frac{1}{K} \frac{\del}{\del t} \bigg( \int_M |\Ric|^2 \cdot \big( |\Rm|^2 + |T|^4 \big)^{p-\frac{1}{2}} \cdot \rho^{6p} \vol \bigg) - C_2 \frac{\del}{\del t} \bigg( \int_M |T|^2 \cdot \big( |\Rm|^2 + |T|^4 \big)^{p-\frac{1}{2}} \cdot \rho^{6p} \vol \bigg) \\*
        &\qquad + C_3 \underbrace{K \int_M \big( |\nabla \Rm|^2 + 2 |\nabla T|^2 \cdot |T|^2 \big) \cdot \big( |\Rm|^2 + |T|^4 \big)^{p-\frac{3}{2}}  \cdot \rho^{6p} \vol}_{\mathbf{II}} \\*
        &\qquad + CK \int_M \big( |\Rm|^2 + |T|^4 \big)^{p-\frac{1}{2}} \cdot |\nabla \rho|^2 \cdot \rho^{6p-2} \vol + CK \int_M \big( |\Rm|^2 + |T|^4 \big)^p \cdot \rho^{6p} \vol \\
        &\leq - \frac{1}{K} \frac{\del}{\del t} \bigg( \int_M |\Ric|^2 \cdot \big( |\Rm|^2 + |T|^4 \big)^{p-\frac{1}{2}} \cdot \rho^{6p} \vol \bigg) - C_2 \frac{\del}{\del t} \bigg( \int_M |T|^2 \cdot \big( |\Rm|^2 + |T|^4 \big)^{p-\frac{1}{2}} \cdot \rho^{6p} \vol \bigg) \\*
        &\qquad - \frac{2 C_3 K}{2p - 1} \frac{\del}{\del t} \bigg( \int_M \big( |\Rm|^2+\lambda_p|T|^4 \big)^{p-\frac{1}{2}} \cdot \rho^{6p} \vol \bigg) \\*
        &\qquad + CK \int_M \big( |\Rm|^2 + |T|^4 \big)^{p-\frac{1}{2}} \cdot |\nabla \rho|^2 \cdot \rho^{6p-2} \vol + CK \int_M \big( |\Rm|^2 + |T|^4 \big)^p \cdot \rho^{6p} \vol.
    \end{align*}
    }

The result follows by rearranging and relabelling constants.
\end{proof}

We use the integral estimate above to establish local $L^p$ boundedness of the function $\big( |\Rm|^2 + |T|^4 \big)$.

\begin{restatable}{lem}{lemB}
\label{lemB}
    Let $\varphi(t)$ be a smooth solution to a Ricci-harmonic flow \eqref{eqn-RHF} on $M^7$ defined on $[0,\tau]$. Suppose that there are positive constants $A, K$ and a point $x_0 \in M$ such that the ball $B_{g(0)}(x_0, \frac{A}{\sqrt{K}})$ is compactly contained in $M$ and that
    \begin{align*}
        \wtilde{\Lambda} = \big( |\Ric|^2 + |T|^4 \big)^{\frac{1}{2}} \leq K \text{ on } B_{g(0)} \Big( x_0, \frac{A}{\sqrt{K}} \Big) \times [0,\tau].
    \end{align*}
    Then, for any $p \geq \frac{5}{2}$, there exists a positive constant $C$ depending on $p$ (and the lower-order terms in the flow) such that for all $t \in [0,\tau]$
    \begin{align*}
        \int_{B_{g(0)} (x_0, \frac{A}{2 \sqrt{K}})} \big( |\Rm|^2 + |T|^4 \big)^p (x,t) \vol(t) &\leq C e^{C K\tau} \int_{B_{g(0)}(x_0, \frac{A}{\sqrt{K}})} \big( |\Rm|^2 + |T|^4 \big)^p (x,0) \vol(0) \\
        &\qquad + C e^{C K\tau} K^{2p} \big( 1 + A^{-4p} \big) \Vol_{g(t)} \bigg( B_{g(0)} \Big( x_0, \frac{A}{\sqrt{K}} \Big) \bigg)
    \end{align*}
\end{restatable}

\begin{proof}
    Since $\big( |\Ric| + |T|^2 \big) (x,t) \leq K$ on the ball and the underlying metrics $g$ evolve via the Ricci flow plus terms quadratic in torsion, it follows that
    \begin{align}
        e^{-\ell Kt} g_{ij}(x,0) \leq g_{ij}(x,t) \leq e^{\ell Kt} g_{ij} (x,0) \label{eqn-unif-equiv-RDF}
    \end{align}
    for all $t \in [0,\tau]$ where $\ell$ is a constant determined by the specific lower-order terms in the flow.

    Let $\rho$ be the cutoff function
    \begin{align*}
        \rho(x) :=
        \begin{cases}
            1, & \text{ if } d_{g(0)}(x_0,x) \leq \frac{A}{2 \sqrt{K}}, \\
            \frac{3A - 4\sqrt{K} d_{g(0)}(x_0,x)}{A}, & \text{ if } \frac{A}{2 \sqrt{K}} \leq d_{g(0)}(x_0,x) \leq \frac{3A}{4\sqrt{K}}, \\
            0, & \text{ if } d_{g(0)}(x_0,x) \geq \frac{3A}{4 \sqrt{K}}.
        \end{cases}.
    \end{align*}
    This function is Lipschitz and is compactly supported in $B_{g(0)}(x_0,\frac{A}{\sqrt{K}})$.

    By our assumption, we have that $|\Ric|(x,t) \leq K$ on the support of $\rho$. We also have that
    \begin{align*}
        |\nabla \rho|_{g(t)} \leq e^{\frac{\ell K\tau}{2}} |\nabla \rho|_{g(0)} \leq \frac{4 \sqrt{K}}{A} e^{\frac{\ell K\tau}{2}}.
    \end{align*}

    We can now use Lemma \ref{lemA} to obtain that
 \begin{align*}
&\frac{d}{dt}\bigg[ \int_M\Big(\big(|\Rm|^2+|T|^4\big)^{\frac{1}{2}}
 + \frac{1}{K} |\Ric|^2+C_1|T|^2\Big) \cdot \big(|\Rm|^2+|T|^4\big)^{p-\frac{1}{2}} \cdot \rho^{6p}  \vol\\
 &\qquad +C_2 K\int_M\big(|\Rm|^2+\lambda_p|T|^4\big)^{p-\frac{1}{2}} \cdot \rho^{6p}\vol\bigg] \\
        &\leq C_3 K \int_M \big( |\Rm|^2 + |T|^4 \big)^{p-\frac{1}{2}} \cdot |\nabla \rho|^2 \cdot \rho^{6p-2} \vol + C_3 K \int_M \big( |\Rm|^2 + |T|^4 \big)^p \cdot \rho^{6p} \vol.
\end{align*}   

    Using Young's inequality and properties of our chosen function $\rho$, we have
    \begin{align*}
        &C_3 K \int_M \big( |\Rm|^2 + |T|^4 \big)^{p-\frac{1}{2}} \cdot |\nabla \rho|^2 \cdot \rho^{6p-2} \vol \\
        &\leq C K \int_M \big( |\Rm|^2 + |T|^4 \big)^p \cdot \rho^{6p} \vol + C K \int_M |\nabla \rho|^{4p} \cdot \rho^{2p} \vol \\
        &\leq C K \int_M \big( |\Rm|^2 + |T|^4 \big)^p \cdot \rho^{6p} \vol + C K^{2p+1} A^{-4p} e^{2p \ell K \tau} \Vol_{g(t)} \bigg( B_{g(0)} \Big( x_0, \frac{A}{\sqrt{K}} \Big) \bigg).
    \end{align*}

    By uniform equivalence of metrics along the Ricci(-harmonic) flow \eqref{eqn-unif-equiv-RDF}, we also have
    \begin{align*}
        \Vol_{g(t)} \bigg( B_{g(0)} \Big( x_0, \frac{A}{\sqrt{K}} \Big) \bigg) \leq e^{\frac{7 \ell K\tau}{2}} \Vol_{g(\tau)} \bigg( B_{g(0)} \Big( x_0, \frac{A}{\sqrt{K}} \Big) \bigg)
    \end{align*}
    for all $t \in [0,\tau]$. For this comparison integrate the logarithmic derivative between $t$ and $\tau$ directly. The eigenvalues relative to the metric at $\tau$ lie between $e^{-\ell K(\tau-t)}$ and $e^{\ell K(\tau-t)}$. The volume density is the square root of their product. This also gives the reverse volume inequality.

    It follows that if we set
\begin{align*}
U(t)&=\int_M\left(\left(|\Rm|^2+|T|^4\right)^{\frac 12}
 +\frac 1K |\Ric|^2+C_1|T|^2\right)\left(|\Rm|^2+|T|^4\right)^{p-\frac 12}\rho^{6p}\vol \\
 & \qquad +C_2K\int_M\left(|\Rm|^2+\lambda_p|T|^4\right)^{p-\frac 12}\rho^{6p}\vol,
\end{align*}
 then
    \begin{align*}
        \frac{\del}{\del t} U \leq C K U + C K^{2p+1} A^{-4p} e^{2p \ell K\tau} e^{\frac{7 \ell K \tau}{2}} \Vol_{g(\tau)} \bigg( B_{g(0)} \Big( x_0, \frac{A}{\sqrt{K}} \Big) \bigg).
    \end{align*}

    By Gr\"{o}nwall's inequality, it follows that
    \begin{align*}
        U(t) \leq e^{CK \tau} \bigg[ U(0) + K^{2p} A^{-4p} e^{2p \ell K \tau} e^{\frac{7 \ell K \tau}{2}} \Vol_{g(\tau)} \bigg( B_{g(0)} \Big( x_0, \frac{A}{\sqrt{K}} \Big) \bigg) \bigg].
    \end{align*}

    We can check that by our assumption and Young's inequality again we have $\frac{|\Ric(0)|^2}{K}+C_1|T(0)|^2\le(1+C_1)K$ and
$(|\Rm|^2+\lambda_p|T|^4)^{p-\frac 12}\le\lambda_p^{p-\frac 12}(|\Rm|^2+|T|^4)^{p-\frac 12}$. For $y\ge0$,
$K y^{p-\frac 12}\le(1-\frac{1}{2p})y^p+\frac{K^{2p}}{2p}$. Thus
    \begin{align*}
        U(0) &\leq \int_M \big( |\Rm|^2 + |T|^4 \big)^p (x,0) \cdot \rho^{6p}(x) \vol(0) + CK \int_M \big( |\Rm|^2 + |T|^4 \big)^{p-\frac{1}{2}}(x,0) \cdot \rho^{6p}(x) \vol(0) \\
        &\leq C \int_M \big( |\Rm|^2 + |T|^4 \big)^p(x,0) \cdot \rho^{6p}(x) \vol(0) + CK^{2p} e^{\frac{7 \ell K \tau}{2}} \Vol_{g(\tau)} \bigg( B_{g(0)} \Big( x_0,\frac{A}{\sqrt{K}} \Big) \bigg).
    \end{align*}

    As such, by our choice of $\rho$, we get that
    \begin{align*}
    \int_{B_{g(0)} (x_0, \frac{A}{2 \sqrt{K}})} \big( |\Rm|^2 + |T|^4 \big)^p (x,t) \vol(t) &\leq C e^{CK \tau} \int_{B_{g(0)} (x_0, \frac{A}{\sqrt{K}})} \big( |\Rm|^2 + |T|^4 \big)^p (x,0) \vol(0) \\
    &\qquad + C e^{CK \tau} K^{2p} \big( 1 + A^{-4p} \big) \Vol_{g(\tau)} \bigg( B_{g(0)} \Big( x_0, \frac{A}{\sqrt{K}} \Big) \bigg)
    \end{align*}
as an estimate with terminal volume. Replacing it by the time-$t$ volume costs at most $e^{\frac{7\ell K\tau}{2}}$, which proves the statement. Notice that we also obtained an estimate for the integral with $\rho^{6p}$ before restricting to the half ball. Replacing $\rho$ by a cutoff equal to one on three quarters of the ball, zero outside seven eighths, changes $4$ to $8$ in the gradient bound and $4^{4p}$ to $8^{4p}$ in the forcing constant. This gives the weighted estimate used in Lemma~\ref{lemD}.
\end{proof}

\subsection{\texorpdfstring{$L^p$}{Lp}-Boundedness of \texorpdfstring{$\nabla T$}{nabla T}}
\label{subsect-L^p-nabla-T}

Let us now consider the function $\big( |\Rm|^2 + |\nabla T|^2 + |T|^4 \big)$. Since we have already established local $L^p$-boundedness of $|\Rm|^2$ and $|T|^4$, we are allowed to have certain ``bad" terms that we couldn't previously use.

\begin{restatable}{lem}{lemC}
\label{lemC}
    Let $\varphi(t)$ be a smooth solution to a Ricci-harmonic flow \eqref{eqn-RHF} on $M^7$ defined on $[0,\tau]$. Suppose that we have the uniform bound
    \begin{align*}
        \sup_\Omega \wtilde{\Lambda} = \sup_\Omega \big( |\Ric|^2 + |T|^4 \big)^{\frac{1}{2}} \leq K(t)
    \end{align*}
    on some open $\Omega \subset M$ with $K(t)>0$ for $0\le t\le\tau$. Let $\rho:\Omega\to[0,1]$ be a time-independent Lipschitz function compactly supported in $\Omega$. Then, for any $p \geq \frac{5}{2}$, there exist positive constants $C_1$, $C_2$ depending on $p$ (and the lower-order terms in the flow) such that
    \begin{align*}
        &\frac{\del}{\del t} \bigg( \int_M \big( |\Rm|^2 + |\nabla T|^2 + |T|^4 \big)^p \cdot \rho^{6p} \vol \bigg) + C_1 \frac{\del}{\del t} \bigg( \int_M |T|^2 \cdot \big( |\Rm|^2 + |\nabla T|^2 + |T|^4 \big)^{p-\frac{1}{2}} \cdot \rho^{6p} \vol \bigg) \\
        &\leq C_2 \int_M |\Rm|^2 \cdot \big( |\Rm|^2 + |\nabla T|^2 + |T|^4 \big)^{p-\frac{1}{2}} \cdot \rho^{6p} \vol \\*
        &\qquad + C_2 \int_M \big( |\Rm|^2 + |\nabla T|^2 + |T|^4 \big)^{p-1} \cdot |\nabla \rho|^6 \cdot \rho^{6p-6} \vol + C_2 K \int_M \big( |\Rm|^2 + |\nabla T|^2 + |T|^4 \big)^p \cdot \rho^{6p} \vol
    \end{align*}
\end{restatable}

\begin{proof}
    The method is similar to that of Lemma \ref{lemA}. We compute that
    {\allowdisplaybreaks
    \begin{align*}
        &\frac{\del}{\del t} \bigg( \int_M \big( |\Rm|^2 + |\nabla T|^2 + |T|^4 \big)^p \cdot \rho^{6p} \vol \bigg) \\*
        &= \int_M \Big( \frac{\del}{\del t} \big( |\Rm|^2 + |\nabla T|^2 + |T|^4 \big)^p \Big) \cdot \rho^{6p} \vol + \int_M \big( |\Rm|^2 + |\nabla T|^2 + |T|^4 \big)^p \big(\Ric + T * T \big) \cdot \rho^{6p} \vol \\
        &\leq C \int_M \big( |\Rm|^2 + |\nabla T|^2 + |T|^4 \big)^{p-1} \cdot \big( \nabla^3 T * \nabla T \big) \cdot \rho^{6p} \vol \\*
        &\qquad + C \int_M \big( |\Rm|^2 + |\nabla T|^2 + |T|^4 \big)^{p-1} \cdot \big( \nabla^2 \Ric * \Rm + \nabla^2 \Ric * \nabla T \big) \cdot \rho^{6p} \vol \\*
        &\qquad + C \int_M \big( |\Rm|^2 + |\nabla T|^2 + |T|^4 \big)^{p-1} \cdot \big( \nabla^2 T * \nabla T * T + \nabla^2 T * T * T * T + \nabla^2 \cal{A} * \Rm \\*
        &\qquad \qquad \qquad \qquad \qquad \qquad \qquad \qquad \qquad \qquad + \nabla \Ric * \nabla T * T + \nabla \Ric * T * T * T \big) \cdot \rho^{6p} \vol \\*
        &\qquad + C \int_M \big( |\Rm|^2 + |\nabla T|^2 + |T|^4 \big)^{p-1} \cdot \big( \nabla T * \nabla T * \nabla T + \nabla T * \nabla T * T * T + \nabla T * T * T * T * T \\*
        &\qquad \qquad \qquad \qquad \qquad \qquad \qquad \qquad \qquad \qquad + \Ric * \Rm * \Rm + \Ric * \nabla T * \nabla T \\*
        &\qquad \qquad \qquad \qquad \qquad \qquad \qquad \qquad \qquad \qquad + \Rm * \Rm * \cal{A} + \Ric * T * T * T * T \big) \cdot \rho^{6p} \vol \\*
        &\qquad + CK \int_M \big( |\Rm|^2 + |\nabla T|^2 + |T|^4 \big)^p \cdot \rho^{6p} \vol.
    \end{align*}
    }
    We note here that some terms that previously required integration by parts are now generically ``good".

    Using integration by parts, we can bound the first term above by
    {\allowdisplaybreaks
    \begin{align*}
        &C \int_M \big( |\Rm|^2 + |\nabla T|^2 + |T|^4 \big)^{p-1} \cdot \big( \nabla^3 T * \nabla T \big) \cdot \rho^{6p} \vol \\*
        &\leq C \int_M \big( |\Rm|^2 + |\nabla T|^2 + |T|^4 \big)^{p-1} \cdot \big( \nabla^2 T * \nabla^2 T \big) \cdot \rho^{6p} \vol \\*
        &\qquad + C \int_M \big( |\Rm|^2 + |\nabla T|^2 + |T|^4 \big)^{p-1} \cdot \big( \nabla^2 T * \nabla T * T \big) \cdot \rho^{6p} \vol \\*
        &\qquad + C \int_M \big( |\Rm|^2 + |\nabla T|^2 + |T|^4 \big)^{p-1} \cdot \big( \nabla^2 T * \nabla T \big) * \nabla \rho^{6p} \\*
        &\qquad + C \int_M \nabla \big( |\Rm|^2 + |\nabla T|^2 + |T|^4 \big)^{p-1} \cdot \big( \nabla^2 T * \nabla T \big) \cdot \rho^{6p} \vol \\
        &\leq C \int_M |\nabla T|^2 \cdot \big( |\Rm|^2 + |\nabla T|^2 + |T|^4 \big)^{p-\frac{1}{2}} \cdot \rho^{6p} \vol \\*
        &\qquad + C \int_M \big( |\nabla \Rm|^2 + |\nabla^2 T|^2 + 2 |\nabla T|^2 \cdot |T|^2 \big) \cdot \big( |\Rm|^2 + |\nabla T|^2 + |T|^4 \big)^{p-1} \cdot \rho^{6p} \vol \\*
        &\qquad + C \int_M \big( |\Rm|^2 + |\nabla T|^2 + |T|^4 \big)^{p-1} \cdot |\nabla \rho|^6 \cdot \rho^{6p-6} \vol + CK \int_M \big( |\Rm|^2 + |\nabla T|^2 + |T|^4 \big)^p \cdot \rho^{6p} \vol.
    \end{align*}
    }

Here for the third  term after integration by parts we use the more general form of Young's inequality with exponents $2$, $3$, and $6$ on the factors $|\nabla^2 T| \cdot \Lambda^{p-1}\cdot \rho^{3p}$, $|\nabla T| \cdot \Lambda^{\frac{2(p-1)}{3}} \cdot \rho^{2p}$, and $\Lambda^{\frac{p-1}{3}} \cdot |\nabla \rho| \cdot \rho^{p-1}$ respectively to get
\begin{align*}
 &C|\nabla^2T| \cdot |\nabla T| \cdot \Lambda^{2p-2} \cdot |\nabla\rho| \cdot \rho^{6p-1} \\
 &\le C(|\nabla\Rm|^2+|\nabla^2T|^2+2|\nabla T|^2 \cdot |T|^2) \cdot \Lambda^{2p-2} \cdot \rho^{6p}
       +C|\nabla T|^2 \cdot \Lambda^{2p-1} \cdot \rho^{6p} + C \Lambda^{2p-2} \cdot |\nabla \rho|^6 \cdot \rho^{6p-6}.
\end{align*}
We shall also use this form of Young's inequality with these exponents to obtain terms with the factor $|\nabla \rho|^6 \cdot \rho^{6p-6}$ in other computations later in the proof.

    Similarly, the second term can be bounded above by
    \begin{align*}
        &C \int_M \big( |\Rm|^2 + |\nabla T|^2 + |T|^4 \big)^{p-1} \cdot \big( \nabla^2 \Ric * \Rm + \nabla^2 \Ric * \nabla T \big) \cdot \rho^{6p} \vol \\
        &\leq C \int_M |\nabla T|^2 \cdot \big( |\Rm|^2 + |\nabla T|^2 + |T|^4 \big)^{p-\frac{1}{2}} \cdot \rho^{6p} \vol \\
        &\qquad + C \int_M \big( |\nabla \Rm|^2 + |\nabla^2 T|^2 + 2 |\nabla T|^2 \cdot |T|^2 \big) \cdot \big( |\Rm|^2 + |\nabla T|^2 + |T|^4 \big)^{p-1} \cdot \rho^{6p} \vol \\
        &\qquad + C \int_M |\Rm|^2 \cdot \big( |\Rm|^2 + |\nabla T|^2 + |T|^4 \big)^{p-\frac{1}{2}} \cdot \rho^{6p} \vol \\
        &\qquad + C \int_M \big( |\Rm|^2 + |\nabla T|^2 + |T|^4 \big)^{p-1} \cdot |\nabla \rho|^6 \cdot \rho^{6p-6} \vol + CK \int_M \big( |\Rm|^2 + |\nabla T|^2 + |T|^4 \big)^p \cdot \rho^{6p} \vol.
    \end{align*}

    The other terms can be dealt using Young's inequality or directly with as before and so we get that
    \begin{align*}
        &\frac{\del}{\del t} \bigg( \int_M \big( |\Rm|^2 + |\nabla T|^2 + |T|^4 \big)^p \cdot \rho^{6p} \vol \bigg) \\
        &\leq \underbrace{C_1 \int_M |\nabla T|^2 \cdot \big( |\Rm|^2 + |\nabla T|^2 + |T|^4 \big)^{p-\frac{1}{2}} \cdot \rho^{6p} \vol}_{\mathbf{I}} \\
        &\qquad \underbrace{+ \, C_2 \int_M \big( |\nabla \Rm|^2 + |\nabla^2 T|^2 + 2 |\nabla T|^2 \cdot |T|^2 \big) \cdot \big( |\Rm|^2 + |\nabla T|^2 + |T|^4 \big)^{p-1} \cdot \rho^{6p} \vol}_{\mathbf{I}} \\
        &\qquad + C \int_M |\Rm|^2 \cdot \big( |\Rm|^2 + |\nabla T|^2 + |T|^4 \big)^{p-\frac{1}{2}} \cdot \rho^{6p} \vol \\
        &\qquad + C \int_M \big( |\Rm|^2 + |\nabla T|^2 + |T|^4 \big)^{p-1} \cdot |\nabla \rho|^6 \cdot \rho^{6p-6} \vol + CK \int_M \big( |\Rm|^2 + |\nabla T|^2 + |T|^4 \big)^p \cdot \rho^{6p} \vol. \numberthis \label{eqn-aux_3}
    \end{align*}

    From here, we use \eqref{eqn-nabla-T^2} to note that
    {\allowdisplaybreaks
    \begin{align*}
        \mathbf{I} &= C_1 \int_M |\nabla T|^2 \cdot \big( |\Rm|^2 + |\nabla T|^2 + |T|^4 \big)^{p-\frac{1}{2}} \cdot \rho^{6p} \vol \\*
        &\qquad + C_2 \int_M \big( |\nabla \Rm|^2 + |\nabla^2 T|^2 + 2 |\nabla T|^2 \cdot |T|^2 \big) \cdot \big( |\Rm|^2 + |\nabla T|^2 + |T|^4 \big)^{p-1} \cdot \rho^{6p} \vol \\
        &\leq \frac{C_1}{2} \int_M \bigg( \Big( \Delta - \frac{\del}{\del t} \Big) |T|^2 \bigg) \cdot \big( |\Rm|^2 + |\nabla T|^2 + |T|^4 \big)^{p-\frac{1}{2}} \cdot \rho^{6p} \vol \\*
        &\qquad + C \int_M \big( |\Rm|^2 + |\nabla T|^2 + |T|^4 \big)^{p-\frac{1}{2}} \cdot \big( \Rm * T * T + \nabla T * T * T + T * T * T * T \big) \cdot \rho^{6p} \vol \\*
        &\qquad + C_2 \int_M \big( |\nabla \Rm|^2 + |\nabla^2 T|^2 + 2 |\nabla T|^2 \cdot |T|^2 \big) \cdot \big( |\Rm|^2 + |\nabla T|^2 + |T|^4 \big)^{p-1} \cdot \rho^{6p} \vol \\
        &\leq -\frac{C_1}{2} \int_M \binner{\nabla |T|^2}{\nabla \big( |\Rm|^2 + |\nabla T|^2 + |T|^4 \big)^{p-\frac{1}{2}}} \cdot \rho^{6p} \vol - \frac{C_1}{2} \int_M \binner{\nabla |T|^2}{\nabla \rho^{6p}} \cdot \big( |\Rm|^2 + |\nabla T|^2 + |T|^4 \big)^{p-\frac{1}{2}} \vol \\*
        &\qquad - \frac{C_1}{2} \frac{\del}{\del t} \bigg( \int_M |T|^2 \cdot \big( |\Rm|^2 + |\nabla T|^2 + |T|^4 \big)^{p-\frac{1}{2}} \cdot \rho^{6p} \vol \bigg) + \frac{C_1}{2} \int_M |T|^2 \cdot \Big( \frac{\del}{\del t} \big( |\Rm|^2 + |\nabla T|^2 + |T|^4 \big)^{p-\frac{1}{2}} \Big) \cdot \rho^{6p} \vol \\*
        &\qquad + C_2 \int_M \big( |\nabla \Rm|^2 + |\nabla^2 T|^2 + 2 |\nabla T|^2 \cdot |T|^2 \big) \cdot \big( |\Rm|^2 + |\nabla T|^2 + |T|^4 \big)^{p-1} \cdot \rho^{6p} \vol \\*
        &\qquad + CK \int_M \big( |\Rm|^2 + |\nabla T|^2 + |T|^4 \big)^p \cdot \rho^{6p} \vol \\
        &\leq - \frac{C_1}{2} \frac{\del}{\del t} \bigg( \int_M |T|^2 \cdot \big( |\Rm|^2 + |\nabla T|^2 + |T|^4 \big)^{p-\frac{1}{2}} \cdot \rho^{6p} \vol \bigg) + \frac{C_1}{2} \int_M |T|^2 \cdot \Big( \frac{\del}{\del t} \big( |\Rm|^2 + |\nabla T|^2 + |T|^4 \big)^{p-\frac{1}{2}} \Big) \cdot \rho^{6p} \vol \\*
        &\qquad + \alpha \int_M |\nabla T|^2 \cdot \big( |\Rm|^2 + |\nabla T|^2 + |T|^4 \big)^{p-\frac{1}{2}} \cdot \rho^{6p} \vol \\*
        &\qquad + C \int_M \big( |\nabla \Rm|^2 + |\nabla^2 T|^2 + 2 |\nabla T|^2 \cdot |T|^2 \big) \cdot \big( |\Rm|^2 + |\nabla T|^2 + |T|^4 \big)^{p-1} \cdot \rho^{6p} \vol \\*
        &\qquad + C \int_M \big( |\Rm|^2 + |\nabla T|^2 + |T|^4 \big)^{p-1} \cdot |\nabla \rho|^6 \cdot \rho^{6p-6} \vol + CK \int_M \big( |\Rm|^2 + |\nabla T|^2 + |T|^4 \big)^p \cdot \rho^{6p} \vol
    \end{align*}
    }

    The time derivative term that appears can be estimated as
    \begin{align*}
        &\frac{C_1}{2} \int_M |T|^2 \cdot \Big( \frac{\del}{\del t} \big( |\Rm|^2 + |\nabla T|^2 + |T|^4 \big)^{p-\frac{1}{2}} \Big) \cdot \rho^{6p} \vol \\
        &\leq C \int_M |T|^2 \cdot \big( |\Rm|^2 + |\nabla T|^2 + |T|^4 \big)^{p-\frac{3}{2}} \cdot \big( \nabla^3 T * \nabla T \big) \cdot \rho^{6p} \vol \\
        &\qquad + C \int_M |T|^2 \cdot \big( |\Rm|^2 + |\nabla T|^2 + |T|^4 \big)^{p-\frac{3}{2}} \cdot \big( \nabla^2 \Ric * \Rm + \nabla^2 \Ric * \nabla T \big) \cdot \rho^{6p} \vol \\
        &\qquad + C \int_M |T|^2 \cdot \big( |\Rm|^2 + |\nabla T|^2 + |T|^4 \big)^{p-\frac{3}{2}} \cdot \big( \nabla^2 T * \nabla T * T + \nabla^2 T * T * T * T + \nabla^2 \cal{A} * \Rm \\
        &\qquad \qquad \qquad \qquad \qquad \qquad \qquad \qquad \qquad \qquad + \nabla \Ric * \nabla T * T + \nabla \Ric * T * T * T \big) \cdot \rho^{6p} \vol \\
        &\qquad + C \int_M |T|^2 \cdot \big( |\Rm|^2 + |\nabla T|^2 + |T|^4 \big)^{p-\frac{3}{2}} \cdot \big( \nabla T * \nabla T * \nabla T + \nabla T * \nabla T * T * T + \nabla T * T * T * T * T \\
        &\qquad \qquad \qquad \qquad \qquad \qquad \qquad \qquad \qquad \qquad + \Ric * \Rm * \Rm + \Ric * \nabla T * \nabla T \\
        &\qquad \qquad \qquad \qquad \qquad \qquad \qquad \qquad \qquad \qquad + \Rm * \Rm * \cal{A} + \Ric * T * T * T * T \big) \cdot \rho^{6p} \vol.
    \end{align*}
The new multiplier relative to the calculation at the start of this proof is $\frac{|T|^2}{\Lambda}$, up to constants, since $|T|^2\Lambda^{2p-3}\le\Lambda^{2p-2}$. A possible $|T|^6$ term in this calculation contributes at most $CK\Lambda^{2p}$ after multiplication. We include this bound on the right in the following estimates.    

    Once again, integration by parts on the first two terms of this yields
    {\allowdisplaybreaks
    \begin{align*}
        &C \int_M |T|^2 \cdot \big( |\Rm|^2 + |\nabla T|^2 + |T|^4 \big)^{p-\frac{3}{2}} \cdot \big( \nabla^3 T * \nabla T \big) \cdot \rho^{6p} \vol \\*
        &\leq C \int_M |T|^2 \cdot \big( |\Rm|^2 + |\nabla T|^2 + |T|^4 \big)^{p-\frac{3}{2}} \cdot \big( \nabla^2 T * \nabla^2 T \big) \cdot \rho^{6p} \vol \\*
        &\qquad + C \int_M |T|^2 \cdot \big( |\Rm|^2 + |\nabla T|^2 + |T|^4 \big)^{p-\frac{3}{2}} \cdot \big( \nabla^2 T * \nabla T * T \big) \cdot \rho^{6p} \vol \\*
        &\qquad + C \int_M |T|^2 \cdot \big( |\Rm|^2 + |\nabla T|^2 + |T|^4 \big)^{p-\frac{3}{2}} \cdot \big( \nabla^2 T * \nabla T \big) * \nabla \rho^{6p} \\*
        &\qquad + C \int_M \nabla |T|^2 \cdot \big( |\Rm|^2 + |\nabla T|^2 + |T|^4 \big)^{p-\frac{3}{2}} \cdot \big( \nabla^2 T * \nabla T \big) \cdot \rho^{6p} \vol \\*
        &\qquad + C \int_M |T|^2 \cdot \nabla \big( |\Rm|^2 + |\nabla T|^2 + |T|^4 \big)^{p-\frac{3}{2}} \cdot \big( \nabla^2 T * \nabla T \big) \cdot \rho^{6p} \vol \\
        &\leq \alpha \int_M |\nabla T|^2 \cdot \big( |\Rm|^2 + |\nabla T|^2 + |T|^4 \big)^{p-\frac{1}{2}} \cdot \rho^{6p} \vol \\*
        &\qquad + C \int_M \big( |\nabla \Rm|^2 + |\nabla^2 T|^2 + 2 |\nabla T|^2 \cdot |T|^2 \big) \cdot \big( |\Rm|^2 + |\nabla T|^2 + |T|^4 \big)^{p-1} \cdot \rho^{6p} \vol \\*
        &\qquad + C \int_M \big( |\Rm|^2 + |\nabla T|^2 + |T|^4 \big)^{p-1} \cdot |\nabla \rho|^6 \cdot \rho^{6p-6} \vol + CK \int_M \big( |\Rm|^2 + |\nabla T|^2 + |T|^4 \big)^p \cdot \rho^{6p} \vol.
    \end{align*}
    }
    and
    \begin{align*}
        &C \int_M |T|^2 \cdot \big( |\Rm|^2 + |\nabla T|^2 + |T|^4 \big)^{p-\frac{3}{2}} \cdot \big( \nabla^2 \Ric * \Rm + \nabla^2 \Ric * \nabla T \big) \cdot \rho^{6p} \vol \\
        &\leq \alpha \int_M |\nabla T|^2 \cdot \big( |\Rm|^2 + |\nabla T|^2 + |T|^4 \big)^{p-\frac{1}{2}} \cdot \rho^{6p} \vol \\
        &\qquad + C \int_M \big( |\nabla \Rm|^2 + |\nabla^2 T|^2 + 2 |\nabla T|^2 \cdot |T|^2 \big) \cdot \big( |\Rm|^2 + |\nabla T|^2 + |T|^4 \big)^{p-1} \cdot \rho^{6p} \vol \\
        &\qquad + C \int_M |\Rm|^2 \cdot \big( |\Rm|^2 + |\nabla T|^2 + |T|^4 \big)^{p-\frac{1}{2}} \cdot \rho^{6p} \vol \\
        &\qquad + C \int_M \big( |\Rm|^2 + |\nabla T|^2 + |T|^4 \big)^{p-1} \cdot |\nabla \rho|^6 \cdot \rho^{6p-6} \vol + CK \int_M \big( |\Rm|^2 + |\nabla T|^2 + |T|^4 \big)^p \cdot \rho^{6p} \vol. \numberthis \label{eqn-aux_4}
    \end{align*}
    while the rest of the terms are bounded as usual.

    Overall, we have that
    {\allowdisplaybreaks
    \begin{align*}
        \mathbf{I} &= C_1 \int_M |\nabla T|^2 \cdot \big( |\Rm|^2 + |\nabla T|^2 + |T|^4 \big)^{p-\frac{1}{2}} \cdot \rho^{6p} \vol \\*
        &\qquad + C_2 \int_M \big( |\nabla \Rm|^2 + |\nabla^2 T|^2 + 2 |\nabla T|^2 \cdot |T|^2 \big) \cdot \big( |\Rm|^2 + |\nabla T|^2 + |T|^4 \big)^{p-1} \cdot \rho^{6p} \vol \\*
        &\leq - \frac{C_1}{2} \frac{\del}{\del t} \bigg( \int_M |T|^2 \cdot \big( |\Rm|^2 + |\nabla T|^2 + |T|^4 \big)^{p-\frac{1}{2}} \cdot \rho^{6p} \vol \bigg) \\*
        &\qquad + 3 \alpha \int_M |\nabla T|^2 \cdot \big( |\Rm|^2 + |\nabla T|^2 + |T|^4 \big)^{p-\frac{1}{2}} \cdot \rho^{6p} \vol \\*
        &\qquad + \underbrace{C_3 \int_M \big( |\nabla \Rm|^2 + |\nabla^2 T|^2 + 2 |\nabla T|^2 \cdot |T|^2 \big) \cdot \big( |\Rm|^2 + |\nabla T|^2 + |T|^4 \big)^{p-1} \cdot \rho^{6p} \vol}_{\mathbf{I'}} \\*
        &\qquad + C \int_M |\Rm|^2 \cdot \big( |\Rm|^2 + |\nabla T|^2 + |T|^4 \big)^{p-\frac{1}{2}} \cdot \rho^{6p} \vol \\*
        &\qquad + C \int_M \big( |\Rm|^2 + |\nabla T|^2 + |T|^4 \big)^{p-1} \cdot |\nabla \rho|^6 \cdot \rho^{6p-6} \vol + CK \int_M \big( |\Rm|^2 + |\nabla T|^2 + |T|^4 \big)^p \cdot \rho^{6p} \vol.
    \end{align*}
    }
We now fix $\alpha=\frac{C_1}{10}$. The constant $C_3$ is allowed to depend on this choice. It is important that the estimates below hold for any $\beta>0$ once $C_3$ is fixed.
    
We now apply \eqref{eqn-nabla-Rm^2}, \eqref{eqn-nabla^2-T^2}, and \eqref{eqn-nabla-T^2-T^2} to get that
    {\allowdisplaybreaks
    \begin{align*}
        \mathbf{I'} &= C_3 \int_M \big( |\nabla \Rm|^2 + |\nabla^2 T|^2 + 2 |\nabla T|^2 \cdot |T|^2 \big) \cdot \big( |\Rm|^2 + |\nabla T|^2 + |T|^4 \big)^{p-1} \cdot \rho^{6p} \vol \\*
        &\leq \frac{C_3}{2} \int_M \bigg( \Big( \Delta - \frac{\del}{\del t} \Big) \big( |\Rm|^2 + |\nabla T|^2 + |T|^4 \big) \Big) \cdot \big( |\Rm|^2 + |\nabla T|^2 + |T|^4 \big)^{p-1} \cdot \rho^{6p} \vol \\*
        &\qquad + C \int_M \big( |\Rm|^2 + |\nabla T|^2 + |T|^4 \big)^{p-1} \cdot \big( \nabla T * \nabla T * \nabla T + \Rm * \nabla T * \nabla T \big) \cdot \rho^{6p} \vol \\*
        &\qquad + C \int_M \big( |\Rm|^2 + |\nabla T|^2 + |T|^4 \big)^{p-1} \cdot \big( \nabla^2 T * \nabla T * T + \nabla^2 \cal{A} * \Rm + \nabla \Rm * \nabla T * T \big) \cdot \rho^{6p} \vol \\*
        &\qquad + C \int_M \big( |\Rm|^2 + |\nabla T|^2 + |T|^4 \big)^{p-1} \cdot \big( \nabla T * \nabla T * T * T + \nabla T * T * T * T * T + T * T * T * T * T * T \\*
        &\qquad \qquad \qquad \qquad \qquad \qquad \qquad \qquad \qquad \qquad + \Rm * \nabla T * T * T + \Rm * T * T * T * T \\*
        &\qquad \qquad \qquad \qquad \qquad \qquad \qquad \qquad \qquad \qquad + \Rm * \Rm * \Rm + \Rm * \Rm * \cal{A} \big) \cdot \rho^{6p} \vol \\
        &\leq -\frac{C_3}{2} \int_M \binner{\nabla \big( |\Rm|^2 + |\nabla T|^2 + |T|^4 \big)}{\nabla \big( |\Rm|^2 + |\nabla T|^2 + |T|^4 \big)^{p-1}} \cdot \rho^{6p} \vol \\*
        &\qquad - \frac{C_3}{2} \int_M \binner{ \nabla \big( |\Rm|^2 + |\nabla T|^2 + |T|^4 \big)}{\nabla \rho^{6p}} \cdot \big( |\Rm|^2 + |\nabla T|^2 + |T|^4 \big)^{p-1} \vol \\*
        &\qquad - \frac{C_3}{2(p-1)} \frac{C_3}{2p} \frac{\del}{\del t} \bigg( \int_M \big( |\Rm|^2 + |\nabla T|^2 + |T|^4 \big)^p \cdot \rho^{6p} \vol \bigg) \\*
        &\qquad + C \int_M \big( |\Rm|^2 + |\nabla T|^2 + |T|^4 \big)^{p-1} \cdot \big( \nabla T * \nabla T * \nabla T + \Rm * \nabla T * \nabla T \big) \cdot \rho^{6p} \vol \\*
        &\qquad + \beta \int_M \big( |\nabla \Rm|^2 + |\nabla^2 T|^2 + 2 |\nabla T|^2 \cdot |T|^2 \big) \cdot \big( |\Rm|^2 + |\nabla T|^2 + |T|^4 \big)^{p-1} \cdot \rho^{6p} \vol \\*
        &\qquad + C \int_M |\Rm|^2 \cdot \big( |\Rm|^2 + |\nabla T|^2 + |T|^4 \big)^{p-\frac{1}{2}} \cdot \rho^{6p} \vol \\*
        &\qquad + CK \int_M \big( |\Rm|^2 + |\nabla T|^2 + |T|^4 \big)^p \cdot \rho^{6p} \vol \\
        &\leq - \frac{C_3}{2(p-1)} \frac{C_3}{2p} \frac{\del}{\del t} \bigg( \int_M \big( |\Rm|^2 + |\nabla T|^2 + |T|^4 \big)^p \cdot \rho^{6p} \vol \bigg) \\*
        &\qquad + C \int_M \big( |\Rm|^2 + |\nabla T|^2 + |T|^4 \big)^{p-1} \cdot \big( \nabla T * \nabla T * \nabla T + \Rm * \nabla T * \nabla T \big) \cdot \rho^{6p} \vol \\*
        &\qquad + \alpha \int_M |\nabla T|^2 \cdot \big( |\Rm|^2 + |\nabla T|^2 + |T|^4 \big)^{p-\frac{1}{2}} \cdot \rho^{6p} \vol \\*
        &\qquad + 2\beta \int_M \big( |\nabla \Rm|^2 + |\nabla^2 T|^2 + 2 |\nabla T|^2 \cdot |T|^2 \big) \cdot \big( |\Rm|^2 + |\nabla T|^2 + |T|^4 \big)^{p-1} \cdot \rho^{6p} \vol \\*
        &\qquad + C \int_M |\Rm|^2 \cdot \big( |\Rm|^2 + |\nabla T|^2 + |T|^4 \big)^{p-\frac{1}{2}} \cdot \rho^{6p} \vol \\*
        &\qquad + C \int_M \big( |\Rm|^2 + |\nabla T|^2 + |T|^4 \big)^{p-1} \cdot |\nabla \rho|^6 \cdot \rho^{6p-6} \vol + CK \int_M \big( |\Rm|^2 + |\nabla T|^2 + |T|^4 \big)^p \cdot \rho^{6p} \vol.
    \end{align*}
    }

    Integrating the second term by parts, we get
    \begin{align*}
        &C \int_M \big( |\Rm|^2 + |\nabla T|^2 + |T|^4 \big)^{p-1} \cdot \big( \nabla T * \nabla T * \nabla T + \Rm * \nabla T * \nabla T \big) \cdot \rho^{6p} \vol \\
        &\leq C \int_M \big( |\Rm|^2 + |\nabla T|^2 + |T|^4 \big)^{p-1} \cdot \big( T * \nabla^2 T * \nabla T + \nabla \Rm * T * \nabla T + \Rm * T * \nabla^2 T \big) \cdot \rho^{6p} \vol \\
        &\qquad + C \int_M \big( |\Rm|^2 + |\nabla T|^2 + |T|^4 \big)^{p-1} \cdot \big( T * \nabla T * \nabla T * T + \Rm * T * \nabla T * T \big) \cdot \rho^{6p} \vol \\
        &\qquad + C \int_M \big( |\Rm|^2 + |\nabla T|^2 + |T|^4 \big)^{p-1} \cdot \big( T * \nabla T * \nabla T + \Rm * T * \nabla T \big) * \nabla \rho^{6p} \vol \\
        &\qquad + C \int_M \nabla \big( |\Rm|^2 + |\nabla T|^2 + |T|^4 \big)^{p-1} \cdot \big( T * \nabla T * \nabla T + \Rm * T * \nabla T \big) \cdot \rho^{6p} \vol \\
        &\leq \alpha \int_M |\nabla T|^2 \cdot \big( |\Rm|^2 + |\nabla T|^2 + |T|^4 \big)^{p-\frac{1}{2}} \cdot \rho^{6p} \vol \\
        &\qquad + \beta \int_M \big( |\nabla \Rm|^2 + |\nabla^2 T|^2 + 2 |\nabla T|^2 \cdot |T|^2 \big) \cdot \big( |\Rm|^2 + |\nabla T|^2 + |T|^4 \big)^{p-1} \cdot \rho^{6p} \vol \\
        &\qquad + C \int_M \big( |\Rm|^2 + |\nabla T|^2 + |T|^4 \big)^{p-1} \cdot |\nabla \rho|^6 \cdot \rho^{6p-6} \vol + CK \int_M \big( |\Rm|^2 + |\nabla T|^2 + |T|^4 \big)^p \cdot \rho^{6p} \vol.
    \end{align*}

    Feeding this back into \eqref{eqn-aux_4} shows that
    {\allowdisplaybreaks
    \begin{align*}
        \mathbf{I} &= C_1 \int_M |\nabla T|^2 \cdot \big( |\Rm|^2 + |\nabla T|^2 + |T|^4 \big)^{p-\frac{1}{2}} \cdot \rho^{6p} \vol \\*
        &\qquad + C_2 \int_M \big( |\nabla \Rm|^2 + |\nabla^2 T|^2 + 2 |\nabla T|^2 \cdot |T|^2 \big) \cdot \big( |\Rm|^2 + |\nabla T|^2 + |T|^4 \big)^{p-1} \cdot \rho^{6p} \vol \\*
        &\leq - \frac{C_1}{2} \frac{\del}{\del t} \bigg( \int_M |T|^2 \cdot \big( |\Rm|^2 + |\nabla T|^2 + |T|^4 \big)^{p-\frac{1}{2}} \cdot \rho^{6p} \vol \bigg) \\*
        &\qquad - \frac{C_3}{2(p-1)} \frac{\del}{\del t} \bigg( \int_M \big( |\Rm|^2 + |\nabla T|^2 + |T|^4 \big)^p \cdot \rho^{6p} \vol \bigg) \\*
        &\qquad + 5 \alpha \int_M |\nabla T|^2 \cdot \big( |\Rm|^2 + |\nabla T|^2 + |T|^4 \big)^{p-\frac{1}{2}} \cdot \rho^{6p} \vol \\*
        &\qquad + 3 \beta \int_M \big( |\nabla \Rm|^2 + |\nabla^2 T|^2 + 2 |\nabla T|^2 \cdot |T|^2 \big) \cdot \big( |\Rm|^2 + |\nabla T|^2 + |T|^4 \big)^{p-1} \cdot \rho^{6p} \vol \\*
        &\qquad + C \int_M |\Rm|^2 \cdot \big( |\Rm|^2 + |\nabla T|^2 + |T|^4 \big)^{p-\frac{1}{2}} \cdot \rho^{6p} \vol \\*
        &\qquad + C \int_M \big( |\Rm|^2 + |\nabla T|^2 + |T|^4 \big)^{p-1} \cdot |\nabla \rho|^6 \cdot \rho^{6p-6} \vol + CK \int_M \big( |\Rm|^2 + |\nabla T|^2 + |T|^4 \big)^p \cdot \rho^{6p} \vol,
    \end{align*}
    }
    thus by taking $\alpha = \frac{C_1}{10}$ (as already chosen before) and $\beta = \frac{C_2}{6}$, we get
    {\allowdisplaybreaks
    \begin{align*}
        \mathbf{I} &= C_1 \int_M |\nabla T|^2 \cdot \big( |\Rm|^2 + |\nabla T|^2 + |T|^4 \big)^{p-\frac{1}{2}} \cdot \rho^{6p} \vol \\*
        &\qquad + C_2 \int_M \big( |\nabla \Rm|^2 + |\nabla^2 T|^2 + 2 |\nabla T|^2 \cdot |T|^2 \big) \cdot \big( |\Rm|^2 + |\nabla T|^2 + |T|^4 \big)^{p-1} \cdot \rho^{6p} \vol \\*
        &\leq - C_1 \frac{\del}{\del t} \bigg( \int_M |T|^2 \cdot \big( |\Rm|^2 + |\nabla T|^2 + |T|^4 \big)^{p-\frac{1}{2}} \cdot \rho^{6p} \vol \bigg) \\*
        &\qquad - \frac{C_3}{(p-1)} \frac{\del}{\del t} \bigg( \int_M \big( |\Rm|^2 + |\nabla T|^2 + |T|^4 \big)^p \cdot \rho^{6p} \vol \bigg) \\*
        &\qquad + C \int_M |\Rm|^2 \cdot \big( |\Rm|^2 + |\nabla T|^2 + |T|^4 \big)^{p-\frac{1}{2}} \cdot \rho^{6p} \vol \\*
        &\qquad + C \int_M \big( |\Rm|^2 + |\nabla T|^2 + |T|^4 \big)^{p-1} \cdot |\nabla \rho|^6 \cdot \rho^{6p-6} \vol + CK \int_M \big( |\Rm|^2 + |\nabla T|^2 + |T|^4 \big)^p \cdot \rho^{6p} \vol.
    \end{align*}
    }

    Equation \eqref{eqn-aux_3} now reads as
    \begin{align*}
        &\frac{\del}{\del t} \bigg( \int_M \big( |\Rm|^2 + |\nabla T|^2 + |T|^4 \big)^p \cdot \rho^{6p} \vol \bigg) \\*
        &\leq - C_1 \frac{\del}{\del t} \bigg( \int_M |T|^2 \cdot \big( |\Rm|^2 + |\nabla T|^2 + |T|^4 \big)^{p-\frac{1}{2}} \cdot \rho^{6p} \vol \bigg) \\*
        &\qquad - \frac{C_3}{(p-1)} \frac{\del}{\del t} \bigg( \int_M \big( |\Rm|^2 + |\nabla T|^2 + |T|^4 \big)^p \cdot \rho^{6p} \vol \bigg) \\*
        &\qquad + C \int_M |\Rm|^2 \cdot \big( |\Rm|^2 + |\nabla T|^2 + |T|^4 \big)^{p-\frac{1}{2}} \cdot \rho^{6p} \vol \\*
        &\qquad + C \int_M \big( |\Rm|^2 + |\nabla T|^2 + |T|^4 \big)^{p-1} \cdot |\nabla \rho|^6 \cdot \rho^{6p-6} \vol + CK \int_M \big( |\Rm|^2 + |\nabla T|^2 + |T|^4 \big)^p \cdot \rho^{6p} \vol
    \end{align*}
    and the result follows by rearranging and relabelling constants.
    
\end{proof}

\begin{restatable}{lem}{lemD}
\label{lemD}
    Let $\varphi(t)$ be a smooth solution to a Ricci-harmonic flow \eqref{eqn-RHF} on $M^7$ defined on $[0,\tau]$. Suppose that there are positive constants $A, K$ and a point $x_0 \in M$ such that the ball $B_{g(0)}(x_0, \frac{A}{\sqrt{K}})$ is compactly contained in $M$ and that
    \begin{align*}
        \wtilde{\Lambda} = \big( |\Ric|^2 + |T|^4 \big)^{\frac{1}{2}} \leq K \text{ on } B_{g(0)} \Big( x_0, \frac{A}{\sqrt{K}} \Big) \times [0,\tau].
    \end{align*}
    Then, for any $p \geq \frac{5}{2}$, there exists a positive constant $C$ depending on $p$ (and the lower-order terms in the flow) such that for all $t \in [0,\tau]$
    \begin{align*}
        \int_{B_{g(0)} (x_0, \frac{A}{2 \sqrt{K}})} \big( |\Rm|^2 + |\nabla T|^2 + |T|^4 \big)^p (x,t) \vol(t) &\leq C e^{C K\tau} \int_{B_{g(0)}(x_0, \frac{A}{\sqrt{K}})} \big( |\Rm|^2 + |\nabla T|^2 + |T|^4 \big)^p (x,0) \vol(0) \\
        &\qquad + C e^{C K\tau} K^{-2p} \int_{B_{g(0)}(x_0, \frac{A}{\sqrt{K}})} \big( |\Rm|^2 + |T|^4 \big)^{2p} (x,0) \vol(0) \\
        &\qquad + C e^{C K\tau} K^{2p} \big( 1 + A^{-8p} \big) \Vol_{g(t)} \bigg( B_{g(0)} \Big( x_0, \frac{A}{\sqrt{K}} \Big) \bigg).
    \end{align*}
\end{restatable}

\begin{proof}
    Let $\rho$ be the same cutoff function that we used in the proof of Lemma \ref{lemB}. Since the set-up is the same for both lemmas, we have
    \begin{align*}
        |\nabla \rho|_{g(t)} \leq e^{\frac{\ell K\tau}{2}} |\nabla \rho|_{g(0)} \leq \frac{4 \sqrt{K}}{A} e^{\frac{\ell K\tau}{2}}.
    \end{align*}
    where $\ell$ is a constant determined by the lower-order terms in the flow.
    
    Using the result of Lemma \ref{lemC}, we have that
    \begin{align*}
        &\frac{\del}{\del t} \bigg( \int_M \left(\big( |\Rm|^2 + |\nabla T|^2 + |T|^4 \big)^{\frac{1}{2}} + C_1 |T|^2\right) \cdot \big( |\Rm|^2 + |\nabla T|^2 + |T|^4 \big)^{p-\frac{1}{2}} \cdot \rho^{6p} \vol \bigg)\\ 
        &\leq C_2 \int_M |\Rm|^2 \cdot \big( |\Rm|^2 + |\nabla T|^2 + |T|^4 \big)^{p-\frac{1}{2}} \cdot \rho^{6p} \vol \\*
        &\qquad + C_2 \int_M \big( |\Rm|^2 + |\nabla T|^2 + |T|^4 \big)^{p-1} \cdot |\nabla \rho|^6 \cdot \rho^{6p-6} \vol + C_2 K \int_M \big( |\Rm|^2 + |\nabla T|^2 + |T|^4 \big)^p \cdot \rho^{6p} \vol.
    \end{align*}

    Young's inequality and (an intermediate step in the proof of) Lemma \ref{lemB} allows us to bound the second term by
    \begin{align*}
        &C_2 \int_M \big( |\Rm|^2 + |\nabla T|^2 + |T|^4 \big)^{p-1} \cdot |\nabla \rho|^6 \cdot \rho^{6p-6} \vol \\
        &\leq CK \int_M \big( |\Rm|^2 + |\nabla T|^2 + |T|^4 \big)^p \cdot \rho^{6p} \vol + C K^{1-p} \int_M |\nabla \rho|^{6p} \vol \\
        &\leq CK \int_M \big( |\Rm|^2 + |\nabla T|^2 + |T|^4 \big)^p \cdot \rho^{6p} \vol + C K^{2p+1} A^{-6p} e^{3 p \ell K \tau} \Vol_{g(t)} \bigg( B_{g(0)} \Big( x_0, \frac{A}{\sqrt{K}} \Big) \bigg) \\
        &\leq CK \int_M \big( |\Rm|^2 + |\nabla T|^2 + |T|^4 \big)^p \cdot \rho^{6p} \vol + C K^{2p+1} A^{-6p} e^{3 p \ell K \tau} e^{\frac{7 \ell K \tau}{2}} \Vol_{g(\tau)} \bigg( B_{g(0)} \Big( x_0, \frac{A}{\sqrt{K}} \Big) \bigg) \\
    \end{align*}

    To deal with the first term we set $\zeta$ to be the cutoff function
    \begin{align*}
        \zeta(x) :=
        \begin{cases}
            1, & \text{ if } d_{g(0)}(x_0,x) \leq \frac{3A}{4 \sqrt{K}}, \\
            \frac{7A - 8\sqrt{K} d_{g(0)}(x_0,x)}{A}, & \text{ if } \frac{3A}{4 \sqrt{K}} \leq d_{g(0)}(x_0,x) \leq \frac{7A}{8\sqrt{K}}, \\
            0, & \text{ if } d_{g(0)}(x_0,x) \geq \frac{7A}{8 \sqrt{K}}.
        \end{cases}.
    \end{align*}
    This function is Lipschitz and is compactly supported in $B_{g(0)}(x_0,\frac{A}{\sqrt{K}})$. Further, we always have $\rho \leq \zeta^2$.

    Using Young's inequality and (ideas from the proof of) Lemma \ref{lemB}, we get
    \begin{align*}
        &C_2 \int_M |\Rm|^2 \cdot \big( |\Rm|^2 + |\nabla T|^2 + |T|^4 \big)^{p-\frac{1}{2}} \cdot \rho^{6p} \vol \\
        &\leq CK \int_M \big( |\Rm|^2 + |\nabla T|^2 + |T|^4 \big)^p \cdot \rho^{6p} \vol + CK^{1-2p} \int_M |\Rm|^{4p} \cdot \rho^{6p} \vol \\
        &\leq CK \int_M \big( |\Rm|^2 + |\nabla T|^2 + |T|^4 \big)^p \cdot \rho^{6p} \vol + CK^{1-2p} \int_M |\Rm|^{4p} \cdot \zeta^{12p} \vol \\
        &\leq CK \int_M \big( |\Rm|^2 + |\nabla T|^2 + |T|^4 \big)^p \cdot \rho^{6p}\vol + C e^{CK \tau} K^{1-2p} \int_{B_{g(0)}(x_0, \frac{A}{\sqrt{K}})} \big( |\Rm|^2 + |T|^4 \big)^{2p} (x,0) \vol (0) \\
        &\qquad + C e^{CK \tau} K^{2p+1} \big( 1 + A^{-8p} \big) \Vol_{g(\tau)} \bigg( B_{g(0)} \Big( x_0, \frac{A}{\sqrt{K}} \Big) \bigg).
    \end{align*}

    Setting
    \begin{align*}
       U(t) = \int_M \left(\big( |\Rm|^2 + |\nabla T|^2 + |T|^4 \big)^{\frac{1}{2}} + C_1 |T|^2\right) \cdot \big( |\Rm|^2 + |\nabla T|^2 + |T|^4 \big)^{p-\frac{1}{2}} \cdot \rho^{6p} \vol
    \end{align*}
    we then see that
    \begin{align*}
        \frac{\del}{\del t} U &\leq CKU + C e^{CK \tau} K^{2p+1} \big( 1 + A^{-8p} \big) \Vol_{g(\tau)} \bigg( B_{g(0)} \Big( x_0, \frac{A}{\sqrt{K}} \Big) \bigg) \\
        &\qquad + C e^{CK \tau} K^{1-2p} \int_{B_{g(0)}(x_0, \frac{A}{\sqrt{K}})} \big( |\Rm|^2 + |T|^4 \big)^{2p} (x,0) \vol (0).
    \end{align*}

    The result follows by applying Gr\"{o}nwall's inequality as per the proof of Lemma \ref{lemB}.
    
\end{proof}

\subsection{Proof of Theorem \ref{thmA} and Corollary~\ref{corA}}
\label{subsect-prf-thmA}

With the technical integral estimates and $L^p$-bounds out of the way, we can turn our attention to our first main result.

\thmA*

\begin{proof}
    Fix some time $t \in [0,\tau]$. From Lemma~\ref{lemD} we have that
    \begin{align*}
        \int_{B_{g(0)} (x_0, \frac{A}{2 \sqrt{K}})} \big( |\Rm|^2 + |\nabla T|^2 + |T|^4 \big)^p (x,t) \vol(t) &\leq C e^{C K\tau} \int_{B_{g(0)}(x_0, \frac{A}{\sqrt{K}})} \big( |\Rm|^2 + |\nabla T|^2 + |T|^4 \big)^p (x,0) \vol(0) \\
        &\qquad + C e^{C K\tau} K^{-2p} \int_{B_{g(0)}(x_0, \frac{A}{\sqrt{K}})} \big( |\Rm|^2 + |T|^4 \big)^{2p} (x,0) \vol(0) \\
        &\qquad + C e^{C K\tau} K^{2p} \big( 1 + A^{-8p} \big) \Vol_{g(t)} \bigg( B_{g(0)} \Big( x_0, \frac{A}{\sqrt{K}} \Big) \bigg)
    \end{align*}

    Recall that along the flow, we have uniform equivalence of the metric
    \begin{align*}
        e^{-\ell K t} g_{ij} (x,0) \leq g_{ij} (x,t) \leq e^{\ell K t} g_{ij}(x,0). \numberthis \label{eqn-unif-equiv-RDF_2}
    \end{align*}

    The Bishop--Gromov comparison theorem tells us that
    \begin{align*}
        \frac{\Vol_{g(t)} \big (B_{g(0)} (x_0, \frac{A}{\sqrt{K}}) \big)}{\Vol_{g(t)} \big( B_{g(0)} (x_0, \frac{A}{2 \sqrt{K}}) \big)} \leq C e^{C K \tau} \frac{\Vol_{g(0)} \big( (B_{g(0)} (x_0, \frac{A}{\sqrt{K}}) \big)}{\Vol_{g(0)} \big( B_{g(0)} (x_0, \frac{A}{2 \sqrt{K}}) \big)} \leq C e^{C (K \tau + A)}.
    \end{align*}

    As such, by Minkowski's inequality we see that
    \begin{align*}
        \bigg( \fint_{B_{g(0)} (x_0, \frac{A}{2 \sqrt{K}})} \big( |\Rm|^2 + |\nabla T|^2 + |T|^4 \big)^p (x,t) \vol(t) \bigg)^{\frac{1}{p}} &\leq C e^{C (K \tau + A)} \big( K^2 (1 + A^{-8}) + \Lambda_0^2 + K^{-2} \Lambda_0^4 \big)
    \end{align*}
    which by \eqref{eqn-unif-equiv-RDF_2} yields an $L^p$-bound
    \begin{align*}
        \bigg( \fint_{B_{g(0)} (x_0, \frac{A}{2 \sqrt{K}})} \big( |\Rm|^2 + |\nabla T|^2 + |T|^4 \big)^p (x,t) \vol(0) \bigg)^{\frac{1}{p}} &\leq C e^{C (K \tau + A)} \big( K^2 (1 + A^{-8}) + \Lambda_0^2 + K^{-2} \Lambda_0^4 \big)  \numberthis \label{eqn-L^q}
    \end{align*}
    with respect to $\vol(0)$.

 We need a Sobolev inequality on $B=B_{g(0)}\big(x_0,\frac{A}{2\sqrt K}\big)$. Put $r=\frac{A}{\sqrt K}$. Since $\Ric\ge-Kg(0)$ on $B_r$, the local Sobolev inequality \cite[Theorem~3.1]{SC92} gives, for $1<\mu\leq \frac 75$ and $\phi$ compactly supported in $B$,
\begin{align}
 \left(\fint_B|\phi|^{2\mu}\vol(0)\right)^{\frac {1}{\mu}}
 &\le Ce^{C(1+A)}
 \left[\frac{A^2}{K}\fint_B|\nabla\phi|_{g(0)}^2\vol(0)+\fint_B\phi^2\vol(0)\right].
 \label{eqn-Sobolev}
\end{align}
The term with $\phi^2$ is necessary if the ball is the entire compact manifold. Only the doubled ball is needed. If the ambient metric is incomplete, one can also take a relatively compact smooth neighbourhood of $\overline{B_r}$, keep the metric there and extend it smoothly to the double of a slightly larger compact domain. A path from $x_0$ exiting $B_r$ already has length at least $r$ before it exits. Thus neither of the two open balls nor the required Ricci bound is changed. The inequality for Lipschitz test functions follows by approximation.

    Using \eqref{eqn-nabla-Rm^2} and \eqref{eqn-nabla^2-T^2} from Corollary~\ref{cor-sq-norm-RHF} and also \eqref{eqn-nabla-T^2-T^2}, we can check that
    \begin{align*}
        \Big( \frac{\del}{\del t} - \Delta \Big) \big( |\Rm|^2 + |\nabla T|^2 + |T|^4 \big) &\leq C \big( |\Rm|^3 + |\nabla T|^3 + |T|^6 \big) \\
        &\leq C \big( |\Rm|^2 + |\nabla T|^2 + |T|^4 \big)^{\frac{3}{2}}.
    \end{align*}

    If we let
    \begin{align*}
        u(x,t) = \Lambda(x,t)^2 = \big( |\Rm|^2 + |\nabla T|^2 + |T|^4 \big), \qquad f(x,t) = \Lambda(x,t) = \big( |\Rm|^2 + |\nabla T|^2 + |T|^4 \big)^{\frac{1}{2}}
    \end{align*}
    then the above becomes
    \begin{align*}
        \Big( \frac{\del}{\del t} - \Delta \Big) u \leq C u f. \numberthis \label{eqn-DNM}
    \end{align*}

    We apply a similar De Giorgi--Nash--Moser iteration to \cite{KMW16} using \eqref{eqn-DNM} where we also use the space-time $L^q$-boundedness \eqref{eqn-L^q} of $u$ and $f$ for an appropriately large $q$.

    Let $\rho$ be a non-negative Lipschitz function which is compactly supported in $B = B_{g(0)}(x_0, \frac{A}{2\sqrt{K}})$. Using \eqref{eqn-DNM}, we see that
    \begin{align*}
        - \int_B u^{2a-1} \big( \Delta u \big) \rho^2 \vol + \int_B u^{2a-1} \Big( \frac{\del}{\del t} u \Big) \rho^2 \vol \leq C \int_B u^{2a} f \rho^{2p} \vol.
    \end{align*}

    We also have that
    \begin{align*}
        - \int_B u^{2a-1} \big( \Delta u \big) \rho^2 \vol = 2 \int_B u^{2a-1} \inner{\nabla u}{\nabla \rho} \rho \vol + (2a-1) \int_B u^{2a-2} |\nabla u|^2 \rho^2 \vol
    \end{align*}
    and
    \begin{align*}
        \int_B |\nabla (u^a \rho)|^2 \vol = \int_M u^{2a} |\nabla \rho|^2 \vol + 2a \int_B u^{2a-1} \inner{\nabla u}{\nabla \rho} \rho \vol + a^2 \int_B u^{2a-2} |\nabla u|^2 \rho^2 \vol.
    \end{align*}

    Recall that along a Ricci-harmonic flow, we have
    \begin{align*}
        \frac{\del}{\del t} \vol = \tr \big( \Ric + T * T \big) \vol \leq C \big( |\Rm| + |T|^2 \big) \vol \leq C f \vol.
    \end{align*}
    
    If $a \geq 1$, the previous four equations yield that
    \begin{align*}
        \frac{1}{2} \frac{\del}{\del t} \bigg( \int_B u^{2a} \rho^2 \vol \bigg) + \int_B |\nabla (u^a \rho)|^2 \vol \leq C a \int_B u^{2a} f \rho^2 \vol + \int_B u^{2a} |\nabla \rho|^2 \vol. \numberthis \label{eqn-aux_5}
    \end{align*}

    Fix $0 < s < s + v < \tau$ and let $\eta$ denote the Lipschitz function
    \begin{align*}
        \eta(t) = 
        \begin{cases}
            0, & \text{ if } 0 \leq t \leq s, \\
            \frac{t-s}{v}, & \text{ if } s \leq t \leq s+v, \\
            1, & \text{ if } s+v \leq t \leq \tau.
        \end{cases}
    \end{align*}

    Combining this with \eqref{eqn-aux_5}, we get
    \begin{align*}
        &\frac{1}{2} \frac{\del}{\del t} \bigg( \eta^2 \int_B u^{2a} \rho^2 \vol \bigg) + \eta^2 \int_B |\nabla (u^a \rho)|^2 \vol \\
        &\leq C a \eta^2 \int_B u^{2a} f \rho^2 \vol + \eta^2 \int_B u^{2a} |\nabla \rho|^2 \vol + \eta \Big( \frac{\del}{\del t} \eta \Big) \int_B u^{2a} \rho^2 \vol. \numberthis \label{eqn-aux_6}
    \end{align*}

    Integrating \eqref{eqn-aux_6} from $t = 0$ to some fixed $t = t' \in (0,\tau)$, we get
    \begin{align*}
        &\frac{1}{2} \eta(t')^2 \int_B u^{2a}(t') \rho^2 \vol(t') + \int_0^{t'} \eta^2 \int_B |\nabla (u^a \rho)|^2 \vol \, dt \\
        &\leq Ca \int_0^{t'} \eta^2 \int_B u^{2a} f \rho^2 \vol \, dt + \int_0^{t'} \eta^2 \int_B u^{2a} |\nabla \rho|^2 \vol \, dt + \int_0^{t'} \eta \Big( \frac{\del}{\del t} \eta \Big) \int_B u^{2a} \rho^2 \vol \, dt
    \end{align*}

    Using \eqref{eqn-unif-equiv-RDF_2}, we can change the integrals and norms to be with respect to the fixed metric $g(0)$:
    \begin{align*}
        &\frac{1}{2} \eta(t')^2 \int_B u^{2a}(t') \rho^2 \vol(0) + \int_0^{t'} \eta^2 \int_B |\nabla (u^a \rho)|_{g(0)}^2 \vol(0) \, dt \\
        &\leq e^{CK \tau} \bigg[ Ca \int_0^{t'} \eta^2 \int_B u^{2a} f \rho^2 \vol(0) \, dt + \int_0^{t'} \eta^2 \int_B u^{2a} |\nabla \rho|_{g(0)}^2 \vol(0) \, dt + \int_0^{t'} \eta \Big( \frac{\del}{\del t} \eta \Big) \int_B u^{2a} \rho^2 \vol(0) \, dt \bigg]. \numberthis \label{eqn-aux_7}
    \end{align*}

    Applying H\"{o}lder's inequality, we see that for a fixed constant $V$ and $q > \frac{\mu}{\mu - 1}$, we have
    \begin{align*}
        \frac{C e^{CK \tau} a}{V} \int_B u^{2a} f \rho^2 \vol(0) &\leq a \bigg( \frac{1}{V} \int_B f^q \vol(0) \bigg)^{\frac{1}{q}} \cdot \bigg( \frac{1}{V} \int_B (u^{2a} \rho^2)^{\frac{q}{q-1}} \vol(0) \bigg)^{\frac{q-1}{q}} \\
        &\leq C e^{CK \tau} a \bigg( \frac{1}{V} \int_B f^q \vol(0) \bigg)^{\frac{1}{q}} \cdot \bigg( \frac{1}{V} \int_B u^{2a} \rho^2 \vol(0) \bigg)^{\frac{\mu(q-1) - q}{q(\mu-1)}} \cdot \bigg( \frac{1}{V} \int_B (u^{2a} \rho^2)^\mu \vol(0) \bigg)^{\frac{1}{q(\mu-1)}} \\
        &\leq C e^{CK \tau} \delta^{\frac{\eps - 1}{\eps}} a^{\frac{q(\mu - 1)}{\mu(q - 1) - q}} \bigg( \frac{1}{V} \int_B f^q \vol(0) \bigg)^{\frac{\mu - 1}{\mu(q - 1) - q}} \cdot \bigg( \frac{1}{V} \int_B u^{2a} \rho^2 \vol(0) \bigg) \\
        &\qquad + \delta \eps^{\frac{1}{1-\eps}} \Big( \frac{1}{\eps} - 1 \Big) \bigg( \frac{1}{V} \int_B (u^{2a} \rho^2)^\mu \vol(0) \bigg)^{\frac{1}{\mu}}
    \end{align*}
    for any $\delta > 0$ and $0 < \eps = \frac{\mu(q - 1) - q}{q (\mu - 1)} < 1$.

    Taking $V = \int_B \vol(0)$, by the Sobolev inequality \eqref{eqn-Sobolev}, we get
    \begin{align*}
        Ce^{CK\tau} a \fint_B u^{2a} f \rho^2 \vol(0) &\leq Ce^{CK \tau} \delta^{\frac{\eps - 1}{\eps}} a^{\frac{q(\mu - 1)}{\mu(q - 1) - q}} \bigg( \fint_B f^q \vol(0) \bigg)^{\frac{\mu - 1}{\mu(q - 1) - q}} \cdot \bigg( \fint_B u^{2a} \rho^2 \vol(0) \bigg) \\
        &\qquad + \delta \eps^{\frac{1}{1-\eps}} \Big( \frac{1}{\eps} - 1 \Big) \bigg( \fint_B (u^{2a} \rho^2)^\mu \vol(0) \bigg)^{\frac{1}{\mu}} \\
        &\leq Ce^{CK \tau} \delta^{\frac{\eps - 1}{\eps}} a^{\frac{q(\mu - 1)}{\mu(q - 1) - q}} \bigg( \fint_B f^q \vol(0) \bigg)^{\frac{\mu - 1}{\mu(q - 1) - q}} \cdot \bigg( \fint_B u^{2a} \rho^2 \vol(0) \bigg) \\
        &\qquad + \frac{C_1 A^2}{K} \delta \eps^{\frac{1}{1-\eps}} \Big( \frac{1}{\eps} - 1 \Big) \bigg( \fint_B |\nabla (u^a \rho)|_{g(0)}^2 \vol(0) \bigg) \\
        &\leq Ce^{CK \tau} \delta^{\frac{\eps - 1}{\eps}} a^{\frac{q(\mu - 1)}{\mu(q - 1) - q}} \bigg( \fint_B f^q \vol(0) \bigg)^{\frac{\mu - 1}{\mu(q - 1) - q}} \cdot \bigg( \fint_B u^{2a} \rho^2 \vol(0) \bigg) \\
        &\qquad + \frac{1}{2} \bigg( \fint_B |\nabla (u^a \rho)|_{g(0)}^2 \vol(0) \bigg),
    \end{align*}
    where in the last inequality, we have chosen $\delta = O(\frac{K}{A^2})$ to be sufficiently small. 

    We plug this back into \eqref{eqn-aux_7}, use \eqref{eqn-L^q} - \eqref{eqn-Sobolev}, and set $\alpha = \frac{q(\mu - 1)}{\mu (q-1) - q}$ to get that
    \begin{align*}
        &\frac{1}{2} \eta(t')^2 \fint_B u^{2a} (t') \rho^2 \vol(0) + \frac{K}{2 C_1 A^2} \int_0^{t'} \eta^2 \bigg( \fint_B (u^{2a} \rho^2)^\mu \vol(0) \bigg)^{\frac{1}{\mu}} \, dt \\
        &\leq C e^{C (K \tau + A)} \Big( \frac{K}{A^2} \Big)^{1-\alpha} a^\alpha \big( K (1 + A^{-4}) + \Lambda_0 + K^{-1} \Lambda_0^2 \big)^\alpha \int_0^{t'} \eta^2 \fint_B u^{2a} \rho^2 \vol(0) \\
        &\qquad + e^{CK \tau} \cdot \bigg[ \int_0^{t'} \eta^2 \fint_B u^{2a} |\nabla \rho|_{g(0)}^2 \vol(0) \, dt + \int_0^{t'} \eta \Big( \frac{\del}{\del t} \eta \Big) \fint_B u^{2a} \rho^2 \vol(0) \, dt \bigg]. \numberthis \label{eqn-aux_8}
    \end{align*}

    The previous equation is of the same form as (19.10) in \cite[Lemma 19.1]{Li12} (see also \cite{Mos64}) and we can continue as in the proof of Lemma 19.1 in \cite{Li12} to get the result, absorbing any powers of $A$ and $K$ that appear into the exponential constant and relabelling the exponents as necessary.

\end{proof}

\corA*

\begin{proof}
For simplicity, we rescale to $K=1$. We obtain, from Lemma~\ref{lemB} with exponent $\frac 52$, bounds on 
$\dfrac{\int_{B_{\frac r2}} |\Rm|^5 \vol}{\Vol_{g(0)}(B_r)}$ uniformly in time and its initial integrand is at most a constant times $1+|\Rm|^5(x,0)$ because $|T|\le 1$. We explain why a curvature bound of this kind suffices for the conclusion.

We get from Corollary \ref{cor-sq-norm-RHF} and our assumptions that for every
$\varepsilon>0$,
\begin{align*}
 (\partial_t-\Delta)|T|^2 &\le -\tfrac32|\nabla T|^2+c(1+|\Rm|),\\
 (\partial_t-\Delta)|\nabla T|^2 &\le -\tfrac32|\nabla^2T|^2+\varepsilon|\nabla\Rm|^2
     +c_\varepsilon\big[(1+|\Rm|) \cdot (1+|\nabla T|^2)+|\nabla T|^3\big],\\
 (\partial_t-\Delta)|\Rm|^2 &\le -2|\nabla\Rm|^2+c(1+|\Rm|^3)
     +c(1+|\Rm|) \cdot \big( |\nabla^2T|+|\nabla T|^2 \big).
\end{align*}  

Set $F=1+|\Rm|^2+(a+|T|^2) \cdot |\nabla T|^2$, where $a\ge128$. We want to obtain a differential inequality for $F$ so as to be able to apply a Moser iteration. The product rule gives $-\tfrac32|\nabla T|^4$ from  $|\nabla T|^2(\partial_t-\Delta)|T|^2$. The cross term has absolute value at most
\begin{align*}
 8 |\nabla^2T| \cdot |\nabla T|^2
 \le \tfrac12(a + 1) \cdot |\nabla^2T|^2+\frac{32}{a}|\nabla T|^4 .
\end{align*}
Indeed the product rule has cross term $-2\langle\nabla |T|^2,\nabla|\nabla T|^2\rangle$. The two gradients are bounded by $2|\nabla T| \cdot |T|$ and $2|\nabla^2T| \cdot |\nabla T|$. Using all three differential inequalities we obtain
\begin{align*}
 (\partial_t-\Delta)F
 &\le -\left(2-(a+1)\varepsilon\right)|\nabla\Rm|^2
       -(a+1)|\nabla^2T|^2-\left(\tfrac32-\tfrac{32}a\right)|\nabla T|^4\\
 &\quad+C(1+|\Rm|) \cdot |\nabla^2T|+C_a|\nabla T|^3+C_a\big[1+|\Rm|^3+(1+|\Rm|) \cdot (1+|\nabla T|^2)\big].
\end{align*}
Take $\varepsilon=\dfrac{1}{4(a+1)}$ and fix $a=128$. We bound
$c_a|\nabla T|^3$ by $\tfrac14|\nabla T|^4+c_a'$ and
$c(1+|\Rm|) \cdot |\nabla^2T|$ by $\tfrac a2|\nabla^2T|^2+c_a'(1+|\Rm|)^2$.
Every remaining positive term is at most $c_a'(1+|\Rm|)F$. Hence
\begin{align}
 (\partial_t-\Delta)F\le c \big(1+|\Rm| \big) \cdot F . \label{eq-smoothing-weight}
\end{align}

\medskip

We now explain the iteration procedure and how we can circumvent the use of the condition on $|\nabla T|(x,0)$. To start the iteration, integrate the differential inequality for $|T|^2$ above against a fixed cutoff $\zeta^2$, supported in $B_{\frac r2}$ and equal to one on $B_{\frac{3r}{8}}$. The boundary term from the Laplacian is at most
$\tfrac12 \int |\nabla T|^2 \cdot \zeta^2 + c\int |T|^2 \cdot |\nabla\zeta|^2$.
The initial integral is $\int|T|^2(x,0) \cdot \zeta^2$, and the volume rate is bounded. Thus the spacetime integral of $|\nabla T|^2$ is controlled, and so is the spacetime $L^1$ norm of $F$, using the curvature estimate for $|\Rm|^2$. These integrals are normalized by $\Vol_{g(0)}(B_r)$ as the metric comparison in \eqref{eqn-unif-equiv-RDF} controls the cutoff gradient and the volume.

\medskip

We now give the details. The procedure is similar to the iteration in the proof of Theorem~\ref{thmA} and we apply it to \eqref{eq-smoothing-weight}.
Use the normalized local Sobolev inequality with the $r^{-2}\int v^2$
term, on $B_{\frac{3r}{8}}$. At each time the potential belongs to $L^5$. Indeed, for $V=c(1+|\Rm|)$, spatial H\"older and interpolation give
\begin{align*}
\int Vv^2\le \|V\|_5 \cdot \|v\|_{\frac 52}^2
\le\|V\|_5 \cdot \|v\|_{\frac{14}{5}}^{\frac 75} \cdot \|v\|_2^{\frac 35}.
\end{align*}
The exponent $\frac 75<2$ allows absorption in the Sobolev energy at each step. For clarity, the usual $L^2$-to-supremum estimate suffices even with our $L^1$ input. We take nested cylinders between
$B_{\frac r4}\times[\delta,\tau]$ and $B_{\frac{3r}{8}}\times[\frac {\delta}{2},\tau]$,
interpolating linearly in both radius and lower time, and write $S_\sigma$ for the supremum on the cylinder with parameter $0\le\sigma\le 1$.
The iteration procedure gives $S_\sigma\le D_1(\rho-\sigma)^{-b}\|F\|_{2,Q_\rho}$ for $\sigma<\rho$, for fixed $D_1,b>0$. Since
$\|F\|_{2,Q_\rho}^2\le S_\rho\|F\|_{1,Q_1}$, Young's inequality gives
\begin{align*}
 S_\sigma\le\varepsilon S_\rho+
 \frac{D_1^2}{4\varepsilon}(\rho-\sigma)^{-2b}\|F\|_{1,Q_1}.
\end{align*}
We can now use successive parameters $1-2^{-j}$, $j=0,1,\ldots$, and take $\varepsilon=2^{-2b-1}$. The resulting series converges, and the last supremum times $\varepsilon^j$ tends to zero by smoothness on the
compact outer cylinder. This bounds $F$ with the stated data. We then rescale again to get the desired bound in terms of $K$. The dependence of $D$ on the quantities mentioned in the statement are clear.
\end{proof}

\section{Blow-Up Rate}
\label{sect-blow-up-rate}

As we have seen from the previous sections, it is sufficient to bound the quantity
\begin{align*}
    \wtilde{\Lambda} = \big( |\Ric|^2 + |T|^4 \big)^{\frac{1}{2}}
\end{align*}
along a Ricci-harmonic $G_2$-flow instead of the quantity
\begin{align*}
    \Lambda = \big( |\Rm|^2 + |\nabla T|^2 + |T|^4 \big)^{\frac{1}{2}}.
\end{align*}

We turn our attention to understanding the blow-up rate of $\wtilde{\Lambda}$ in the case of a finite-time singularity.

\subsection{Proof of Theorem~\ref{thmB}}
\label{subsect-thmB}

\thmB*

\begin{proof}

In both cases $\limsup_{t\nearrow\tau}\sup_M\Lambda(t)=\infty$, by \cite[Theorem~5.1]{Che18} in the compact case. We shall show that there is an $\eps>0$, fixed independently of the solution, for which the following bound cannot hold on any final interval. Suppose that, for some $t_0<\tau$ with $\tau-t_0\le1$,
    \begin{align*}
        \sup_M \wtilde{\Lambda}(x,t) < \frac{\eps}{\tau - t} \numberthis \label{eqn-bound-Lambda-tilde}
    \end{align*}
    for all $t\in[t_0,\tau)$. We choose $\eps$ below. We will use the finiteness of the supremum at the single time $t_0$, namely
 \begin{align*}
        \sup_M \Lambda(x,t_0) \leq C.
    \end{align*}

    Fix some $x_0 \in M$ and let $\rho$ and $\zeta$ be the cutoffs
    \begin{align*}
        \rho(x) =
        \begin{cases}
            1, \quad &\text{ if } d_{g(t_0)}(x_0,x) \leq \frac{1}{2}, \\
            3 - 4 d_{g(t_0)} (x_0, x), \quad &\text{ if } \frac{1}{2} \leq d_{g(t_0)}(x_0,x) \leq \frac{3}{4}, \\
            0, \quad &\text{ if } d_{g(t_0)}(x_0,x) \geq \frac{3}{4},
        \end{cases}
    \qquad
        \zeta(x) =
        \begin{cases}
            1, \quad &\text{ if } d_{g(t_0)}(x_0,x) \leq \frac{3}{4}, \\
            7 - 8 d_{g(t_0)} (x_0, x), \quad &\text{ if } \frac{3}{4} \leq d_{g(t_0)}(x_0,x) \leq \frac{7}{8}, \\
            0, \quad &\text{ if } d_{g(t_0)}(x_0,x) \geq \frac{7}{8}
        \end{cases}
    \end{align*}
    such that $\rho \leq \zeta^2$.

We use Lemmas \ref{lemA} and \ref{lemC}. In Lemma~\ref{lemA} we take exponent $2p$, cutoff $\zeta$, and multiply the whole inequality by $K^{-2p}$, keeping this factor outside the derivatives. We add Lemma~\ref{lemC} with exponent $p$ and cutoff $\rho$. We see that for any $t_1 \in [t_0,\tau)$, $\Omega = B_{g(t_0)}(x_0,2)$, and $K = \frac{\eps}{\tau - t}$ we have
    \begin{align*}
        &\frac{1}{K^{2p}} \frac{\del}{\del t} \bigg( \int_M \big( |\Rm|^2 + |T|^4 \big)^{2p} \cdot \zeta^{12p} \vol \bigg) + \frac{1}{K^{2p+1}} \frac{\del}{\del t} \bigg( \int_M |\Ric|^2 \cdot \big( |\Rm|^2 + |T|^4 \big)^{2p-\frac{1}{2}} \cdot \zeta^{12p} \vol \bigg) \\
        &\qquad + \frac{C_1}{K^{2p}} \frac{\del}{\del t} \bigg( \int_M |T|^2 \cdot \big( |\Rm|^2 + |T|^4 \big)^{2p-\frac{1}{2}} \cdot \zeta^{12p} \vol \bigg) + \frac{C_2}{K^{2p-1}} \frac{\del}{\del t} \bigg( \int_M \big( |\Rm|^2 + \lambda_{2p}|T|^4 \big)^{2p-\frac{1}{2}} \cdot \zeta^{12p} \vol \bigg) \\
        &\qquad + \frac{\del}{\del t} \bigg( \int_M \big( |\Rm|^2 + |\nabla T|^2 + |T|^4 \big)^p \cdot \rho^{6p} \vol \bigg) + C_4 \frac{\del}{\del t} \bigg( \int_M |T|^2 \cdot \big( |\Rm|^2 + |\nabla T|^2 + |T|^4 \big)^{p-\frac{1}{2}} \cdot \rho^{6p} \vol \bigg) \\
        & \leq C_3 K^{1-2p} \int_M \big( |\Rm|^2 + |T|^4 \big)^{2p-\frac{1}{2}} \cdot |\nabla \zeta|^2 \cdot \zeta^{12p-2} \vol + C_3 K^{1-2p} \int_M \big( |\Rm|^2 + |T|^4 \big)^{2p} \cdot \zeta^{12p} \vol \\
        &\qquad + C_5 \int_M |\Rm|^2 \cdot \big( |\Rm|^2 + |\nabla T|^2 + |T|^4 \big)^{p-\frac{1}{2}} \cdot \rho^{6p} \vol \\
        &\qquad + C_5 \int_M \big( |\Rm|^2 + |\nabla T|^2 + |T|^4 \big)^{p-1} \cdot |\nabla \rho|^6 \cdot \rho^{6p-6} \vol + C_5 K \int_M \big( |\Rm|^2 + |\nabla T|^2 + |T|^4 \big)^p \cdot \rho^{6p} \vol
    \end{align*}
    where $p \geq \frac{5}{2}$ is to be determined later.

    Using the product rule and similar computations to the proof of Lemma \ref{lemB}, we get that
\begin{align*}
&\frac d{dt}\left[\int_M K^{-2p}\left((|\Rm|^2+|T|^4)^{\frac 12}+K^{-1}|\Ric|^2+C_1|T|^2\right)(|\Rm|^2+|T|^4)^{2p-\frac 12}\zeta^{12p}\vol\right. \\
& \qquad \left.+C_2K^{1-2p}\int_M (|\Rm|^2+\lambda_{2p}|T|^4)^{2p-\frac 12}\zeta^{12p}\vol\right]\\
        &\qquad + \frac{\del}{\del t} \bigg( \int_M \Big( \big( |\Rm|^2 + |\nabla T|^2 + |T|^4 \big)^{\frac{1}{2}} + C_4 |T|^2 \Big) \cdot \big( |\Rm|^2 + |\nabla T|^2 + |T|^4 \big)^{p-\frac{1}{2}} \cdot \rho^{6p} \vol \bigg) \\
        &\leq C K^{1-2p} \int_M \big( |\Rm|^2 + |T|^4 \big)^{2p} \cdot \zeta^{12p} \vol + C K^{1-2p} \int_M |\nabla \zeta|^{8p} \cdot \zeta^{4p} \vol \\
        &\qquad + C K \int_M \big( |\Rm|^2 + |\nabla T|^2 + |T|^4 \big)^p \cdot \rho^{6p} \vol + C K^{1-p} \int_M |\nabla \rho|^{6p} \vol + C K^{1-2p} \int_M |\Rm|^{4p} \cdot \rho^{6p} \vol \\
        &\qquad - 2p \frac{K'}{K^{2p+1}} \int_M \big( |\Rm|^2 + |T|^4 \big)^{2p} \cdot \zeta^{12p} \vol - (2p+1) \frac{K'}{K^{2p+2}} \int_M |\Ric|^2 \cdot \big( |\Rm|^2 + |T|^4 \big)^{2p-\frac{1}{2}} \cdot \zeta^{12p} \vol \\
&\qquad-2pC_1\frac{K'}{K^{2p+1}}\int_M |T|^2 (|\Rm|^2+|T|^4)^{2p-\frac 12}\zeta^{12p}\vol-(2p-1)C_2\frac{K'}{K^{2p}}\int_M (|\Rm|^2+\lambda_{2p}|T|^4)^{2p-\frac 12}\zeta^{12p}\vol.\numberthis\label{eqn-aux_9}
    \end{align*} 

    By our initial assumption \eqref{eqn-bound-Lambda-tilde}, we have that
    \begin{align*}
        \Big| \frac{\del}{\del t} g \Big| = |-2 \Ric + T * T| \leq \frac{\ell \eps}{\tau - t}
    \end{align*}
    where $\ell$ is a constant determined by the choice of lower-order terms in the flow. This in turn tells us that
    \begin{align*}
        \Big( \frac{\tau - t}{\tau - t_0} \Big)^{\ell \eps} g_{ij}(x,t_0) \leq g_{ij}(x,t) \leq \Big( \frac{\tau - t_0}{\tau - t} \Big)^{\ell \eps} g_{ij}(x,t_0). \numberthis \label{eqn-unif-equiv-RDF_3}
    \end{align*}
    
    Our choice of cutoff functions $\rho$ and $\zeta$ then satisfy
    \begin{align*}
        |\nabla \rho| \leq 4 \Big( \frac{\tau - t_0}{\tau - t} \Big)^{\frac{\ell \eps}{2}}, \qquad |\nabla \zeta| \leq 8 \Big( \frac{\tau - t_0}{\tau - t} \Big)^{\frac{\ell \eps}{2}}
    \end{align*}
    on $B_{g(t_0)}(x_0,1)$ and we further have that
    \begin{align*}
        \Vol_{g(t)} \big( B_{g(t_0)} (x_0,1) \big) \leq \Big( \frac{\tau - t_0}{\tau - t} \Big)^{\frac{7 \ell \eps}{2}} \cdot \Vol_{g(t_0)} \big( B_{g(t_0)} (x_0,1) \big).
    \end{align*}

    Since $K'(t) = \frac{\eps}{(\tau - t)^2} > 0$ all the terms involving $K'$ in \eqref{eqn-aux_9} are nonpositive. Thus, if we set
    \begin{align*}
 U(t)&= K^{-2p}\int_M\Big((|\Rm|^2+|T|^4)^{\frac 12}+K^{-1}|\Ric|^2+C_1|T|^2\Big) \cdot \big(|\Rm|^2+|T|^4\big)^{2p-\frac 12} \cdot \zeta^{12p}\vol\\
 &\qquad+C_2K^{1-2p}\int_M \big(|\Rm|^2+\lambda_{2p}|T|^4 \big)^{2p-\frac 12} \cdot \zeta^{12p}\vol \\
 &\qquad 
 +\int_M\Big( \big( |\Rm|^2 + |\nabla |T|^2 + |T|^4 \big)^{\frac{1}{2}} +C_4|T|^2\Big) \cdot \big( |\Rm|^2 + |\nabla |T|^2 + |T|^4 \big)^{p-\frac{1}{2}} \cdot \rho^{6p}\vol ,
\end{align*}
    then
    \begin{align*}
        \frac{\del}{\del t} U &\leq C K U + C K^{1-2p} \int_M |\nabla \zeta|^{8p} \cdot \zeta^{4p} \vol + CK^{1-p} \int_M |\nabla \rho|^{6p} \vol \\
        &\leq C_6 K \bigg( U + K^{-2p} \frac{(\tau - t_0)^{(\frac{7}{2} + 4p) \ell \eps}}{(\tau - t)^{(\frac{7}{2} + 4p) \ell \eps}} \cdot \Vol_{g(t_0)} \big( B_{g(t_0)} (x_0,1) \big) \\
        &\qquad \qquad \qquad \qquad + K^{-p} \frac{(\tau - t_0)^{(\frac{7}{2} + 3p) \ell \eps}}{(\tau - t)^{(\frac{7}{2} + 3p) \ell \eps}} \cdot \Vol_{g(t_0)} \big( B_{g(t_0)} (x_0,1) \big)  \bigg). \numberthis \label{eqn-aux_10}
    \end{align*}
  Here the only integral which is not immediately a summand of $KU$ or a cutoff integral satisfies
\begin{align*}
 K^{1-2p}\int_M|\Rm|^{4p} \cdot \rho^{6p}\vol
 &\le K^{1-2p}\int_M (|\Rm|^2+|T|^4)^{2p} \cdot \zeta^{12p}\vol\le K U .
\end{align*}
Thus the first line of \eqref{eqn-aux_10} holds for every $K$ as above. In the second, the power $4p$ comes from $|\nabla\zeta|^{8p}$, $3p$ from $|\nabla \rho|^{6p}$, and $\frac 72$ from the volume element.  

    Recall that $K(t) = \frac{\eps}{\tau - t}$ and so if we choose $\eps$ small enough such that $C_6 \cdot \eps < 1$, then from \eqref{eqn-aux_10}, we get
    \begin{align*}
        (\tau - t) \frac{\del}{\del t} U &\leq U + \eps^{-2p} \frac{(\tau - t_0)^{(\frac{7}{2} + 4p) \ell \eps}}{(\tau - t)^{(\frac{7}{2} + 4p) \ell \eps - 2p}} \cdot \Vol_{g(t_0)} \big( B_{g(t_0)} (x_0,1) \big) + \eps^{-p} \frac{(\tau - t_0)^{(\frac{7}{2} + 3p) \ell \eps}}{(\tau - t)^{(\frac{7}{2} + 3p) \ell \eps - p}} \cdot \Vol_{g(t_0)} \big( B_{g(t_0)} (x_0,1) \big),
    \end{align*}
    which by using the integrating factor $(\tau - t)$ gives
    \begin{align*}
        \frac{\del}{\del t} \big( (\tau - t) U \big) &\leq \eps^{-2p} \frac{(\tau - t_0)^{(\frac{7}{2} + 4p) \ell \eps}}{(\tau - t)^{(\frac{7}{2} + 4p) \ell \eps - 2p}} \cdot \Vol_{g(t_0)} \big( B_{g(t_0)} (x_0,1) \big) + \eps^{-p} \frac{(\tau - t_0)^{(\frac{7}{2} + 3p) \ell \eps}}{(\tau - t)^{(\frac{7}{2} + 3p) \ell \eps - p}} \cdot \Vol_{g(t_0)} \big( B_{g(t_0)} (x_0,1) \big). \numberthis \label{eqn-aux_11}
    \end{align*}

    For sufficiently small $\eps$, the exponents $r_1 = (\frac{7}{2} + 4p) \ell\eps - 2p$ and $r_2 = (\frac{7}{2} + 3p)\ell \eps - p$ on $(\tau - t)$ in the denominator can be made negative and so integrating \eqref{eqn-aux_11} from $t = t_0$ to $t = t_1$, we get
    \begin{align*}
        (\tau - t_1) U(t_1) - (\tau - t_0) U (t_0) &\leq \eps^{-2p} \frac{(\tau - t_0)^{r_1 + 2p}}{r_1 - 1} \cdot \Big[ (\tau - t_1)^{1-r_1} - (\tau - t_0)^{1-r_1} \Big] \cdot \Vol_{g(t_0)} \big( B_{g(t_0)} (x_0,1) \big) \\
        &\qquad + \eps^{-p} \frac{(\tau - t_0)^{r_2 + p}}{r_2 - 1} \cdot \Big[ (\tau - t_1)^{1-r_2} - (\tau - t_0)^{1-r_2} \Big] \cdot \Vol_{g(t_0)} \big( B_{g(t_0)} (x_0,1) \big) \\
        &\leq \Big( \eps^{-2p} \frac{(\tau - t_0)^{1 + 2p}}{1 - r_1} + \eps^{-p} \frac{(\tau - t_0)^{1 + p}}{1 - r_2} \Big) \cdot \Vol_{g(t_0)} \big( B_{g(t_0)} (x_0,1) \big)
    \end{align*}

    Thus we have that
    \begin{align*}
        U(t_1) &\leq \Big( \frac{\tau - t_0}{\tau - t_1} \Big) \cdot \bigg( \Big( \eps^{-2p} \frac{(\tau - t_0)^{2p}}{1 - r_1} + \eps^{-p} \frac{(\tau - t_0)^p}{1 - r_2} \Big) \cdot \Vol_{g(t_0)} \big( B_{g(t_0)} (x_0,1) \big) + U(t_0) \bigg) \\
        &\leq \Big( \frac{\tau - t_0}{\tau - t_1} \Big) \cdot \Big( \eps^{-2p} \frac{(\tau - t_0)^{2p}}{1 - r_1} + \eps^{-p} \frac{(\tau - t_0)^p}{1 - r_2} + C + C \frac{\eps^{2p}}{(\tau - t_0)^{2p}} \Big) \cdot \Vol_{g(t_0)} \big( B_{g(t_0)} (x_0,1) \big)\\
     &\le \frac{C(t_0,\tau,\eps,p)}{\tau-t_1}\Vol_{g(t_0)}\left(B_{g(t_0)}(x_0,1)\right).   
    \end{align*}

    By the Bishop--Gromov comparison theorem we have
    \begin{align*}
        \bigg( \fint_{B_{g(t_0)} (x_0, \frac{1}{2})} \big( |\Rm|^2 + |\nabla T|^2 + |T|^4 \big)^p (x,t_1) \vol(t_1) \bigg)^{\frac{1}{p}} &\leq \frac{C(\tau,t_0,\eps,p)}{(\tau - t_1)^{\frac{1}{p}}}. 
    \end{align*}
    which yields the bound
    \begin{align*}
        \bigg( \fint_{B_{g(t_0)} (x_0, \frac{1}{2})} \big( |\Rm|^2 + |\nabla T|^2 + |T|^4 \big)^p (x,t_1) \vol(t_0) \bigg)^{\frac{1}{p}} &\leq \frac{C(\tau,t_0,\eps,p)}{(\tau - t_1)^{\frac{1}{p} (1 + \frac{7 \ell \eps}{2})}}. \numberthis \label{eqn-L^q-2}
    \end{align*}

    As we did in the proof of Theorem \ref{thmA}, we set
    \begin{align*}
        u(x,t) = \Lambda(x,t)^2 = \big( |\Rm|^2 + |\nabla T|^2 + |T|^4 \big), \qquad f(x,t) = \Lambda(x,t) = \big( |\Rm|^2 + |\nabla T|^2 + |T|^4 \big)^{\frac{1}{2}}
    \end{align*}
    and consider De Giorgi--Nash--Moser iteration on
    \begin{align*}
        \Big( \frac{\del}{\del t} - \Delta \Big) u \leq C u f. \numberthis \label{eqn-DNM-2}
    \end{align*}

    The main differences for the situation here are the different behaviour for the equivalence of metrics \eqref{eqn-unif-equiv-RDF_3} and $L^q$-boundedness \eqref{eqn-L^q-2} (\cf \eqref{eqn-unif-equiv-RDF_2} and \eqref{eqn-L^q}).

    Proceeding as we did in the proof of Theorem \ref{thmA}, but working in terms of the metric $g(t_0)$, we have
    \begin{align*}
        &\frac{1}{2} \eta(t_1)^2 \fint_B u^{2a} (t_1) \rho^2 \vol(t_0) + \frac{1}{2 C_6} \int_{t_0}^{t_1} \eta^2 \bigg( \fint_B (u^{2a} \rho^2)^\mu \vol(t_0) \bigg)^{\frac{1}{\mu}} \, dt \\
        &\leq \frac{C(\tau,t_0,\eps,p)}{(\tau - t_1)^{C \eps + \frac{\alpha}{p} (1 + \frac{7 \ell \eps}{2})}}  a^\alpha \int_{t_0}^{t_1} \eta^2 \fint_B u^{2a} \rho^2 \vol(t_0) \\
        &\qquad + \frac{C(\tau,t_0,\eps,p)}{(\tau - t_1)^{C \eps}} \cdot \bigg[ \int_{t_0}^{t_1} \eta^2 \fint_B u^{2a} |\nabla \rho|_{g(t_0)}^2 \vol(t_0) \, dt + \int_{t_0}^{t_1} \eta \Big( \frac{\del}{\del t} \eta \Big) \fint_B u^{2a} \rho^2 \vol(t_0) \, dt \bigg]
    \end{align*}
    where $\mu \leq \frac{7}{5}$ comes from the Sobolev inequality
    \begin{align*}
        \bigg( \fint_B \phi^{2\mu} \vol \bigg)^{\frac{1}{\mu}} \leq \frac{C}{(\tau - t_1)^{C \eps}} \fint_B |\nabla \phi|^2 \vol.
    \end{align*}
    on $B = B_{g(0)} (x_0, \frac{1}{2})$.

    This is once again of the form in the proof of Lemma 19.1 in \cite{Li12}. Using that result, we see that
    \begin{align*}
        \big( |\Rm|^2 + |\nabla T|^2 + |T|^4 \big) (x_0, t_1) \leq \frac{C}{(\tau - t_1)^{\frac{1}{p} (1 + \frac{7 \ell \eps}{2})}} \cdot \Big( 1 + \frac{1}{t_1 - t_0} + \frac{1}{(\tau - t_1)^{\frac{\alpha}{p} (1 + \frac{7 \ell \eps}{2})}} \Big)^{\frac{\nu}{p (\nu - 1)}}
    \end{align*}
    where $\alpha = \frac{p (\mu - 1)}{\mu (p - 1) - p} > 0$ and $\nu = \frac{2 \mu - 1}{\mu} > 1$.

    As such, we see that if we pick $p$ sufficiently large, and then $\eps$ sufficiently small we have that
    \begin{align*}
        \big( |\Rm|^2 + |\nabla T|^2 + |T|^4 \big)^{\frac{1}{2}} (x_0, t_1) \leq \frac{C}{(\tau - t_1)^{\frac{1}{2}}}
    \end{align*}
    for $t_1 \in [\frac{t_0 + \tau}{2}, \tau)$.

    On the other hand, under our assumption that each $(M,g(t))$ is complete with $\sup_M \Lambda(x,t)$ bounded, if we apply the parabolic maximum principle to the same equation \eqref{eqn-DNM-2}:
    \begin{align*}
        \Big( \frac{\del}{\del t} - \Delta \Big) \big( |\Rm|^2 + |\nabla T|^2 + |T|^4 \big) \leq \big( |\Rm|^2 + |\nabla T|^2 + |T|^4 \big)^{\frac{3}{2}},
    \end{align*}
    we see that
    \begin{align*}
        \big( |\Rm|^2 + |\nabla T|^2 + |T|^4 \big)^{\frac{1}{2}} (x_0, t_1) \geq \frac{C}{\tau - t_1},
    \end{align*}
    which is a contradiction.
\end{proof}

\subsection{Examples attaining the Reciprocal-Time Blow-Up Rate}
\label{subsect-exmps}

We note that this blow-up rate is tight as seen in the case of nearly-parallel $G_2$-structures.

\begin{exmp}
    Recall that a nearly-parallel $G_2$-structure $\varphi$ satisfies the equation
    \begin{align*}
        d\varphi = \kappa \psi
    \end{align*}
    for some nonzero constant $\kappa$ on a connected component.

    In this case, the corresponding torsion tensor $T$ is given by
    \begin{align*}
        T = \frac{1}{4} \kappa g \numberthis \label{eqn-torsion-NP}
    \end{align*}
    and the induced metric is positive Einstein
    \begin{align*}
        \Ric = \frac{3}{8} \kappa^2 g. \numberthis \label{eqn-Ric-NP}
    \end{align*}

    As such, we can write the velocity of any given Ricci-harmonic flow \eqref{eqn-RHF} as
    \begin{align*}
        \Big(- \Ric + \cal{A} \Big) \diamond \varphi + \Big( \div T + \cal{B} \Big) \hook \psi = \Big( -\frac{3}{8} \kappa^2 g + c \kappa^2 g \Big) \diamond \varphi = \Big( 3c - \frac{9}{8} \Big) \kappa^2 \varphi
    \end{align*}
    at a nearly-parallel $G_2$-structure $\varphi$ for some constant $c$ determined by $\cal{A}$ (since $\div T$ and $\cal{B}$ vanish). In particular, when $c < \frac{3}{8}$, nearly-parallel $G_2$-structures are shrinking solitons for the flow \eqref{eqn-RHF}. We note that this is the case for the flow proposed by the first author in \cite{Dwi26} but \emph{not} for the flows in \cite{GZ26}.

    Let $\varphi_0$ be a nearly-parallel $G_2$-structure satisfying $d \varphi_0 = \kappa_0 \psi_0$. If we consider the family of $G_2$-structures given by
    \begin{align*}
        \varphi(t) = \bigg( 1 + \Big( 2c - \frac{3}{4} \Big) \kappa_0^2 t \bigg)^{\frac{3}{2}} \varphi_0,
    \end{align*}
  and write $b(t)=1+(2c-\frac 34)\kappa_0^2t$. For $b(t)>0$ the metric and dual form are $b(t)g_0$ and $b(t)^2\psi_0$. Since $d\varphi(t)=b(t)^{\frac 32}\kappa_0\psi_0$, the new nearly-parallel constant is  
    \begin{align*}
        \kappa(t) = \kappa_0\bigg( 1 + \Big( 2c - \frac{3}{4} \Big) \kappa_0^2 t \bigg)^{-\frac{1}{2}}.
    \end{align*}

    Thus we have that
    \begin{align*}
        \Big(- \Ric + \cal{A} \Big) \diamond \varphi + \Big( \div T + \cal{B} \Big) \hook \psi &= \Big( 3c - \frac{9}{8} \Big) \kappa^2 \varphi = \Big( 3c - \frac{9}{8} \Big) \kappa_0^2 \bigg( 1 + \Big( 2c - \frac{3}{4} \Big) \kappa_0^2 t \bigg)^{\frac{1}{2}} \varphi_0 = \frac{\del}{\del t} \varphi(t),
    \end{align*}
    and so $\varphi(t)$ is a solution of the Ricci-harmonic flow \eqref{eqn-RHF} that approaches a finite-time singularity at $\tau = \frac{1}{(\frac{3}{4} - 2c) \kappa_0^2}$.

    Along $\varphi(t)$, we can check using \eqref{eqn-torsion-NP} and \eqref{eqn-Ric-NP} that
    \begin{align*}
 |\Ric|^2=7\left(\frac 38\right)^2\kappa^4=\frac{63}{64}\kappa^4, \quad 
 |T|^4&=\left(\frac7{16}\kappa^2\right)^2=\frac{49}{256}\kappa^4, \quad 
 |\Ric|^2+|T|^4=\frac{301}{256}\kappa^4
 =\frac{301}{16(3-8c)^2(\tau-t)^2}.
\end{align*}
In the last equality we used $b(t)=\left(\frac 34-2c\right)\kappa_0^2(\tau-t)$, so that $\kappa^2=\frac{4}{(3-8c)(\tau-t)}$. Hence $(\tau-t) \cdot \wtilde{\Lambda}=\frac{\sqrt{301}}{4(3-8c)}$ at every point. This gives precisely the order in Theorem~\ref{thmB}.
\end{exmp}

The preceding nearly-parallel example shows that the reciprocal-time
rate is attained. In that example, however, both the Ricci curvature
and the torsion become unbounded. One can ask whether a
bound on the Ricci curvature alone might suffice to continue the flow, as for instance, is the case for the Ricci flow of metrics.
The following example answers this question for the original
Ricci--harmonic flow from \cite{Dwi26} for which the quantities $\cal{A}$ and $\cal{B}$ in \eqref{eqn-RHF} are
\begin{align*}
\cal{A} = 3T^tT-|T|^2g, \qquad \cal{B}=0.
\end{align*}
We construct a solution on the seven-torus whose
induced metric is flat at every time and whose torsion is parallel at
every time, but for which $|T|^2=\frac{1}{2(\tau-t)}$ everywhere.
A smooth extension across $\tau$ would have bounded torsion on the
compact torus. Thus the $G_2$-structure develops a finite-time
singularity even though the full Riemann curvature tensor vanishes
throughout the flow.

\begin{exmp}\label{ex-flat-rhf}
On the flat six-torus let 

\begin{align*}
\omega=\sum_{j=1}^3dy_{2j-1}\wedge dy_{2j} \quad \text{and} \quad  \Omega=\bigwedge_{j=1}^3(dy_{2j-1}+i\,dy_{2j}),  
\end{align*}  
and write $g_6$ for its standard metric.
All circle coordinates have period $2\pi$. On $S^1_x\times T^6$, let
$v=1-2k^2t$ where $k$ is a positive integer, and use the $G_2$-structure 
\begin{align*}
 \varphi=v^{\frac 32}\operatorname{Re}(e^{iky_1}\Omega)-dx\wedge\omega,\qquad
 g=v^{-2}dx^2+v g_6 .
\end{align*}
For $v>0$ take $e^1=v^{-1}dx$, $e^{j+1}=\sqrt v\,dy_j$ and the orientation of this ordered coframe. In these forms $\varphi$ has the standard expression $\operatorname{Re}\Omega_e-e^1\wedge\omega_e$, where $\omega_e=v\omega$ and $\Omega_e=v^{\frac 32}e^{iky_1}\Omega$. The phase is a rotation of the first complex coframe element, so it preserves the metric and orientation. This proves the asserted formula for $g$. On the six-dimensional factor $\star_6\omega_e=\frac{\omega_e^2}{2}$ and $\star_6\operatorname{Re}\Omega_e=\operatorname{Im}\Omega_e$. Moving $e^1$ past a three-form gives a minus sign. Consequently
\begin{align*}
\psi=\frac{-v^2\omega^2}{2}-\sqrt v\,dx\wedge\operatorname{Im}(e^{iky_1}\Omega).
\end{align*}
The coframe is parallel at each fixed time. Only the phase depends on position, and $e_2=v^{-\frac 12}\partial_{y_1}$, $e_1=v\partial_x$. Thus
\begin{align*}
 \nabla_{e_2}\varphi
 &=-kv\operatorname{Im}(e^{iky_1}\Omega)
   =\frac{k}{\sqrt v}\,e_1\hook\psi,\qquad
 \nabla_{e_j}\varphi=0\quad(j\ne2).
\end{align*}
As a result, 
\begin{align*}
T=\left(\frac{k}{\sqrt v}\right)e^2\otimes e^1, \quad \nabla T=0, \quad \text{and} \quad \Rm=0.    
\end{align*}
Consequently, the term $-\Ric+3T^{t}T-|T|^2g$ in the Ricci-harmonic flow has eigenvalue
$2|T|^2$ in direction $e_1$ and $-|T|^2$ in the other six directions. Its action on $\varphi$ multiplies the first summand by
$-3|T|^2=\dfrac{(v^{3/2})'}{v^{3/2}}$ and the second by zero. Since $\div T=0$, this verifies the three-form equation. At $\tau=\frac{1}{2k^2}$,
$|T|^2=\frac{1}{2(\tau-t)}$ diverges. Thus a Ricci bound alone does not give continuation even for a compact flat solution. In this example $|\Rm|+|\nabla T|=0$ and the failure concerns the full structure.

For this solution $(\tau-t) \cdot \sup_M\wtilde{\Lambda}=\frac 12$ and
\begin{align*}
 \int_0^\tau(\tau-t) \cdot \sup_M|T|^4\,dt
 =\frac14\int_0^\tau\frac{dt}{\tau-t}=\infty .
\end{align*}
Thus the additional hypothesis of \cite[Theorem~5.3]{Che18} fails, although the reciprocal-time rate is attained.
\end{exmp}

\section{Special Cases and Extensions via Gauge Equivalence}
\label{ref-sect-special-cases}

We now consider certain special instances of Ricci-harmonic $G_2$-flows.

\subsection{Laplacian Flow}
\label{subsect-Laplacian-flow}

Recall the Laplacian flow given by the evolution equation
\begin{align}
    \frac{\del}{\del t} \varphi = \Delta_d \varphi \label{eqn-Laplacian-flow}
\end{align}
where $\Delta_d$ denotes the Hodge Laplacian. This flow is generally studied when the initial $G_2$-structure $\varphi_0$ is closed. In this case, $\varphi$ is evolving by an exact $3$-form and thus stays within its initial cohomology class $[\varphi_0]$.

One can check (\cf \cite{LW17}) that under the closed condition, the Laplacian flow \eqref{eqn-Laplacian-flow} can be rewritten as
\begin{align*}
    \frac{\del}{\del t} \varphi = \big( - \Ric - 2 T^2 - \frac{1}{3} |T|^2 g \Big) \diamond \varphi + \Big( \div T \Big) \hook \psi
\end{align*}
and hence can be considered as a Ricci-harmonic $G_2$-flow.

\begin{rmk}
    In \cite{LW17}, the authors omit the $\div T$ term in the flow, however, $\div T = 0$ when $\varphi$ is a closed $G_2$-structure and so we can artificially add this term (and any other vanishing lower-order terms like $(\tr T) \sserif{V}T$) back into the flow without changing how it behaves when restricted to closed $G_2$-structures.
\end{rmk}

The $G_2$-Bianchi identity \eqref{eqn-G2-Bianchi} yields additional relations between curvature and (covariant derivatives of) torsion in the case of a closed $G_2$-structure $\varphi$. In particular, we have (see \cite{LW17} but note the difference in sign convention) that
\begin{align*}
    \nabla_i T_{jk} &= \frac{1}{4} R_{ijpq} \varphi_{pqk} - \frac{1}{4} R_{jkpq} \varphi_{pqi} + \frac{1}{4} R_{kipq} \varphi_{pqj} + \frac{1}{2} T_{ip} T_{jq} \varphi_{pqk} - \frac{1}{2} T_{jp} T_{kq} \varphi_{pqi} + \frac{1}{2} T_{kp} T_{iq} \varphi_{pqj}
\end{align*}
and
\begin{align*}
    R = - |T|^2.
\end{align*}
As such, control over the Ricci tensor along the flow yields control of the scalar curvature and in turn, control over the torsion. Further, it is sufficient to only consider the full curvature tensor $\Rm$ instead of both $\Rm$ and $\nabla T$ simultaneously.

Applying Lemma \ref{lemB}, we recover the following result for the Laplacian flow:

\begin{cor}[\cite{Li21} Theorem 1.4]
    Let $\varphi(t)$ be a solution to the Laplacian flow \eqref{eqn-Laplacian-flow} of closed $G_2$-structures on $M^7$ defined on $[0,\tau]$. Suppose that there are positive constants $A,K$ and a point $x_0 \in M$ such that the ball $B_{g(0)}(x_0, \frac{A}{\sqrt{K}})$ is compactly contained in $M$ and that
    \begin{align*}
        |\Ric| \leq K \text{ on } B_{g(0)} \Big( x_0, \frac{A}{\sqrt{K}} \Big) \times [0,\tau].
    \end{align*}
    Then, for any $p \geq 5$, there exists a positive constant $C$ depending on $p$ such that for all $t \in [0,\tau]$
    \begin{align*}
        \int_{B_{g(0)} (x_0, \frac{A}{2 \sqrt{K}})} |\Rm|^p (x,t) \vol(t) &\leq C e^{C K\tau} \int_{B_{g(0)}(x_0, \frac{A}{\sqrt{K}})} |\Rm|^p (x,0) \vol(0) \\
        &\qquad + C e^{C K \tau} K^{p} \big( 1 + A^{-2p} \big) \Vol_{g(t)} \bigg( B_{g(0)} \Big( x_0, \frac{A}{\sqrt{K}} \Big) \bigg)
    \end{align*}
\end{cor}

\subsection{Modified Laplacian Coflow}
\label{subsect-modified-Laplacian-coflow}

Another special case of a Ricci-harmonic flow comes from the modified Laplacian coflow. Recall that this is a family of $G_2$-flows given by the evolution equation
\begin{align}
    \frac{\del}{\del t} \psi = \Delta_d \psi + (C - 2) d \big( (\tr T) \varphi \big) \label{eqn-modified-Laplacian-coflow}
\end{align}
for some chosen real parameter $C$ with the original unmodified version given by the case $C = 2$.

As was the case for the Laplacian flow, this flow preserves the coclosed condition and the dual $4$-form $\psi$ stays within the initial cohomology class $[\psi_0]$. We note that a result of Grigorian \cite{Gri16} shows that the modified coflow only has short-time existence and uniqueness when $C < 1$.

\begin{propn}
\label{propn-modified-Laplacian-coflow}
    Under the coclosed condition, the modified Laplacian coflow \eqref{eqn-modified-Laplacian-coflow} can be rewritten as
    \begin{align*}
        \frac{\del}{\del t} \varphi = \Big( - \Ric + \frac{1}{2} (T \circledcirc T) + (C-1) (\tr T) T \Big) \diamond \varphi + \Big( - (C-1) \div T \Big) \hook \psi,
    \end{align*}
    where $\circledcirc$ is the octoproduct operator that acts on pairs of $2$-tensors given in coordinates by
    \begin{align*}
        (A \circledcirc B)_{ij} = A_{pq} B_{rs} \varphi_{pri} \varphi_{qsj}.
    \end{align*}
\end{propn}

\begin{proof}
    By the coclosed condition, we have $\tau_1 = \tau_2 = 0$ and $T = \frac{1}{4} \tau_0 g - \tau_3'$, thus
    \begin{align*}
        \Delta_d \psi &= d \star d \star \psi = d \star d \varphi \\
        &= d \star (\tau_0 \psi + \star \tau_3) = d (\tau_0 \varphi) + d\tau_3 \\
        &= d\tau_0 \wedge \varphi + d\tau_3 + \tau_0^2 \psi + \tau_0 \star \tau_3.
    \end{align*}

    Using the identities in Appendix A of \cite{KPS26}, we can write $d\tau_3$ as
    \begin{align*}
        d\tau_3 &= \Big( \mathcolor{BrickRed}{\frac{1}{14} (\tau_3')_{pq} (\tau_3')_{pq} g_{ij}} \mathcolor{ForestGreen}{+ \frac{1}{2} \Big[ \big( \nabla_p (\tau_3')_{qi} \big) \varphi_{pqj} + \big( \nabla_p (\tau_3')_{qa} \big) \varphi_{pqi} \Big]} \\
        &\qquad \mathcolor{ForestGreen}{+ \frac{3}{4} \tau_0 (\tau_3')_{ij} + \Big[ (\tau_3')_{im} (\tau_3')_{mj} - \frac{1}{7} (\tau_3')_{pq} (\tau_3')_{pq} g_{ij} \Big]} \mathcolor{ForestGreen}{+ \frac{1}{2} \Big[ (\tau_3')_{pq} (\tau_3')_{rs} \varphi_{pqi} \varphi_{qsj} + \frac{1}{7} (\tau_3')_{pq} (\tau_3')_{pq} g_{ij} \Big]} \Big) \diamond \psi \\
        &\qquad + \Big( \mathcolor{RoyalBlue}{- \frac{1}{2} \big( \nabla_m (\tau_3')_{mk} \big)}\Big) \wedge \varphi
    \end{align*}
    where we have colour-coded \textcolor{BrickRed}{$C^\infty \cdot g$ terms in red}, \textcolor{RoyalBlue}{$\Omega^2_7$ terms in blue}, and \textcolor{ForestGreen}{$\cal{S}^2_0$ terms in green}.

    The other terms that make up $\Delta_d \psi$ are
    \begin{align*}
        \tau_0^2 \psi = \Big( \mathcolor{BrickRed}{\frac{1}{4} \tau_0^2 g_{ij}} \Big) \diamond \psi, \qquad d\tau_0 \wedge \varphi = \Big( \mathcolor{RoyalBlue}{\nabla_k \tau_0} \Big) \wedge \varphi, \qquad \tau_0 \star \tau_3 = \Big( \mathcolor{ForestGreen}{- \tau_0 (\tau_3')_{ij}} \Big) \diamond \psi.
    \end{align*}

    Overall, we have that when $\varphi$ is coclosed
    \begin{align*}
        &\Delta_d \psi + (C-2) d \big( (\tr T) \varphi \big) \\
        &= \Delta_d \psi + \frac{7}{4} (C-2) d \big( \tau_0 \varphi \big) \\
        &= \Big( \mathcolor{BrickRed}{\frac{7}{16} \Big( C - \frac{10}{7} \Big) \tau_0^2 g_{ij} + \frac{1}{14} (\tau_3')_{pq} (\tau_3')_{pq} g_{ij}} \mathcolor{ForestGreen}{+ \frac{1}{2} \Big[ \big( \nabla_p (\tau_3')_{qi} \big) \varphi_{pqj} + \big( \nabla_p (\tau_3')_{qj} \big) \varphi_{pqi} \Big]} \\
        &\qquad \mathcolor{ForestGreen}{- \frac{7}{4} \Big( C - \frac{13}{7} \Big) \tau_0 (\tau_3')_{ij} + \Big[ (\tau_3')_{im} (\tau_3')_{mj} - \frac{1}{7} (\tau_3')_{pq} (\tau_3')_{pq} g_{ij} \Big]} \mathcolor{ForestGreen}{+ \frac{1}{2} \Big[ (\tau_3')_{pq} (\tau_3')_{rs} \varphi_{pri} \varphi_{qsj} + \frac{1}{7} (\tau_3')_{pq} (\tau_3')_{pq} g_{ij} \Big]} \Big) \diamond \psi \\
        &\qquad + \Big( \mathcolor{RoyalBlue}{\frac{7}{4} \Big( C - \frac{10}{7} \Big) (\nabla_k \tau_0) - \frac{1}{2} \big( \nabla_m (\tau_3')_{mk} \big)} \Big) \wedge \varphi.
    \end{align*}

    Using the contracted $G_2$-Bianchi identity \eqref{eqn-contracted-G2-Bianchi}, we see that the Ricci tensor can be expressed as
    \begin{align*}
        (\Ric)_{ij} &= \mathcolor{BrickRed}{\frac{3}{8} \tau_0^2 g_{ij} - \frac{1}{7} (\tau_3')_{pq} (\tau_3')_{pq} g_{ij}} \mathcolor{ForestGreen}{- \frac{1}{2} \Big[ \big( \nabla_p (\tau_3')_{qi} \big) \varphi_{pqj} + \big( \nabla_p (\tau_3')_{qj} \big) \varphi_{pqi} \Big]} \\
        &\qquad \mathcolor{ForestGreen}{- \frac{5}{4} \tau_0 (\tau_3')_{ij} - \Big[ (\tau_3')_{im} (\tau_3')_{mj} - \frac{1}{7} (\tau_3')_{pq} (\tau_3')_{pq} g_{ij} \Big]}.
    \end{align*}

    We can also check that
    \begin{align*}
        (T \circledcirc T)_{ij} &= \mathcolor{BrickRed}{\frac{3}{8} \tau_0^2 g_{ij} - \frac{1}{7} (\tau_3')_{pq} (\tau_3')_{pq} g_{ij}} \\
        &\qquad \mathcolor{ForestGreen}{+ \frac{1}{2} \tau_0 (\tau_3')_{ij} + \Big[ (\tau_3')_{pq} (\tau_3')_{rs} \varphi_{pri} \varphi_{qsj} + \frac{1}{7} (\tau_3')_{pq} (\tau_3')_{pq} g_{ij} \Big]}
    \end{align*}
    and that
    \begin{align*}
        (\tr T) T_{ij} &= \mathcolor{BrickRed}{\frac{7}{16} \tau_0^2 g_{ij}} \mathcolor{ForestGreen}{- \frac{7}{4} \tau_0 (\tau_3')_{ij}}.
    \end{align*}

    By comparing the previous four expressions, we see that
    \begin{align*}
        \Delta_d \psi + (C - 2) d \big( (\tr T) \varphi \big) &= \Big( - \Ric + \frac{1}{2} (T \circledcirc T) + (C-1) (\tr T) T \Big) \diamond \psi \\
        &\qquad + \Big( \mathcolor{RoyalBlue}{\frac{7}{4} \Big( C - \frac{10}{7} \Big) (\nabla_k \tau_0) - \frac{1}{2} \big( \nabla_m (\tau_3')_{mk} \big)} \Big) \wedge \varphi.
    \end{align*}

    Applying the identity \eqref{eqn-div-T^t-nabla-tr-T} in the coclosed setting yields that
    \begin{align*}
        \big( \nabla_m (\tau_3')_{mk} \big) = - \frac{3}{2} (\nabla_k \tau_0)
    \end{align*}
    and also that
    \begin{align*}
        \div T = \div T^t = \nabla (\tr T) = \frac{7}{4} (\nabla \tau_0).
    \end{align*}
    If we plug this into the above expression, we finally obtain that
    \begin{align*}
        \frac{\del}{\del t} \psi  = \Delta_d \psi + (C - 2) d \big( (\tr T) \varphi \big) &= \Big( - \Ric + \frac{1}{2} (T \circledcirc T) + (C-1) (\tr T) T \Big) \diamond \psi + \Big( (C-1) \div T \Big) \wedge \varphi
    \end{align*}
    which from the discussion of $G_2$-flows at the end of \S \ref{sect-prelims} induces the flow
    \begin{align*}
        \frac{\del}{\del t} \varphi &= \Big( - \Ric + \frac{1}{2} (T \circledcirc T) + (C-1) (\tr T) T \Big) \diamond \varphi + \Big( - (C-1) \div T \Big) \hook \psi.
    \end{align*}
    
\end{proof}

We see that if we set $C = 0$, then the resulting modified Laplacian coflow takes a form 
\begin{align*}
    \frac{\del}{\del t} \varphi &= \Big( - \Ric + \frac{1}{2} (T \circledcirc T) - (\tr T) T \Big) \diamond \varphi + \Big( \div T \Big) \hook \psi.
\end{align*}
which we can apply our results to.

\begin{rmk}
 For general $C$ the vector term is $(1-C)\div T$. In \eqref{eqn-del_t-T} it therefore contributes $-C\nabla_i(\div T)_j$ in addition to the term used to obtain \eqref{eqn-del_t-Delta-T}. This involves second derivatives of $T$, whereas $\nabla\mathcal B$ in Definition~\ref{defn-rhf} contains at most first derivatives. A bound on the constant $C$ does not control this term. If $\tr T$ is spatially constant at every time, then $\div T=d(\tr T)=0$ and the vector term agrees with the one in \eqref{eqn-RHF} for every $C$. The symmetric term remains quadratic, with coefficients depending on $C$. This gives a direct additional case to which the estimates apply.   
\end{rmk}

\begin{cor}
    Let $\varphi(t)$ be a smooth coclosed solution to the modified Laplacian flow \eqref{eqn-modified-Laplacian-coflow} on $M^7$ defined on $[0,\tau]$ with $C = 0$. Suppose that there are positive constants $A, K$ and a point $x_0 \in M$ such that the ball $B_{g(0)}(x_0, \frac{A}{\sqrt{K}})$ is compactly contained in $M$ and that
    \begin{align*}
        \wtilde{\Lambda} = \big( |\Ric|^2 + |T|^4 \big)^{\frac{1}{2}} \leq K \text{ on } B_{g(0)} \Big( x_0, \frac{A}{\sqrt{K}} \Big) \times [0,\tau].
    \end{align*}
    Then, for any $p \geq \frac{5}{2}$, there exists a positive constant $C$ depending on $p$ (and the lower-order terms in the flow) such that for all $t \in [0,\tau]$
    \begin{align*}
        \int_{B_{g(0)} (x_0, \frac{A}{2 \sqrt{K}})} \big( |\Rm|^2 + |\nabla T|^2 + |T|^4 \big)^p (x,t) \vol(t) &\leq C e^{C K\tau} \int_{B_{g(0)}(x_0, \frac{A}{\sqrt{K}})} \big( |\Rm|^2 + |\nabla T|^2 + |T|^4 \big)^p (x,0) \vol(0) \\
        &\qquad + C e^{C K\tau} K^{-2p} \int_{B_{g(0)}(x_0, \frac{A}{\sqrt{K}})} \big( |\Rm|^2 + |T|^4 \big)^{2p} (x,0) \vol(0) \\
        &\qquad + C e^{C K\tau} K^{2p} \big( 1 + A^{-8p} \big) \Vol_{g(t)} \bigg( B_{g(0)} \Big( x_0, \frac{A}{\sqrt{K}} \Big) \bigg).
    \end{align*}
\end{cor}

\begin{rmk}
    We note that this particular $C = 0$ instance of the modified coflow is the one analysed by Bedulli--Vezzoni in \cite{BV20} where they show that torsion-free $G_2$-structures are stable fixed points. The same parameter $C=0$ in the modified Laplacian coflow appears as the right flow in \cite{DP26} for the natural coupling of flow of coclosed $G_2$-structures and the Yang-Mills flow of connections on princicpal bundles over $M$ so that the evolving connections remain a $G_2$-instanton. Both these instances and the results in the present paper show that the choice of $C=0$ might be the preferable one for the modified Laplacian coflow for good analytic theory. 
\end{rmk}

Unlike the closed Laplacian flow case, however, we lack the symmetries required which allow us to reduce everything to just the Ricci tensor and so we cannot obtain a stronger result in this setting.

\subsection{Special Ricci-Like Operators}
\label{subsect-special-Ric-like}

We finally consider the special Ricci-like operators of \cite{DGK25,GZ26}. The change of gauge reduces these equations to the ones studied in the previous sections. For local estimates one must also follow the ball on which the hypotheses are imposed. Consider
\begin{align}
    \frac{\del}{\del t} \varphi = \Big( - \Ric + a \cal{L}_{\sserif{V}T} g + \cal{A} \Big) \diamond \varphi + \Big( (1 + a) \div T - a \, \div T^t + \cal{B} \Big) \hook \psi \tag{$\dagger$} \label{eqn-SRLO}
\end{align}
where $a\in\mathbb R$ and $V=\sserif{V}T$ is the vector field with $V_i=T_{pq}\varphi_{pqi}$. Indeed $V=6(\tau_1)^\sharp$ by the decomposition of $T$, since the symmetric and $\Omega^2_{14}$ terms vanish on contraction and $\varphi_{mpq}\varphi_{ipq}=6g_{mi}$. Write $T(V)_i=T_{ij}V_j$. Let $\Phi_t$ solve
\begin{align*}
 \partial_t\Phi_t&=-2a V(t)\circ\Phi_t,\qquad \Phi_0=\operatorname{id}_M .
\end{align*}
We suppose these maps exist as diffeomorphisms on every compact time interval under consideration. This is automatic on a compact manifold.

By \cite[Corollary~5.28, (5.30)]{DGK25},
\begin{align*}
 2\mathcal L_V\varphi
 &= (\mathcal L_Vg)\diamond\varphi+
 \left(\div T-\div T^t+T^t(V)+T(V)\right)\hook\psi .
\end{align*}
For $\widehat\varphi(t)=\Phi_t^*\varphi(t)$, the derivative of a pullback gives
\begin{align*}
 \partial_t\widehat\varphi
 &=\Phi_t^*\left(\partial_t\varphi-2a\mathcal L_V\varphi\right)\\
 &=\Phi_t^*\left[
 (-\Ric+\mathcal A)\diamond\varphi+
 \left(\div T+\mathcal B-aT^t(V)-aT(V)\right)\hook\psi\right].
\end{align*}
The metric Lie derivatives cancel. The two divergence coefficients become $1+a-a=1$ and $-a+a=0$. Both new terms are quadratic in $T$, and all these operations commute with pullback. Thus $\widehat\varphi$ solves \eqref{eqn-RHF} with the changed vector correction. This explains the factor two in the ordinary differential equation for $\Phi_t$.

Thus, as corollaries, we may replace \eqref{eqn-RHF} with \eqref{eqn-SRLO} in the statements of Lemmas \ref{lemA}, \ref{lemB}, \ref{lemC}, \ref{lemD}, Theorems \ref{thmA}, \ref{thmB}, and Corollary \ref{corA}. Additionally, we may also apply our results to the flows
\begin{align*}
    \frac{\del}{\del t} \varphi = \Big( - \Ric - \frac{1}{3} \cal{L}_{\sserif{V}T} g - \frac{2}{3} \big( T \circ (\sserif{V}T \hook \varphi) \big)_{sym} + (\tr T) T_{sym} \Big) \diamond \varphi + \Big( \frac{2}{3} \div T + \frac{1}{3} \nabla (\tr T) + \frac{1}{3} (\tr T) \sserif{V}T \Big) \hook \psi
\end{align*}
and
\begin{align*}
    \frac{\del}{\del t} \varphi &= \Big( - \Ric - \frac{1}{3} \cal{L}_{\sserif{V}T} g - \frac{2}{3} \big( T \circ (\sserif{V}T \hook \varphi) \big)_{sym} + (\tr T) T_{sym} + \frac{1}{3} \Big[ |T|^2 - \frac{1}{3} |\sserif{V}T|^2 \Big]g \Big) \diamond \varphi \\
    &\qquad + \Big( \frac{2}{3} \div T + \frac{1}{3} \nabla (\tr T) + \frac{1}{3} (\tr T) \sserif{V}T \Big) \hook \psi
\end{align*}
in \cite{GZ26} obtained from the $G_2$-Hilbert functional
\begin{align*}
    \cal{F} = \int_M \left( \frac{1}{6} R - \frac{1}{3} |T|^2 - \frac{1}{6} (\tr T)^2\right) \vol.
\end{align*}

Note here that $\nabla (\tr T)$ and $\div T^t$ differ only by lower-order terms as seen from the $G_2$-Bianchi identity \eqref{eqn-div-T^t-nabla-tr-T}.

As mentioned in Section~\ref{sect-intro}, we now explain the domains for the local estimates.

\emph{The local conclusions.}
For $B_s=B_{g(0)}(x_0,s)$ the ball at time zero is the same for both flows. At time $t$ we have $\widehat g(t)=\Phi_t^*g(t)$ and
\begin{align*}
 \widehat\Lambda(x,t)&=\Lambda(\Phi_t(x),t),&
 \widehat{\wtilde{\Lambda}}(x,t)&=\wtilde{\Lambda}(\Phi_t(x),t).
\end{align*}
In particular a bound on $\wtilde{\Lambda}$ on $\Phi_t(B_r)$ at each $t$ gives the bound required on the fixed ball $B_r$ for $\widehat\varphi$. For any scalar integrand $P$ formed from the indicated tensor norms, change variables to obtain
\begin{align*}
 \int_{B_s}(P\circ\Phi_t)\rho^j\,dV_{\widehat g(t)}
 &=\int_{\Phi_t(B_s)}P\,(\rho\circ\Phi_t^{-1})^j\,dV_{g(t)} .
\end{align*}
For a cutoff, $\rho_t=\rho\circ\Phi_t^{-1}$ satisfies $\partial_t\rho_t=2a\,d\rho_t(V)$ by differentiating $\rho_t\circ\Phi_t=\rho$. Its gradient norm pulls back to $|\nabla\rho|_{\widehat g(t)}$. Thus Lemmas~\ref{lemA} and \ref{lemC} transfer with these transported cutoffs, including the derivatives of the whole integrals. In Lemmas~\ref{lemB} and \ref{lemD} both the outer and inner domains at time $t$ are $\Phi_t(B_r)$ and $\Phi_t(B_{\frac{r}{2}})$, respectively. Theorem~\ref{thmA} estimates the value at $\Phi_\tau(x_0)$, and Corollary~\ref{corA} estimates the solution on $\Phi_t(B_{\frac{r}{4}})$ at time $t$. All initial quantities are unchanged. A bound just on the original fixed ball need not control the swept region.

\emph{The global conclusion.}
Taking the supremum over $M$ removes $\Phi_t$, so Theorem~\ref{thmB} applies under its complete blow-up hypotheses. On a compact manifold maximality also passes to the transformed solution. Indeed, if $\widehat\varphi$ extended smoothly, solve
$\partial_t\Psi_t=2a\widehat V(t)\circ\Psi_t$, $\Psi_0=\operatorname{id}_M$, through the extended interval. Since $\widehat V=\Phi_t^* V$, differentiation of $\Phi_t^{-1}$ shows it solves precisely this equation on the original interval. Uniqueness gives $\Psi_t=\Phi_t^{-1}$ there. Reversing the pullback calculation shows that $\Psi_t^*\widehat\varphi(t)$ extends the original solution of \eqref{eqn-SRLO}.

% Insert the bibliography
\bibliographystyle{alpha} % We choose the "unsrt" reference style
\bibliography{bib} % Entries are in the sample_bib.bib file

\end{document}